\documentclass[12pt,letterpaper]{article}
\usepackage{amsmath,amssymb,amsthm,mathtools}
\IfFileExists{Baskervaldx.sty}{%
  \usepackage[lf]{Baskervaldx}
  \usepackage[bigdelims,vvarbb]{newtxmath}
  \usepackage[cal=boondoxo]{mathalfa}
}{\usepackage{mathrsfs}}
\usepackage{helvet}
\usepackage[headings]{fullpage}
\numberwithin{equation}{section}
\usepackage{xcolor}
\usepackage[colorlinks=true,linkcolor=blue!65!black,citecolor=blue!65!black,urlcolor=blue!65!black]{hyperref}
\usepackage{microtype}
\newtheorem{theorem}{Theorem}[section]
\newtheorem{lemma}[theorem]{Lemma}
\newtheorem{proposition}[theorem]{Proposition}
\newtheorem{corollary}[theorem]{Corollary}
\theoremstyle{remark}
\newtheorem{remark}[theorem]{Remark}
\DeclareMathOperator{\diver}{div}
\DeclareMathOperator{\tr}{tr}

\newcommand{\R}{\mathbb R}
\makeatletter
\def\NativeDashInt#1{\mathchoice{\NativeDashIntAux\displaystyle\textstyle{#1}}{\NativeDashIntAux\textstyle\scriptstyle{#1}}{\NativeDashIntAux\scriptstyle\scriptscriptstyle{#1}}{\NativeDashIntAux\scriptscriptstyle\scriptscriptstyle{#1}}\!\int}
\def\NativeDashIntAux#1#2#3{{\setbox0=\hbox{$#1{#2#3}{\int}$}\vcenter{\hbox{$#2#3$}}\kern-.5\wd0}}
\providecommand{\fint}{\NativeDashInt-}
\makeatother

\title{Sharp source thresholds and higher-order Sobolev regularity for degenerate elliptic equations}
\author{Sunghoon Kim\thanks{Department of Mathematics, The Catholic University of Korea, 43 Jibong-ro, Bucheon-si, Gyeonggi-do, 14662, Republic of Korea. E-mail: \texttt{math.s.kim@catholic.ac.kr}.}}
\date{}
\hypersetup{pdfauthor={Sunghoon Kim},pdftitle={Sharp source thresholds and higher-order Sobolev regularity for degenerate elliptic equations}}
\newcommand{\Div}{\diver}
\newcommand{\cW}{\mathcal W}
\newcommand{\avint}{\fint}
\newcommand{\RR}{\mathbb R}
\newcommand{\loc}{\mathrm{loc}}
\newcommand{\av}{\mathop{\fint}}
\DeclareMathOperator{\sgn}{sgn}
\begin{document}
\maketitle
\markboth{Sunghoon Kim}{Sharp regularity for degenerate elliptic equations}

\begin{abstract}
We characterize the critical Besov source spaces for second-order Sobolev regularity of nonlinear gradient fields in degenerate elliptic equations.
For the activated field of Ambrosio, Grimaldi and Passarelli di Napoli, with a fixed positive flat threshold, we prove that the planar critical condition $f\in B^{1-2/p}_{p',d,\rm loc}$ guarantees local $W^{1,2}$ regularity for every weak solution if and only if $d\le\min\{2,(p^2+1)/(p-1)^2\}$.
The sharpness at the nontrivial threshold follows from oscillating conical profiles with radial forcing on the core annuli, assembled into one Lipschitz weak solution.
In dimensions $n\ge3$ the exact fine index at $b=p'$ is $d\le p'$, whereas for $b>p'$ all fine indices are admitted for $\lambda>0$.
We also determine the sharp activation power for square-integrable data.
For isotropic inhomogeneous systems we establish sharp critical Besov conditions for stress powers $p-1<s<2(p-1)$, including the natural-field endpoint with $f\in W^{(p-2)/p,p'}_{\rm loc}$, and obtain boundary, H\"older and BV--Dini estimates.
Finally, for homogeneous equations, a weighted estimate yields $|Du|^{s/2-1}Du\in W^{1,2+\varepsilon}_{\rm loc}$ for some $s<1$ in dimension three for every finite $p>2$.
An analogous vectorial estimate and an integral transfer give higher distributional derivatives.
\end{abstract}


\section{Introduction}
Second-order regularity for degenerate elliptic equations depends both on the behavior of the constitutive law at small gradients and on the differentiability of the source.
It is especially delicate when the flux vanishes on an entire ball in gradient space.
The principal result of this paper determines the exact Besov condition for the activated gradient field associated with such a flat degeneracy threshold.

Let $p>2$, $p'=p/(p-1)$, and $\lambda>0$.
Consider local weak solutions of
\begin{equation*}
 -\diver\left((|Du|-\lambda)_+^{p-1}\frac{Du}{|Du|}\right)=f.
\end{equation*}
The flux is defined to be zero on $\{|Du|\le\lambda\}$.
Following Ambrosio, Grimaldi and Passarelli di Napoli (AGP) \cite{AGP}, let $\mathcal V_\lambda$ denote their activated gradient field, defined precisely in Section~\ref{C-flat-section}.
They prove local $W^{1,2}$ regularity of $\mathcal V_\lambda(Du)$ under the critical assumption $f\in B^{1-2/p}_{p',1,\rm loc}$ and raise the question of larger fine indices in \cite[Remark 1.3]{AGP}.
Our main result, Theorem~\ref{C-flat}, classifies the complete critical Besov line in every dimension.
In particular, for $n=2$ the implication
\begin{equation*}
 f\in B^{1-2/p}_{p',d,\rm loc}\;
 \Longrightarrow\;\mathcal V_\lambda(Du)\in W^{1,2}_{\rm loc}
\end{equation*}
holds for all weak solutions precisely when
\begin{equation*}
 \boxed{\displaystyle d\le d_{\rm crit}(p)
   =\min\left\{2,\frac{p^2+1}{(p-1)^2}\right\}.}
\end{equation*}
For $2<p\le2+\sqrt3$ the limiting fine index is $2$.
For $p>2+\sqrt3$, the critical index lies strictly between $1$ and $2$ and depends on the degeneracy exponent.
Thus the planar obstruction is not exhausted by the ordinary critical embedding into $L^2$.
At the threshold itself the estimate holds without additional symmetry or regularity assumptions.
Above the threshold, the counterexamples are actual Lipschitz weak solutions, not merely examples for which an auxiliary energy estimate fails.

Two ingredients are needed on the positive side: the full differentiated energy and an amplitude decomposition of its source multiplier.
The resulting dyadic estimate is valid at the limiting fine index.
The negative argument for the new planar threshold uses nonconstant degree-one conical solutions with radially symmetric forcing on annuli.
Their angular oscillations have a scale determined by the distance of the gradient from the flat threshold.
Smoothly capped and rescaled conical packets give a single weak solution whose source satisfies every strictly weaker critical fine-index condition, while the Dirichlet integral of the activated magnitude is infinite.
For the remaining range the sharpness follows from uniformly nondegenerate examples.
For comparison, the following table gives the exact universal conditions on $f\in B^{1-2/p}_{b,d,\rm loc}$ in Theorem~\ref{C-flat}; each row refers to the same target $\mathcal V_\lambda(Du)\in W^{1,2}_{\rm loc}$.

\begin{center}
\renewcommand{\arraystretch}{1.15}
\begin{tabular}{@{}llll@{}}
\hline
Threshold & Dimension & Spatial index & Admissible fine index \\
\hline
$\lambda=0$ & $n\ge2$ & $b\ge p'$ & $1\le d\le b$ \\
$\lambda>0$ & $n\ge2$ & $b>p'$ & $1\le d\le\infty$ \\
$\lambda>0$ & $n\ge3$ & $b=p'$ & $1\le d\le p'$ \\
$\lambda>0$ & $n=2$ & $b=p'$ & $1\le d\le d_{\rm crit}(p)$ \\
\hline
\end{tabular}
\end{center}
No $b<p'$ is sufficient in any row; $b=\infty$ is included in the rows with $b\ge p'$ or $b>p'$.
Here universality means that the implication holds for every local weak solution $u\in W^{1,p}_{\rm loc}$ with source in the indicated class, rather than being a necessary condition for an individual solution.
Since $(p^2+1)/(p-1)^2-p'=(p+1)/(p-1)^2>0$ and $2>p'$, one has $d_{\rm crit}(p)>p'$ for every $p>2$.
At $\lambda=0$, Theorem~\ref{B-local} at $s=p$ gives the endpoint $f\in W^{(p-2)/p,p'}_{\rm loc}\Rightarrow N_p(Du)\in W^{1,2}_{\rm loc}$, with $N_p(z)=|z|^{(p-2)/2}z$.
This is the assertion attributed to Ebmeyer, Liu and Steinhauer \cite{ELS} in AGP's Remark 1.3, where AGP identify a gap in the earlier argument (p.~373 of \cite{ELS}).
The strong fractional seminorm of Lemma~\ref{B-power-transfer}, combined with critical Besov duality, avoids that gap and resolves the fine-index question both at zero threshold and for positive threshold.
We also determine the precise activation power that guarantees second-order regularity from square-integrable forcing.
These results concern the activated field, not the full gradient on the flat set.

A second part of the paper concerns the ordinary isotropic system and the distinction between rough forcing and homogeneous solutions.
Write $P=p-1$ and $N_s(z)=|z|^{s/2-1}z$ for $s>0$, with zero value at the origin.
The natural field is $N_p(Du)$, and the physical stress is $N_{2P}(Du)$.
For vector-valued functions all norms are Euclidean and the divergence is taken row by row.
For $P<s<2P$ we determine the critical Besov region for $N_s(Du)\in W^{1,2}$, with boundary estimates and sharp examples.
The key fractional estimate also gives the critical H\"older result and its higher-integrability consequence.
The strict power range for Sobolev sources is known; our additional conclusions distinguish the sharp critical Besov and H\"older hypotheses and a sharp Dini weight for bounded BV data.
We discuss the relevant results of Cianchi and Maz'ya, Brasco and Santambrogio, Irving and Koch, and Sciunzi, Spadaro and Vuono in Section~\ref{B:sec:source-main}.
The extension to more general constitutive laws is given in Section~\ref{C-section}; related variable-coefficient results under derivative-type assumptions on the data were obtained by Piccirillo \cite{Piccirillo2026}.

For homogeneous equations, the scalar weighted estimate of \cite{A:Kim} gives an explicit gain below the usual pointwise threshold when $n\ge3$.
Here a weighted form of the level-surface argument in the unrefereed, AI-assisted manuscript of Jin \cite{A:Jin} gives a power strictly below one in dimension three, and a vectorial estimate is obtained using the Gram matrix of the gradient.
The resulting bounds yield distributional third derivatives in the three-dimensional scalar case and second derivatives of the physical stress for homogeneous systems.
These conclusions are different from the planar homogeneous classical flux estimates of Manfredi, Sobral, Teixeira and Urbano \cite[Corollary 4.4]{A:MSTU}.
No claim is made about the optimal gradient H\"older exponent for arbitrary bounded sources.

The paper is organized as follows.
Section~\ref{C-flat-section} proves the principal flat-threshold classification, including the planar sufficiency and conical counterexamples, as well as the $L^2$ activation result.
Its only fractional-power input is Lemma~\ref{B-power-transfer} in Section~\ref{B:sec:source-main}, which independently treats the isotropic source criteria and boundary results.
Section~\ref{C-section} extends these source estimates to general growth, and Section~\ref{A:sec:homogeneous-main} treats homogeneous weighted estimates and higher derivatives, using the separate local contrast-ball estimate Lemma~\ref{A:lem:warm-transfer} and the curvature estimate Lemma~\ref{A:lem:weighted-curvature}.
The homogeneous estimates are not prerequisites for the flat-threshold theorem.

\section{Sharp Besov thresholds for the flat flux region}\label{C-flat-section}
We consider the scalar equation studied in \cite{AGP}.
Throughout this section $b,d$ denote the spatial and fine Besov indices; $q$ is the gradient magnitude, $t$ the activation distance, $H$ the Hessian and $\lambda$ the flat threshold.
Their degeneracy threshold $\lambda\ge0$ is distinct from the positive nondegeneracy parameter used in regularized $p$-growth systems.
Throughout, $P=p-1$, $p>2$, $p'=p/P$, and $\beta=1-2/p$.
Define
\begin{equation*}
A_\lambda(z)=(|z|-\lambda)_+^P\frac{z}{|z|},\qquad
G_\lambda(t)=\int_0^t\frac{\omega^{p/2+1/P}}{(\omega+\lambda)^{1+1/P}}\,d\omega ,
\end{equation*}
with zero flux at zero and the integrand interpreted as $\omega^{p/2-1}$ if $\lambda=0$.
The field of interest is
\begin{equation*}
\mathcal V_\lambda(z)=
\begin{cases}
G_\lambda(|z|-\lambda)\dfrac z{|z|},& |z|>\lambda,\\
0,&|z|\le\lambda.
\end{cases}
\end{equation*}

\begin{theorem}[Sharp Besov classification for the flat threshold]\label{C-flat}
Let $n\ge2$ and let $u\in W^{1,p}_{\rm loc}(\Omega)$ solve $-\Div A_\lambda(Du)=f$.
For every $\lambda\ge0$ and $f\in B^\beta_{b,d,{\rm loc}}(\Omega)$ with $b\ge p'$ and $d\le b$, the field $\mathcal V_\lambda(Du)$ belongs to $W^{1,2}_{\rm loc}$.
For $\lambda=0$ these conditions are the exact universal region, by Theorem~\ref{B-critical-plane}.
For each fixed $\lambda>0$, the following sharp statements hold:
\begin{itemize}
\item If $b>p'$, every fine index $1\le d\le\infty$ is sufficient in every dimension.
\item If $n\ge3$, the spatial endpoint $b=p'$ has exact threshold $d\le p'$.
\item If $n=2$, the spatial endpoint $b=p'$ has exact threshold
\begin{equation*}
 d\le d_{\rm crit}(p):=\min\left\{2,\frac{p^2+1}{(p-1)^2}\right\}.
\end{equation*}
\item In all dimensions, every $b<p'$ fails as a universal guarantee.
\end{itemize}
The negative examples for fixed positive $\lambda$ have bounded gradients, but need not have bounded sources.
\end{theorem}
Together with Theorem~\ref{B-local} at $s=p$, this answers the fine-index question in \cite[Remark 1.3]{AGP} for both $\lambda=0$ and fixed $\lambda>0$, with sharpness.
There is no assertion about the full gradient on the arbitrary flat set $\{|Du|\le\lambda\}$.
The improved planar interval is strictly larger than the zero-threshold interval since $d_{\rm crit}(p)>p'$.
The stronger activation vanishing of the field at positive threshold, expressed by the factor $t^{h_*}$ with $h_*=1+p/2+1/P$ in Section~\ref{C-L2-section}, explains why the zero-gradient crossing obstruction is not directly transferable.
Constants in the strengthened fixed-positive-threshold conclusions need not remain uniform as $\lambda\downarrow0$.

\par\smallskip\noindent\textbf{Approximations and the weighted identity.}\par
The case $\lambda=0$ follows from Theorem~\ref{B-local} with $s=p$, since $\mathcal V_0=(2/p)N_p$.
We henceforth take $\lambda>0$.
Fix a ball $B_R\Subset\Omega$ and convolve a compactly supported localization of $f$ which equals $f$ on a neighbourhood of $B_R$.
This gives smooth $f_j$ converging strongly in $L^{p'}(B_R)$ and uniformly bounded in the relevant global Besov norm.
The $L^{p'}$ convergence follows since all source parameters used in the positive proof have $b\ge p'$ and positive differentiability.
Let $v_j-u\in W^{1,p}_0(B_R)$ solve the problem with data $f_j$ and regularized flux
$A_{\lambda,\varepsilon_j}(z)=A_\lambda(z)+\varepsilon_j(1+|z|^2)^{(p-2)/2}z$, where $\varepsilon_j\downarrow0$.
Use $p^*=np/(n-p)$ for $p<n$ and any fixed finite $p^*>p$ for $p\ge n$, as in \cite[Section~4]{AGP}.
Propositions 4.2 and 4.3 of that reference apply to this regularized Dirichlet problem with $f\in L^{(p^*)'}$ and $f_j\to f$ in that space (implied here by $L^{p'}$ convergence on the ball).
The comparison bound has the form $C\|f_j-f\|_{(p^*)'}(1+\lambda+\|Du\|_p+\|f\|_{(p^*)'}^{1/P})+C\varepsilon_j(1+\lambda^p+\|Du\|_p^p+\|f\|_{(p^*)'}^{p'})$.
In particular
\begin{equation*}
\sup_j\|Dv_j\|_{L^p(B_R)}<\infty,\qquad
\mathcal V_\lambda(Dv_j)\to\mathcal V_\lambda(Du)\quad\hbox{in }L^2(B_R).
\end{equation*}
No strong convergence of the entire gradient is presumed for the flat operator.
For each fixed positive regularization and smooth source, Section 4 and the beginning of Proposition 5.1 in \cite{AGP} justify the differentiated equation and weighted tests through the finite natural-field $W^{1,2}$ regularity of the approximation.
Only these qualitative inputs and their comparison estimate are used here.

\begin{lemma}[Weighted multiplier on the active set]\label{C-multiplier}
For a fixed approximant write $z=Dv$, $q=|z|$, $t=(q-\lambda)_+$, $H=D^2v$ and $B=D_zA_{\lambda,\varepsilon}(z)$.
For $\gamma>1$, put $\Phi_\gamma=(t/q)^\gamma$ on $t>0$, zero elsewhere, and
\begin{equation*}
 e_\gamma=\Phi_\gamma\sum_i\langle B Dz_i,Dz_i\rangle
              +q\Phi_\gamma'\langle B Dq,Dq\rangle .
\end{equation*}
On $0<t\le2\lambda$, with $\nu=z/q$ and $T=\nu^\perp$, one has
\begin{equation}\label{C-multiplier-components}
 e_\gamma\ge c_{p,\lambda,\gamma}\bigl(t^{P+\gamma-2}H_{\nu\nu}^2+
 t^{P+\gamma-1}|H_{\nu T}|^2+t^{P+\gamma}|H_{TT}|^2\bigr).
\end{equation}
If $S$ is a cutoff supported in $t\le2\lambda$ with $|S|+|tS'|\le C$, then
\begin{equation}\label{C-multiplier-div}
 |\operatorname{div}(\eta^2S\Phi_\gamma z)|^2
 \le C_\lambda\bigl(\eta^2t^{\gamma-P}e_\gamma+|D\eta|^2t^{2\gamma}\bigr)
\end{equation}
on $t>0$ in its support, and the divergence vanishes on the flat set.
For $t\ge\lambda$, $e_\gamma\ge c_\lambda q^{p-2}|H|^2$.
\end{lemma}
\begin{proof}
The radial and tangential eigenvalues of $B$ dominate $Pt^{P-1}$ and $t^P/q$.
On the low-amplitude range $\Phi_\gamma\asymp_\lambda t^\gamma$ and $q\Phi_\gamma'\asymp_\lambda t^{\gamma-1}$.
Use symmetry of $H$ and $Dq=H\nu$ in the two nonnegative terms of $e_\gamma$ to obtain \eqref{C-multiplier-components}.
Moreover
$\operatorname{div}(S\Phi_\gamma z)=S\Phi_\gamma\operatorname{tr}H+q(S\Phi_\gamma)'H_{\nu\nu}$.
The tangential trace coefficient is $O(t^\gamma)$ and the normal coefficient is $O(t^{\gamma-1})$.
Squaring and comparing with \eqref{C-multiplier-components} proves \eqref{C-multiplier-div}; differentiating $\eta^2$ adds the indicated cutoff term.
For $t\ge\lambda$, $\Phi_\gamma\asymp1$ and $t\asymp q$, giving the high-amplitude assertion.
The test and chain-rule statements follow by amplitude truncation from the fixed-regularization natural-field estimate, since $\gamma>1$ and the multipliers extend continuously differentiably at activation.
\end{proof}

Suppress the approximation index, write $z=Dv$, $q=|z|$, $H=D^2v$, $t=(q-\lambda)_+$, and set $\ell=1+2/P$, $\Phi(t)=(t/(t+\lambda))^\ell$.
Let $B=D_zA_{\lambda,\varepsilon}(z)$.
On $\{q>\lambda\}$ it satisfies $B\ge t^P I/q$ and has radial eigenvalue at least $P t^{P-1}$.
Everywhere $B\le C_p(1+q^2)^{(p-2)/2}I$.
Differentiating and testing with $\eta^2\Phi(t)\partial_i v$, then summing, gives the weighted test identity of \cite[Equation (5.5)]{AGP}.
The term from differentiating $\Phi$ is exactly $\eta^2q\Phi'\langle B Dq,Dq\rangle$ on the warm set and is nonnegative.
The term from $D\eta$ is absorbed by Cauchy--Schwarz in $B$ and Young's inequality.
Define
\begin{equation*}
\mathcal E_\eta=\int_{\{q>\lambda\}}\eta^2\left(\frac{t^P}{q}\Phi|H|^2
+q\Phi'\langle B Dq,Dq\rangle\right).
\end{equation*}
For every smooth compactly supported $0\le\eta\le1$, the differentiated equation thus gives
\begin{equation}\label{C-flat-energy}
\mathcal E_\eta\le C\int|D\eta|^2(1+q)^p+
C\left|\int Df_j\cdot\eta^2\Phi z\right|.
\end{equation}
All constants here are independent of the regularization parameter.
This retains the positive term that is discarded in the weaker source estimate in \cite[Equations (5.11)--(5.15)]{AGP}.

\par\smallskip\noindent\textbf{The exact source test and improved inverse powers.}\par
Put $a=2/p$ and $c_*=2\ell/(p+\ell)=2(p+1)/(p^2+1)>a$.
For $a\le c\le\min(1,c_*)$ define $Z_c=T_{1/c}(\Phi z)$, with $T_\sigma(w)=|w|^{\sigma-1}w$ and value zero at zero.
We claim that
\begin{equation}\label{C-flat-input}
|DZ_c|^2\le C_\lambda
\left(\frac{t^P}{q}\Phi|H|^2+t^P\Phi'|Dq|^2\right)\mathbf1_{\{q>\lambda\}},
\qquad |Z_c|^2\le C(1+q)^p .
\end{equation}
The second energy coefficient is bounded above by the corresponding full matrix energy coefficient in $\mathcal E_\eta$.
On $0<t\le\lambda$, the size of $q$ is comparable to a positive constant depending on $\lambda$, while $\Phi\asymp_\lambda t^\ell$ and $\Phi'\asymp_\lambda t^{\ell-1}$.
The magnitude of $Z_c$ is $(q\Phi)^{1/c}$ and its direction is $z/q$.
The square of the radial derivative factor is therefore at most $C_\lambda t^{2\ell/c-2}$, and the squared tangential factor is at most $C_\lambda t^{2\ell/c}$.
The first is paid by $t^P\Phi'$ since $2\ell/c-2\ge P+\ell-1$, and the second by $t^P\Phi/q$ since $2\ell/c\ge P+\ell$.
Both follow from $c\le c_*$.
On $t\ge\lambda$, the quantities $t$ and $q$ are comparable, $\Phi$ is bounded above and below, and $q\Phi'$ is bounded.
The squared derivative factors are then at most $Cq^{2/c-2}\le C_\lambda q^{p-2}$ since $c\ge a$, which is paid by $t^P\Phi/q$.
The magnitude bound in \eqref{C-flat-input} follows from $\Phi\le1$ and $2/c\le p$.
The map defining $Z_c$ is continuously differentiable at the flat threshold because $\ell/c>1$.
Its derivative has at most the natural weighted growth at infinity, so the ordinary Sobolev chain rule with amplitude truncation applies to each fixed regularized solution and proves \eqref{C-flat-input} in the weak sense.

The compact field $Y=\eta^{2/c}Z_c$ satisfies $T_c(Y)=\eta^2\Phi z$ and
\begin{equation*}
\|Y\|_{W^{1,2}}^2\le C_\lambda\left(\mathcal E_\eta+
\int(\eta^2+|D\eta|^2)(1+q)^p\right).
\end{equation*}
Lemma~\ref{B-power-transfer} gives for $0<c<1$, $1\le k<\infty$, $ck\le2$, and compactly supported $Y\in W^{1,2}(\R^n)$,
\begin{equation*}
\|T_c(Y)\|_{W^{c,k}}\le C|\{Y\ne0\}|^{1/k-c/2}\|Y\|_{W^{1,2}}^c.
\end{equation*}
We use this strong fractional estimate in place of the supremum-of-differences estimate in \cite[Equation (5.19)]{AGP}.
If $b\ge p'$ and $d\le b$, take $c=a$, $k=b'$ (with $k=1$ for $b=\infty$), and pair the test in $B^a_{k,k}=W^{a,k}$ against $Df_j\in B^{-a}_{b,b}$.
This is valid also at $b=\infty$ by the direct dyadic $\ell^\infty,\ell^1$ pairing.
If $b>p'$, choose instead $a<c<\min(1,c_*,2/k)$.
Then the strict-order embedding $W^{c,k}\subset B^a_{k,1}$ pays the pairing against $Df_j\in B^{-a}_{b,\infty}$ for every source fine index.
The source work in either case is bounded by a fixed source norm times a power $c/2<1$ of the energy plus the ordinary cutoff energy.
Young's inequality absorbs it in \eqref{C-flat-energy}; the volume norms and source norms are uniform in $j$.
This proves a uniform bound on $\mathcal E_\eta$ for all the asserted positive parameters so far.

\par\smallskip\noindent\textbf{The target and its weak limit.}\par
In the warm set the radial eigenvalue of the derivative of $\mathcal V_\lambda$ is $G_\lambda'(t)$ and the tangential eigenvalue is $G_\lambda(t)/q$.
The radial square equals $t^P\Phi/q$ exactly.
The defining integral gives $G_\lambda(t)\le(2/p)tG_\lambda'(t)$ by extracting the increasing factor $(\omega/(\omega+\lambda))^{1+1/P}$.
The tangential square is therefore bounded by the radial square times $(4/p^2)(t/q)^2$.
The resulting Sobolev derivative estimate, with zero contribution on the flat region, is also \cite[Equation (5.28)]{AGP}.
Hence $\int\eta^2|D[\mathcal V_\lambda(Dv_j)]|^2\le C\mathcal E_\eta$ uniformly.
Weak compactness and the strong comparison convergence prove the claimed positive results.

\par\smallskip\noindent\textbf{The planar improvement.}\par
We now apply Lemma~\ref{C-multiplier} with $\gamma=m$, one power above the general-dimensional weight $\gamma=\ell$.
Let $n=2$, $m=\ell+1=2+2/P$, and keep $\lambda>0$ fixed.

In the preceding regularization set $z=Dv$, $H=D^2v$, $q=|z|$, $t=(q-\lambda)_+$, $B=D_zA_{\lambda,\varepsilon}(z)$, and now use $\Phi=(t/q)^m$ on the warm set and zero on the flat set.
Keep the full differentiated energy
\begin{equation*}
 E=\int\eta^2 e,\qquad e=\Phi\sum_i \langle B D z_i,Dz_i\rangle+q\Phi'\langle B Dq,Dq\rangle
\end{equation*}
on $t>0$, with $e=0$ otherwise.
This is a nonnegative energy.
Testing the regularized differentiated equation as above yields
\begin{equation*}
 E\le C\int|D\eta|^2(1+q)^p+C\left|\int Df_j\cdot\eta^2\Phi z\right|.
\end{equation*}
The cutoff is absorbed in the full first term; the second term costs nothing to retain.
For $0<t\le2\lambda$, Lemma~\ref{C-multiplier} gives \eqref{C-multiplier-components} with $\gamma=m$; in the plane write $\tau$ for the unit tangent perpendicular to $\nu=z/q$.
By the explicit integral defining $G_\lambda$, $(G_\lambda')^2=t^P(t/q)^\ell/q\asymp_\lambda t^{P+\ell}$ and $(G_\lambda/q)^2\lesssim_\lambda t^{P+\ell+2}$ on this range.
Hence $|D[\mathcal V_\lambda(z)]|^2\le C_\lambda e$, including the mixed component since $P+m-1=P+\ell$.
For $t\ge\lambda$, $\Phi\asymp1$, $t\asymp q$, and $e\ge c_\lambda q^{p-2}|H|^2$, which also pays the target derivatives.
The Sobolev chain rule and flat-set passage are justified by the same regularized chain rule used above; $m>1$ and the target is continuously differentiable across the threshold.
\par\smallskip\noindent\textbf{Local explicit divergence.}\par
Let $\chi$ be a smooth scalar cutoff equal to one for $t\le\lambda$ and zero for $t\ge2\lambda$, and split $X=\eta^2\Phi z$ into $X_{\rm lo}=\chi X$ and $X_{\rm hi}=(1-\chi)X$.
The energy and $M=1+\int_{\mathrm{supp}\,\eta}(1+q)^p(1+|D\eta|^2)$ give $\|X_{\rm hi}\|_{W^{1,2}}^2\le C_\lambda(E+M)$, since its derivatives only occur where $t\ge\lambda$.
Here and below extend compact tests by zero.
The localized divergence is controlled by \eqref{C-multiplier-div} with $\gamma=m$.
If $m\ge P$, it follows that $\|\operatorname{div}X\|_2^2\le C_\lambda(E+M)$.
The embedding $B^\beta_{p',2}\hookrightarrow L^2$ in two dimensions follows by Bernstein and Plancherel.
Pairing $f_j$ with $\operatorname{div}X$ and then absorbing $E^{1/2}$ proves the positive result for $m\ge P$, equivalently $p\le2+\sqrt3$.
\par\smallskip\noindent\textbf{Small amplitudes and the endpoint when $m<P$.}\par
Set $k=1+P/m$, so $2<k<p$, and $k'=1+m/P=(p^2+1)/P^2$.
Let $R_j=\Delta_j|D|^{-1}\operatorname{div}$, $j\ge0$, use smooth annular Littlewood--Paley projections, and put the remaining low frequencies in a separate smooth ball.
Each $R_j$ maps vector-valued $L^\infty$ to scalar $L^\infty$ uniformly, since the smooth annular multiplier has a uniformly integrable convolution kernel.
For $h>0$, decompose $X_{\rm lo}=X^h+X_h$ by setting $X^h=\theta(t/s)\chi X$, $s=(h/K)^{1/m}$, where $\theta$ vanishes on $[0,1]$, equals one on $[2,\infty)$ and is smooth.
Choose $K\ge 2^{m+1}C_RC_\lambda$, where $C_R=\sup_{j\ge0}\|R_j\|_{L^\infty\to L^\infty}$ and $|X_h|\le C_\lambda(2s)^m$; this guarantees $\|R_jX_h\|_\infty\le h/2$ for every $j$.
The multiplier $S=\theta(t/s)\chi(t)$ satisfies the uniform cutoff hypotheses above and is zero until $t\ge s$.
Chebyshev and the annular Plancherel inequality give
\begin{align*}
 \sum_{j\ge0}2^{2j}\|R_j X_{\rm lo}\|_k^k
 &\le C\int_0^\infty h^{k-3}\sum_{j\ge0}2^{2j}\|R_jX^h\|_2^2\,dh\\
 &\le C\int_0^\infty h^{k-3}\|\operatorname{div} X^h\|_2^2\,dh .
\end{align*}
Indeed, by the uniform $L^\infty$ bound for $R_j$, the measure of $\{|R_jX_{\rm lo}|>h\}$ is at most $4h^{-2}\|R_jX^h\|_2^2$.
Integrating $kh^{k-1}$ times this bound and summing the nonnegative terms proves the first line by Tonelli.
For a fixed $h$, the Fourier multiplier $2^j|D|^{-1}\Delta_j$ is uniformly bounded on its annulus; bounded overlap and Plancherel give $\sum_{j\ge0}2^{2j}\|R_jX^h\|_2^2\le C\|\operatorname{div}X^h\|_2^2$.
At each warm point contributing on the last line, $0<h\le Kt^m$ and $0<t\le2\lambda$.
Tonelli gives the energy factor $t^{m-P+m(k-2)}=1$ and the cutoff factor $t^{2m+m(k-2)}=t^{mk}$, bounded here.
Thus the last line is at most $C_\lambda(E+M)$.
By two-dimensional Bernstein, with $a=2/p$, one has
\begin{equation*}
 2^{aj}\|R_j X_{\rm lo}\|_p\le C 2^{2j/k}\|R_j X_{\rm lo}\|_k.
\end{equation*}
This follows since $k\le p$, and shows the $\ell^k$ bound for the test.
More directly, $\Delta_j\operatorname{div}X_{\rm lo}=|D|R_j X_{\rm lo}$ on the annulus gives $\|\operatorname{div}X_{\rm lo}\|_{B^{-\beta}_{p,k}}\le C_\lambda[(E+M)^{1/k}+M^{1/2}]$, using the elementary $L^2$ bound of $X_{\rm lo}$ for the separate low ball.
The high-threshold component satisfies the same Besov norm bound with exponent $1/2$, since $\operatorname{div}X_{\rm hi}\in L^2$, $2(1/2-1/p)=\beta$, and $\ell^2\subset\ell^k$.
Besov duality therefore controls the source work for $d\le k'$.
Since both powers of $E$ are strictly less than one, Young's inequality gives a regularization-independent target bound.
Strong $L^2$ convergence of the activated field from AGP, as above, completes the proof.

\begin{remark}[Origin of the planar threshold]\label{C-threshold-meaning}
The mixed derivative of the AGP field near activation has squared weight $t^{P+\ell}$.
The mixed coefficient in \eqref{C-multiplier-components} consequently permits $\gamma\le\ell+1=m$.
In contrast, an unweighted $L^2$ source pairing in \eqref{C-multiplier-div} asks for $\gamma\ge P$.
These requirements are compatible precisely when $p\le2+\sqrt3$.
When $m<P$, the remaining factor $t^{m-P}$ is removed by the layer-cake argument, yielding $k'=1+m/P$.
The same restriction appears in the activation theorem below, since $h_*=1+p/2+1/P=(P+m+1)/2$ and $h_*\ge P+1/2$ exactly when $m\ge P$.
For the conical counterexample the activated magnitude is homogeneous of degree zero on each core annulus, so its squared gradient has radial integral $\int \rho^{n-3}\,d\rho$.
Only in two dimensions does this give the logarithmic amplification used below; the higher-dimensional sharpness instead follows from disjoint bumps.
\end{remark}

\par\smallskip\noindent\textbf{Negative parameter regions for fixed positive threshold.}\par
For dimensions $n\ge3$, take a smooth compactly supported scalar profile $\phi$ on the unit ball with $|D\phi|>\lambda$ somewhere.
Its target field is a nonzero compactly supported nonconstant field of positive finite derivative energy.
Its source profile $-\Div A_\lambda(D\phi)$ is bounded and H\"older continuous of order $\gamma=\min(1,p-2)>\beta$, by the local H\"older continuity of $D_zA_\lambda$ and the smooth profile.
On disjoint radius-$\ell_j$ balls, $\ell_j=2^{-j}$, place $M_j=\lfloor\ell_j^{-(n-2)}/j\rfloor$ translated profiles scaled as $\ell_j\phi((x-x_{j,i})/\ell_j)$, for all sufficiently large $j$.
The generation cubes have side bounded by $C(M_j+1)^{1/n}\ell_j$; their side lengths are summable and they may be packed in a fixed interior ball accumulating at an interior point.
The sum has bounded gradient and is the strong $W^{1,p}$ limit of its finite partial sums.
The source equals the sum of the source blocks distributionally, by convergence of the bounded-gradient flux.
Each generation has target derivative energy comparable to $1/j$.
The normalized Besov sequence at the critical smoothness is bounded by $C j^{-1/b}\ell_j^{2(1/b-1/p')}$.
Indeed the $L^b$ block norm is at most $C\ell_j^{-1}(M_j\ell_j^n)^{1/b}$ and the translation increment costs at most an extra factor $C\min(1,(|h|/\ell_j)^\gamma)$.
The increment estimate follows from disjointness of the original supports and of their translates, so at most two terms are active at each point.
The general difference estimate is the convolution of the scaled sequence with an exponentially summable kernel of rates $\gamma-\beta$ and $\beta$.
This sequence is summable in $\ell^1$ for every $b<p'$ and in every $\ell^d$ with $d>p'$ at $b=p'$.
Therefore the source lies in the excluded data classes while the derivative energy diverges.

For $n=2$ and $b<p'$, use one of these fixed-amplitude bumps per scale; the energy per bump is a positive constant and the normalized Besov sequence is bounded by $C\ell_j^{2(1/b-1/p')}$.
For $n=2$ and $b=p',d>2$, take an affine background of gradient $z_0$ with $|z_0|>\lambda+1+\|D\phi\|_\infty$ and add one bump of amplitude $\ell_j j^{-1/2}$ at each scale.
The gradient range stays in a fixed strictly warm annulus, where both constitutive derivatives are smooth and uniformly invertible.
The same scaling yields energy at least $c/j$ and normalized source sequence bounded by $Cj^{-1/2}$, in every $\ell^d$ with $d>2$.
The source derivative increment bound in this warm annulus follows from the ordinary smooth profile derivative bounds with the factor $j^{-1/2}$.
All source blocks sum in $L^b$ since their norm bounds have the additional exponentially decaying factor $\ell_j^\beta$.
In all cases the sum source defines the desired weak equation, since the bounded-gradient flux converges as above.
A locally Sobolev target field would have the computed classical derivatives on each smooth support and thus could not have infinite derivative energy in every neighbourhood of the interior accumulation point.
This proves the negative assertions other than the additional planar obstruction below.

\subsection{Oscillating cones and sharpness at the planar endpoint}
Throughout this proof let $\lambda>0$, $p>2$, $P=p-1$, $r_*=p/P$, $\sigma=1-2/p=2/r_*-1$, $m=2+2/P$, $a(q)=(q-\lambda)_+^P$, and $G=G_\lambda$.
\begin{proposition}[Sharp oscillating-cone obstruction]\label{C-conical-sharp}
There is a compactly supported Lipschitz function $u$ on the plane whose actual forcing $f$ belongs simultaneously to $B^\sigma_{r_*,d}(\mathbb R^2)$ for every $d>d_0=(p^2+1)/(p-1)^2=1+m/P$, including $d=\infty$, such that
\begin{equation*}
 -\operatorname{div}\!\left(a(|Du|)\frac{Du}{|Du|}\right)=f
 \quad\hbox{weakly},\qquad
 \mathcal V_\lambda(Du)\notin W^{1,2}_{\mathrm{loc}}(\mathbb R^2).
\end{equation*}
The flux is taken to be zero in the cold set.
In particular, when $p>2+\sqrt3$ the obstruction includes the previously intermediate range above $d_0<2$.

\end{proposition}

\begin{lemma}[Nonconstant cones with isotropic forcing]\label{C-conical-profiles}
There are $s_i\downarrow0$ and smooth $2\pi$-periodic profiles $w=w_i$ such that the degree-one function $v=\rho w(\theta)$ on the punctured plane satisfies
\begin{equation*}
 -\operatorname{div}(a(|Dv|)Dv/|Dv|)=-s_i^P/\rho .
\end{equation*}
Writing $s=s_i$, one has $c s\le |Dv|-\lambda\le Cs$, $w+w''\ge c>0$, and $\int_0^{2\pi}|w'|^2\,d\theta\ge c s$.
In fact $w=\lambda+s+s e_s(\theta/\sqrt s)$, where $e_s$ and its first four derivatives are bounded by $C\varepsilon$ for a fixed arbitrarily small positive amplitude $\varepsilon$.
\end{lemma}
\begin{proof}
Set $y=\theta/\sqrt s$, $w=\lambda+s W(y)$, $V=W_y$, and define
\begin{align*}
 Q&=((\lambda+sW)^2+s V^2)^{1/2},&
 H&=(Q-\lambda)/s=(2\lambda W+sW^2+V^2)/(Q+\lambda),\\
 F_s(W,V)&=H^P V/Q,&
 D_s(W,V)&=H^P(\lambda+sW)/Q .
\end{align*}
These expressions extend smoothly to $s=0$ near $(W,V)=(1,0)$, where $H>0$, $F_{s,V}>0$.
The flux in polar coordinates has components $s^P H^P(w,\sqrt{s}V)/Q$.
Its divergence equals $s^P/\rho$ precisely when $(F_s(W,V))_y+D_s(W,V)=1$, or
\begin{equation*}
 W_y=V,\qquad V_y=(1-D_s-F_{s,W}V)/F_{s,V}.
\end{equation*}
The right side of the second equation is even in $V$.
The equilibrium is $(1,0)$, and its linear second equation is $V_y=-P(\lambda+s)(W-1)$, with no linear $V$ term.
Indeed $D_s(W,0)=W^P$ near $1$ and $F_{s,V}(1,0)=1/(\lambda+s)$.

Fix an amplitude $0<\varepsilon\le\varepsilon_0$, where $\varepsilon_0$ will be chosen independently of $s$ on a compact interval $[0,s_0]$.
Start at $(W,V)=(1+\varepsilon,0)$.
After dividing $(W-1,V)$ by $\varepsilon$, the systems extend smoothly to $\varepsilon=0$ with initial state $(1,0)$ and harmonic oscillator frequency $\omega_s=\sqrt{P(\lambda+s)}$.
By smooth dependence of ordinary differential equations on a common bounded time interval, the trajectories and their derivatives converge uniformly to $(\cos(\omega_sy),-\omega_s\sin(\omega_s y))$ there as $\varepsilon\downarrow0$, uniformly for $s$ in a small closed interval containing $0$.
The second component crosses zero transversely near $\pi/\omega_s$.
The implicit function theorem gives a positive continuous half-period $\ell_s$ there for fixed small $\varepsilon$.
Reversibility at $y=0$ and $y=\ell_s$ gives a smooth periodic orbit of period $L_s=2\ell_s$.
It has mean $V^2$ bounded below by $c\varepsilon^2$ (so the final energy constant may depend on the fixed amplitude) and the asserted bounds for $W-1$ and its derivatives by the smooth ODE.
All constants are uniform for small $s$.
In particular $L_s$ is bounded above and away from zero.
For every sufficiently large integer $N$ the continuous function $\sqrt{s}L_s$ takes the value $2\pi/N$ between $s=0$ and a fixed small positive $s$.
Any choices of such solutions tend to zero, so a decreasing subsequence exists.
The resulting profiles close after $N$ periods in $\theta$.
Here $w+w''=\lambda+sW+W_{yy}\ge\lambda/2$ for small $\varepsilon,s$, and $H$ remains bounded above and below by positive constants.
Finally $w'=\sqrt{s}V$ is nontrivial in the claimed mean.
\end{proof}

On every such cone $q=|Dv|=(w^2+(w')^2)^{1/2}$, whence
\begin{equation*}
 q_\theta=(w+w'')w'/q,\qquad
 \int_0^{2\pi} |(G(q-\lambda))_\theta|^2\,d\theta\ge c\,s^{p+2/P+1}=c\,s^{P+m}.
\end{equation*}
This directly tests the magnitude of the published activated field, not a stronger intermediate quantity.
For any annulus $r_1<\rho<r_2$ its squared Dirichlet integral is at least $c\,s^{P+m}\log(r_2/r_1)$.

\begin{lemma}[Compact packets]\label{C-conical-packets}
For any index $s$ above and sufficiently small $R<1/32$ there is a smooth compactly supported $U_{s,R}$ on $B_6$ with uniformly bounded gradient and actual smooth source $F_{s,R}$ supported there.
On $4R<\rho<1$ it equals $\rho w(\theta)$ up to an additive constant.
For every fixed finite $d\ge1$,
\begin{equation*}
 \|F_{s,R}\|_{B^\sigma_{r_*,d}(\mathbb R^2)}
 \le C_d\left[s^P(1+|\log R|)^{1/d}+s^{P-\sigma/2}\right].
\end{equation*}
\end{lemma}
\begin{proof}
First choose a radial base $u_0$ with nonnegative smooth radial derivative $q_0$.
Keep $q_0=0$ near zero, increase it to $\lambda$ by $\rho=R$ entirely in the cold range, and increase it from $\lambda$ to $\lambda+s$ on $[R,2R]$ by adding $s$ times a fixed smooth step rescaled to that interval.
Keep $q_0=\lambda+s$ through $\rho=2$, lower it to $\lambda$ on $[2,3]$ by a reflected smooth step and then lower it to zero on $[3,4]$ in the cold range.
For every $p>2$, including nonintegral $P$, the small activation can be chosen so that its $P$th power is smooth after extension by zero across the interface.
For example, use a fixed step built from $b(x)=e^{-1/x}{\bf1}_{x>0}$ by $b(x)/(b(x)+b(1-x))$ on the rescaled unit transition interval.
Subtract the constant value of $u_0$ outside $B_4$.
On scaling a warm radial transition to radius one, its source and first derivative are bounded by $Cs^P$ since the radial source is $-(a(q_0))'-a(q_0)/\rho$; the cold transitions have zero flux.
Add to the base $\rho(w-\lambda-s)\chi_R(\rho)$, where $\chi_R$ increases smoothly from zero to one on $[3R,4R]$, equals one through $\rho=1$, and decreases smoothly to zero on $[1,2]$.
Use fixed rescaled cutoffs on the two annuli.
The result is smooth, compactly supported and equal to the cone up to a constant on the designated annulus.

For each angular transition with characteristic radius $b=R$ or $1$, set $l=\rho/b$ and $y=\theta/\sqrt s$.
In these variables, on a fixed compact interval of $l$ away from zero the radial and angular components of the gradient have the forms
\begin{equation*}
 U_\rho=\lambda+s+s Z_1(l,y),\qquad U_\theta/\rho=\sqrt s Z_2(l,y)
\end{equation*}
with $Z_i=O(\varepsilon)$ and uniformly bounded derivatives of orders through three there.
Rationalization gives $t=q-\lambda=s\,H_*(l,y)$ with $H_*$ and its required derivatives bounded and $H_*\ge1/2$, after a small fixed choice of $\varepsilon$; all powers of $H_*$ below are therefore smooth for every real $P>1$.
The polar flux components consequently have forms $s^P Z_3(l,y)$ and $s^{P+1/2} Z_4(l,y)$ with uniformly bounded smooth coefficients and the derivatives needed below.
Explicitly, writing $F_\rho=s^P Z_3$ and $F_\theta=s^{P+1/2}Z_4$, we obtain
\begin{equation*}
\operatorname{div}F=\frac1\rho\partial_\rho(\rho F_\rho)+\frac1\rho\partial_\theta F_\theta
=\frac{s^P}{b}\left(\partial_l Z_3+\frac{Z_3+\partial_yZ_4}{l}\right).
\end{equation*}
One more physical derivative costs at most $C/(b\sqrt{s})$.
It follows that the actual source and its physical gradient are bounded by $Cs^P/b$ and $Cs^{P-1/2}/b^2$.
All these source identities are identities of smooth functions, including across the joins.

For completeness, split the actual source into a smooth cutoff of $-s^P/\rho$ on $4R<\rho<1$ and two end remainders at radii comparable to $R$ and $1$.
The radial part can be chosen equal to $-s^P/\rho$ on $[4R,1]$, supported in $[3R,2]$, with magnitude and gradient at most $Cs^P/(R+\rho)$ and $Cs^P/(R+\rho)^2$.
For its modulus $\omega_{r_*}(\cdot,\delta)$ in $L^{r_*}$, when $\delta<R$ use its global gradient norm to get $Cs^P\delta R^{\sigma-1}$.
For $R\le\delta\le1$, split $|x|\le2\delta$ and $|x|>2\delta$ for translations of size at most $\delta$; individual integrals of $(R+\rho)^{-r_*}$ on $B_{3\delta}$ and the integrated bound $C\delta^{r_*}\rho^{-2r_*}$ outside $B_{2\delta}$ both give $\omega_{r_*}\le Cs^P\delta^\sigma$.
Its $L^{r_*}$ norm is $O(s^P)$ because $1<r_*<2$.
The inhomogeneous difference norm thus gives the logarithmic term stated above.

Each end remainder $D$ has support area at most $Cb^2$, amplitude $Cs^P/b$, and Lipschitz constant $Cs^{P-1/2}/b^2$.
Consequently $\omega_{r_*}(D,\delta)\le C s^P b^{2/r_*-1}\min(1,\delta/(b\sqrt s))$, by the $L^{r_*}$ norms of $D$ and $\nabla D$.
Integrating the difference norm gives $C s^{P-\sigma/2}$ since $2/r_*-1=\sigma$ and $0<\sigma<1$.
Its inhomogeneous $L^{r_*}$ term is smaller.
This proves the packet estimate uniformly in $s,R$.
\end{proof}

\begin{proof}[Completion of the counterexample]
Select a single decreasing subsequence of the permitted modes with $s_i\le2^{-i}$, independently of $d$, and put $R_i=2^{-\lceil s_i^{-(P+m)}\rceil}$.
Each packet contributes at least a fixed positive amount to the squared Dirichlet integral of $G(t)$ on its cone annulus.
For every fixed finite $d>d_0$ its source norm is bounded by $C_d(s_i^{P-(P+m)/d}+s_i^{P-\sigma/2})$, which is summable over this same subsequence because both exponents are positive.
Membership for $d=\infty$ follows by the embedding in the fine index.
Choose disjoint balls $B(x_i,6b_i)$ inside $B_{1/2}$, with $0<b_i\le1$, converging to the origin and with the origin outside all closed balls.
Define
\begin{equation*}
 u(x)=\sum_i b_i U_{s_i,R_i}((x-x_i)/b_i),\qquad
 f(x)=\sum_i b_i^{-1}F_{s_i,R_i}((x-x_i)/b_i).
\end{equation*}
For $F_i(x)=b_i^{-1}F((x-x_i)/b_i)$, the translation modulus is $\omega_{r_*}(F_i,\delta)=b_i^{2/r_*-1}\omega_{r_*}(F,\delta/b_i)=b_i^\sigma\omega_{r_*}(F,\delta/b_i)$.
Thus $\int_0^1 [\delta^{-\sigma}\omega_{r_*}(F_i,\delta)]^d\,d\delta/\delta=\int_0^{1/b_i}[r^{-\sigma}\omega_{r_*}(F,r)]^d\,dr/r$; the $L^{r_*}$ term is multiplied by $b_i^\sigma$.
Equivalently, the inhomogeneous integral in translations after dilation over scales larger than the original unit scale is bounded by the original $L^{r_*}$ norm, using $\sigma>0$.
Thus the source series converges in the asserted inhomogeneous Besov space.
The partial sums for $u$ have a common global Lipschitz bound by disjointness, and converge uniformly because the compact packets have uniform amplitude and $b_i\to0$.
The associated fluxes converge in $L^1$ on compact sets by boundedness and disjoint supports.
The finite sums solve the distributional equation since every packet vanishes near its own supporting boundary.
Passing to the limit proves the weak equation with no singular measure at the accumulation point.

Finally the two-dimensional squared Dirichlet integral on every rescaled cone annulus is unchanged by its isotropic dilation.
If $\mathcal V_\lambda(Du)$ were locally in $W^{1,2}$, its Euclidean magnitude $G(t)$ would have the same local Sobolev membership by the Lipschitz composition rule.
On every smooth packet annulus the weak and classical derivatives of that magnitude must agree.
Their squared integrals summed in $B_1$ are infinite by the fixed lower bound on each disjoint annulus.
In fact the activated field has a continuous representative: on packet $i$ its magnitude is at most $G(Cs_i)$, which tends to zero at the accumulation point, and each packet by itself is continuous with zero boundary values.
This contradiction proves the result.
\end{proof}

\subsection{Square-integrable sources and the activation power}\label{C-L2-section}
Let $n\ge2$, $p>2$, $P=p-1$, and $\lambda>0$.
Write $q=|z|$, $t=(q-\lambda)_+$, $\nu=z/q$ when $q>0$, and $A_\lambda(z)=t^P\nu$ (zero on the flat region).
To separate the power at activation from growth at infinity put
\begin{equation*}
 Z_h(z)=t^h q^{p/2-h}\nu\quad(q>\lambda),\qquad Z_h=0\quad(q\le\lambda),\qquad h>0 .
\end{equation*}
\begin{theorem}[Sharp activation power for $L^2$ sources]\label{C-L2-activation}
The implication $f\in L^2_{\rm loc}\Longrightarrow Z_h(Du)\in W^{1,2}_{\rm loc}$ holds for every scalar local weak solution of $-\operatorname{div}A_\lambda(Du)=f$ if and only if $h\ge P+1/2$.
For each $h<P+1/2$ there is a counterexample with bounded continuous gradient and a bounded H\"older continuous source.
In particular, for every $p>2$ the physical flux $A_\lambda(Du)$ need not be in $W^{1,2}_{\rm loc}$, even with $f\in C^{0,\theta}$ for any prescribed $0<\theta<\min\{p-2,1/(2P)\}$.
\end{theorem}
The last assertion, obtained by taking $h=P$, gives a negative answer to the $L^2$ physical-flux question posed in the paragraph immediately following Remark~1.3 of \cite{AGP}.
It is distinct from the optimal fine index for their activated field under critical Besov data.

\par\smallskip\noindent\textbf{Sufficiency.}\par
Use the smooth-source approximants $v_j$ on an interior ball given by the regularization $A_\lambda(z)+\epsilon_j(1+q^2)^{(p-2)/2}z$.
Propositions 4.2--4.3 of \cite{AGP} give uniform local $p$-energy and strong $L^2$ convergence of their activated fields $\mathcal V_\lambda(Dv_j)$ to $\mathcal V_\lambda(Du)$.
Smooth sources converging to $f$ in $L^2$ meet the required energy-dual convergence since $p>2$.
Put $H=D^2v_j$, $z=Dv_j$, and let $B$ be the derivative of the regularized constitutive law.
On the active set take the multiplier $\Phi=(t/q)^P$, set to zero otherwise.
In the differentiated identity test the $i$th differentiated equation with $\eta^2\Phi z_i$ and sum.
The fixed-regularization natural Sobolev estimate and the $C^1$ cutoff across $t=0$ justify the tests by amplitude truncation as in \cite{AGP}.
For $0\le\eta\le1$ smooth and compactly supported the resulting inequality is
\begin{align*}
 E&=\int\eta^2 e,\qquad e=\Phi\sum_i\langle B Dz_i,Dz_i\rangle
      +q\Phi'\langle B Dq,Dq\rangle,\\
 E&\le C\int|D\eta|^2(1+q)^p+C\left|\int f_j\,\operatorname{div}(\eta^2\Phi z)\right|.
\end{align*}
The two terms in $e$ are zero on the flat region.
Indeed $\sum_i z_i Dz_i=qDq$; the spatial cutoff is paid by Cauchy--Schwarz in the first positive matrix form.
Write $a=H_{\nu\nu}$, $b=H_{\nu T}$, and $C_T=H_{TT}$ for the normal, mixed and tangential parts.
Apply Lemma~\ref{C-multiplier} with $\gamma=P$: \eqref{C-multiplier-components} gives the weights $t^{2P-2},t^{2P-1},t^{2P}$, respectively, and \eqref{C-multiplier-div} has no singular factor.
On $t\ge\lambda$, $q\asymp t$, $\Phi\asymp1$, $q\Phi'$ is bounded, and the divergence is again controlled by $C_\lambda e^{1/2}$ before the spatial cutoff.
Cauchy--Schwarz and Young's inequality for the source and cutoff terms give a uniform bound on $E$ using $\|f_j\|_2$ and the local $p$-energies.

Near activation the squared radial and tangential derivative factors of $Z_h$ are bounded by $C_\lambda t^{2h-2}$ and $C_\lambda t^{2h}$.
The mixed Hessian enters with both factors and is controlled by $t^{2P-1}|b|^2$ when $2h-2\ge2P-1$; the normal and purely tangential contributions are then paid as well.
For $t\ge\lambda$ both squared derivative factors are bounded by $C_{p,h,\lambda}q^{p-2}$.
It follows that $\int\eta^2|DZ_h(Dv_j)|^2\le CE$, while the fields have uniform $L^2$ bounds by their natural growth.
The Sobolev chain rule applies on the approximants by the same amplitude truncation, since the bounds at infinity are those of the natural field.
Every $Z_h$ is a continuous radial function of $\mathcal V_\lambda$, including at zero: the magnitude of $\mathcal V_\lambda$ is strictly increasing in $t>0$, with inverse continuous to zero.
The strong comparison convergence gives almost-everywhere convergence along a subsequence; this identifies the weak Sobolev limit without claiming gradient convergence on the flat set.

\par\smallskip\noindent\textbf{Sharp necessity.}\par
First work in two dimensions with $1/2<h<P+1/2$.
For the physical flux take $h=P$.
Choose $h<\xi<P+1/2$, and for large $j$ take
\begin{equation*}
 s_j=2^{-j},\qquad r_j=s_j^\xi,\qquad M_j=\left\lfloor s_j^{-(2h-1/2)}/j\right\rfloor .
\end{equation*}
In each of $M_j$ translated rectangles add to $\lambda x_1$ the bump
\begin{equation*}
 r_j\sqrt{s_j}\,\phi(y),\qquad
 y_1=\frac{\sqrt{s_j}(x_1-x_{j,i,1})}{r_j},\qquad y_2=\frac{x_2-x_{j,i,2}}{r_j}.
\end{equation*}
Here $\phi\in C_c^\infty((-1,1)^2)$ equals $y_1(1+y_2)$ near zero.
Each rectangle has area $4r_j^2/\sqrt{s_j}$ and long side $2r_j/\sqrt{s_j}$.
By a rectangular grid the entire generation fits in a square of side $C(\sqrt{M_j r_j^2/\sqrt{s_j}}+r_j/\sqrt{s_j})$.
These side lengths are summable since $\xi>h$ and $\xi>1/2$.
Place the disjoint squares in a fixed interior region accumulating at the origin.
The bump sum added to its affine background is $C^1$ with bounded gradient by disjointness and the uniform bound $C\sqrt{s_j}$ on gradient perturbations.

In one rectangle suppress indices and write $s=s_j$, $r=r_j$.
Then
\begin{equation*}
 z=(\lambda+s\phi_1,\sqrt{s}\phi_2),\quad q-\lambda=sw_s,\quad
 w_s=\frac{2\lambda\phi_1+s\phi_1^2+\phi_2^2}{q+\lambda}.
\end{equation*}
The denominators are positive and $w_s$ and its derivatives of any fixed order are uniformly bounded.
The source equals $s^{P+1/2}r^{-1}F_s(y)$, where
\begin{equation*}
 -F_s=\partial_1\big((w_s)_+^P(\lambda+s\phi_1)/q\big)
      +\partial_2\big((w_s)_+^P\phi_2/q\big).
\end{equation*}
The compactly supported zero extensions $F_s$ have uniformly bounded $C^{0,\gamma}$ norms with $\gamma=\min(1,P-1)$, by the uniform smoothness of $w_s,\phi,q$ and the local $C^{1,\gamma}$ regularity of $w\mapsto(w_+)^P$.
The individual rescaled sources have uniformly bounded $C^{0,\theta}$ seminorm if $\theta\le\gamma$ and $\xi(1+\theta)\le P+1/2$.
Their suprema tend to zero since $P+1/2>\xi$.
Disjointly supported zero extensions with a uniform H\"older constant have a H\"older constant at most twice as large for their sum.
The strong convergence of gradients and fluxes and the uniform convergence of the source sums prove the weak equation.
For $h=P$ an admissible $\xi>P$ exists for each $\theta<\min\{P-1,1/(2P)\}$; for any $h<P+1/2$ considered here some $\theta>0$ is possible.

On a fixed small square at zero in $y$ variables, $w_s,\partial_2w_s\ge c>0$, since $w_s$ converges smoothly there to $1+y_2+y_1^2/(2\lambda)$.
The $y_2$ derivative of the radial magnitude $t^h(\lambda+t)^{p/2-h}$ is therefore at least $c s^h$ there.
The same bound holds for $t^P=|A_\lambda(z)|$ with $h=P$.
Each rectangle contributes at least $c s_j^{2h-1/2}$ to the integral of the squared target derivative.
The aggregate diverges like $\sum_j 1/j$, ruling out local Sobolev membership on every neighborhood of the accumulation point.
For any omitted $0<h\le1/2$, choose $h_0\in(1/2,P+1/2)$; on the bounded gradient range of its counterexample $Z_{h_0}$ is a locally Lipschitz radial function of $Z_h$, since near activation $h_0>h$ and the cofactor $q^{p/2-h}$ is smooth and positive there.
This transfers failure downward.
Extension constantly in the remaining coordinates gives the same examples for all $n\ge2$.

\par\smallskip\noindent\textbf{The AGP field.}\par
The same proof classifies square-integrable data for the particular field $\mathcal V_\lambda$ in every dimension $n\ge2$.
Its radial derivative $G_\lambda'(t)=t^{p/2+1/P}(\lambda+t)^{-1-1/P}$ has order $t^{h_*-1}$ at activation, where $h_*=1+p/2+1/P$, and has order $q^{p/2-1}$ at infinity.
Its tangential derivative $G_\lambda(t)/q$ has respectively order $t^{h_*}$ and $q^{p/2-1}$.
These are exactly the two derivative comparisons used in the positive proof, and the lower radial derivative bound used on the warm subrectangles in the negative proof.
Since $h_*\ge P+1/2$ if and only if $2<p\le2+\sqrt3$, the universal implication $f\in L^2_{\rm loc}\Longrightarrow \mathcal V_\lambda(Du)\in W^{1,2}_{\rm loc}$ holds exactly in that range, for fixed $\lambda>0$.
This classifies square-integrable forcing; Theorem~\ref{C-flat} gives the separate classification on the critical planar Besov line.
The positive-threshold classification proved here is local and assumes $p>2$; its boundary analogue and the corresponding fine-index problem in the singular range $1<p<2$ are not addressed.

\section{Sharp source thresholds in the isotropic system}\label{B:sec:source-main}
\subsection{Statements for isotropic sources}\label{B-introduction}

We consider weak solutions of the isotropic system
\begin{equation}\label{B-equation}
-\diver\bigl(|Du|^{p-2}Du\bigr)=f
\qquad\text{in }\Omega\subset\RR^n,
\end{equation}
where $p>2$, $u:\Omega\to\RR^N$, and $n,N\ge1$.
All norms of vectors, matrices and higher-order arrays are Euclidean.
The divergence of a matrix is taken row by row.
Throughout the paper we write
\begin{equation*}
P=p-1,\qquad T_t(z)=|z|^{t-1}z,\qquad N_s(z)=T_{s/2}(z),
\end{equation*}
with zero values at $z=0$.
Thus $N_p(Du)$ is the natural field and $N_{2P}(Du)=|Du|^{p-2}Du$ is the physical stress.

We use the inhomogeneous Besov notation $B^\beta_{b,q}$ in this section (the fine index $q$ corresponds to $d$ in Section~\ref{C-flat-section}); the gradient magnitude in the present section is denoted by $Q$ or explicitly by $|Du|$.
The exponent $b$ measures spatial integrability and $q$ is the fine summability index.
For $0<\beta<1$ and $1\le b<\infty$,
$B^\beta_{b,b}=W^{\beta,b}$, with the strong Gagliardo seminorm.
Local spaces are defined by multiplication by smooth compactly supported functions.
On a Lipschitz domain we use restriction spaces, equivalently the usual intrinsic norms with a bounded extension operator.
Every assertion of exactness below concerns a universal implication for the indicated source class.
It is not a necessary condition on the data of each individual solution.

\begin{theorem}[The critical Besov range]\label{B-local}\label{B-critical-plane}
Let $P<s<2P$, and put
\begin{equation}\label{B-parameters}
r_0=\frac{s}{P},\qquad
\beta=\frac{2P}{s}-1,\qquad a=1-\beta.
\end{equation}
For $1\le b,q\le\infty$, the implication
\begin{equation*}
u\in W^{1,p}_{\loc}(\Omega;\RR^N),\quad
\eqref{B-equation},\quad f\in B^\beta_{b,q,\loc}
\quad\Longrightarrow\quad
N_s(Du)\in W^{1,2}_{\loc}
\end{equation*}
holds for every such weak solution if and only if
\begin{equation}\label{B-plane}
b\ge r_0,\qquad q\le b.
\end{equation}
At $b=\infty$ every fine index is allowed.
Outside \eqref{B-plane}, there are counterexamples with bounded gradients and bounded continuous sources which belong to every local H\"older class of order less than $\beta$.
\end{theorem}

At the natural power $s=p$, the critical order is $\beta=(p-2)/p$ and $r_0=p'$.
In particular,
\begin{equation*}
f\in W^{(p-2)/p,p'}_{\loc}
\quad\Longrightarrow\quad
|Du|^{(p-2)/2}Du\in W^{1,2}_{\loc}.
\end{equation*}
The exact fine-index cutoff at spatial exponent $p'$ is $q=p'$.

Here and below homogeneous Neumann conditions are understood variationally.
They are accompanied by $\int_\Omega f=0$ componentwise and the normalization $\int_\Omega u=0$.

\begin{theorem}[Global critical Besov range]\label{B-global}
Let $\Omega$ be a bounded connected $C^3$ domain or a bounded convex open set with nonempty interior.
Let $u\in W^{1,p}(\Omega;\RR^N)$ solve \eqref{B-equation} with homogeneous Dirichlet or homogeneous Neumann conditions.
Use \eqref{B-parameters}, and assume in addition that
\begin{equation}\label{B-energydual}
f\in L^d(\Omega;\RR^N)
\quad\text{for some }1<d<\infty
\quad\text{with } W^{1,p}(\Omega)\hookrightarrow L^{d'}(\Omega).
\end{equation}
Then the universal implication
\begin{equation*}
f\in B^\beta_{b,q}(\Omega;\RR^N)
\quad\Longrightarrow\quad N_s(Du)\in W^{1,2}(\Omega)
\end{equation*}
holds exactly for \eqref{B-plane}.
The excluded pairs already fail for bounded continuous sources supported in an interior ball of each fixed admissible domain, under either boundary condition.
\end{theorem}

Condition \eqref{B-energydual} records explicitly the energy-dual requirement used in the approximation.
It is automatic at $s=p$, $b=p'$.
More generally it follows from the source embedding on the positive plane if $p\ge n$, or if $p<n$ and $s\ge p(1-2/n)$.
No boundary vanishing condition on $f$ is required.

\begin{corollary}[H\"older and bounded sources]\label{B-holder}
Let $s>0$.
For $0<\theta\le1$, the exact universal range for
\begin{equation*}
f\in C^{0,\theta}_{\loc}
\quad\Longrightarrow\quad N_s(Du)\in W^{1,2}_{\loc}
\end{equation*}
is
\begin{equation}\label{B-holderrange}
s>P,\qquad s\ge\frac{2P}{1+\theta}.
\end{equation}
The same range is exact globally on the domains and homogeneous boundary problems of Theorem~\ref{B-global} for $f\in C^{0,\theta}(\overline\Omega;\RR^N)$.
For merely bounded local sources, the exact local range is $s\ge2P$, and failure below it occurs even for continuous sources.
In particular, the universal local conclusion $u\in W^{2,2}_{\loc}$ holds for H\"older sources exactly when $2<p\le2+\theta$ if $0<\theta<1$, and when $2<p<3$ for locally Lipschitz sources.
\end{corollary}

\begin{theorem}[Critical H\"older higher integrability]\label{B-higher}
Let $0<\theta<1$, $s_0=2P/(1+\theta)$ and $V=N_{s_0}(Du)$.
If $f\in C^{0,\theta}_{\loc}$, then, for every $B_{4r}\Subset\Omega$,
\begin{equation}\label{B-anchored}
\av_{B_r}|DV|^2
\le \frac{C}{r^2}\av_{B_{4r}}|V-(V)_{B_{4r}}|^2
+C[f]_{C^{0,\theta}(B_{4r})}^{2/(1+\theta)}.
\end{equation}
Consequently $V\in W^{1,2+\delta}_{\loc}$ for some $\delta=\delta(n,N,p,\theta)>0$.
For a fixed sufficiently large dilation $L$,
\begin{equation}\label{B-gehring}
\left(\av_{B_r}|DV|^{2+\delta}\right)^{2/(2+\delta)}
\le \frac{C}{r^2}\av_{B_{Lr}}|V-(V)_{B_{Lr}}|^2
+C[f]_{C^{0,\theta}(B_{Lr})}^{2/(1+\theta)}
\end{equation}
whenever $B_{Lr}\Subset\Omega$.
No positive gradient truncation or separate cost for the constant part of $f$ occurs.
The universal exponent cannot reach $(1+\theta)/\theta$.
\end{theorem}

The exact supremum of the higher-integrability exponents is not determined here.
In particular, the upper obstruction in Theorem~\ref{B-higher} is not a claim that every smaller exponent is available.

\begin{theorem}[The critical BV--Dini criterion]\label{B-dini}
Let $f\in BV_{\loc}(\Omega;\RR^N)\cap L^\infty_{\loc}(\Omega;\RR^N)$ and let $w:[0,1]\to[0,\infty)$ be continuous and nondecreasing.
Put
\begin{equation*}
L_w=w(1)+\int_0^1w(t)\,\frac{dt}{t}.
\end{equation*}
If $L_w<\infty$, then for $B\Subset\Omega$, $M\ge\sup_B|Du|$, $M>0$, and $\eta\in C^\infty_c(B)$,
\begin{equation}\label{B-diniestimate}
\int_{B\cap\{|Du|>0\}}\eta^2|Du|^{P-2}w(|Du|/M)|D^2u|^2
\le C(p)L_w\left(M^P\int_B|D\eta|^2+
\int_B\eta^2\,d|Df|\right).
\end{equation}
If the Dini integral diverges, the corresponding local Hessian integral can be infinite even for a constant source.
Thus bounded $BV$ sources have the exact universal power range $s>P$ for $N_s(Du)\in W^{1,2}_{\loc}$.
At $s=P$, the logarithmic weight $(\log(eM/|Du|))^{-\kappa}$ is sufficient exactly for $\kappa>1$.
\end{theorem}

The Hessian in \eqref{B-diniestimate} is the weak Hessian on the open set $\{|Du|>0\}$.
Its existence there follows from the stress regularity and the inverse-function chain rule.
No global boundary version of the BV--Dini estimate is asserted.

\subsubsection{Earlier results and the role of the source}

The physical-stress estimate of Cianchi and Maz'ya \cite{CM18,CM19} provides the bounded-source endpoint $s=2P$.
It is an input here, rather than a new estimate.
For the natural field, Brasco and Santambrogio \cite{BS} establish regularity under fractional differentiability strictly above $(p-2)/p$, and identify obstructions below this order.
Irving and Koch \cite[Remarks 1.4 and 1.7]{IK} discuss the critical Besov fine index $1$, the question of larger fine indices, and the limitations of earlier critical fractional arguments.
AGP \cite[Remark 1.3]{AGP} raise the related critical question for both $\lambda=0$ and $\lambda>0$, and identify a difficulty with the endpoint proof in \cite{ELS}.
At $s=p$, Theorem~\ref{B-local} provides the endpoint through strong fractional radial-power control rather than a borderline weak difference estimate.
Theorems~\ref{B-local} and \ref{B-global} concern the constant-coefficient isotropic system; they make no assertion for the larger operator classes in those works.

The strict power range $s>P$ is known for sufficiently integrable Sobolev sources.
In the vectorial setting, Sciunzi, Spadaro and Vuono \cite[Theorem 1.9]{SSV} obtain the local result for $W^{1,1}_{\loc}\cap L^q_{\loc}$ sources with $q>n$.
Related vectorial weighted estimates appear in \cite{MMSV}.
For scalar homogeneous Dirichlet and Neumann boundary problems, Spadaro and Vuono \cite[Theorem 1.1]{SV2026} obtained global weighted-field regularity for quasilinear constitutive laws with $W^{1,1}\cap L(\Omega)$ data, where $L(\Omega)$ is a Lorentz space for $n\ge3$ and a supercritical Lebesgue space for $n=2$.
Their result covers the strict power range $s>P$ for the scalar $p$-Laplacian under their data and domain hypotheses; the sharp critical Besov classification here concerns a different source condition.
Thus the Lipschitz-source strict power range alone is not new.
The points requiring further argument here are the critical H\"older equality, its anchored higher-integrability estimate, the exact Besov plane, and the measure-valued source pairing with its sharp Dini weight.

A common analytic ingredient is the estimate for radial powers in Lemma~\ref{B-power-transfer}.
The scalar subunit power endpoint $W^{1,r}\to W^{t,r/t}$ was established by Mironescu \cite{Mironescu}; see also \cite[Lemma 5.1]{Misk} for a translation-supremum estimate.
We give a direct proof for odd vector-valued radial powers, including $tq<r$ with the stated support factor.
The latter does not follow from an embedding between fractional Sobolev spaces of the same noninteger order and different integrability \cite{MironescuSickel}.

\subsection{Radial powers and local critical duality}\label{B-transfersection}

\begin{lemma}\label{B-transfer-transfer}\label{B-power-transfer}
Let $0<t<1$, $1\le q<\infty$, $r>1$, and $tq\le r$.
For every compactly supported $V\in W^{1,r}(\RR^n;\RR^d)$,
\begin{equation}\label{B-transfer-main}
[T_t(V)]_{W^{t,q}(\RR^n)}^q
\le C(n,d,t,q,r)\|DV\|_{L^r}^{tq}
|\{V\ne0\}|^{1-tq/r}.
\end{equation}
When $tq=r$ the last factor is one.
No assumption $tq>1$ is needed.
\end{lemma}
\begin{proof}
We first recall the direct one-dimensional estimate, not an embedding at fixed fractional order.
For a compactly supported bounded absolutely continuous $g:\RR\to\RR^d$ with $g'\in L^r$, put $A=\|g\|_\infty$ and $E=\{g\ne0\}$.
The centered maximal function gives
\begin{equation*}
|g(x)-g(y)|\le\min\{2A,2|x-y|\mathcal M(|g'|)(x)\}.
\end{equation*}
Only pairs with at least one point in $E$ contribute.
By symmetry and integration of the minimum in $y-x$,
\begin{equation*}
[g]_{W^{t,q}(\RR)}^q
\le C A^{q(1-t)}\int_E\mathcal M(|g'|)^{tq}
\le C A^{q(1-t)}\|g'\|_r^{tq}|E|^{1-tq/r}.
\end{equation*}
Partition $T_t(v)$ into dyadic shells
$g_k=\psi(2^{-k}|v|)T_t(v)$.
There are boundedly many active shells at each point and at each pair of points.
On a slightly enlarged shell $E_k$,
\begin{equation*}
\|g_k\|_\infty\le C2^{kt},
\qquad |g_k'|\le C2^{k(t-1)}|v'|\mathbf{1}_{E_k}.
\end{equation*}
All dyadic powers cancel in the previous estimate.
H\"older summation of
$(\int_{E_k}|v'|^r)^{tq/r}|E_k|^{1-tq/r}$ proves \eqref{B-transfer-main} in dimension one.
For $tq=r$ use ordinary summation instead.

Now fix a unit vector $e$ and write $x=y+se$, with $y\in e^\perp$.
The ACL property of $W^{1,r}$ yields $V_y(s)=V(y+se)\in W^{1,r}(\RR)$ on almost every line.
The compact support of $V$ gives finite support on these lines.
Apply the one-dimensional inequality and integrate over $y$.
H\"older's inequality, followed by Fubini, gives
\begin{equation*}
\int_{e^\perp}[T_t(V_y)]_{W^{t,q}(\RR)}^q\,dy
\le C\left(\int_{\RR^n}|\partial_e V|^r\right)^{tq/r}
|\{V\ne0\}|^{1-tq/r}.
\end{equation*}
The same expression, with no support factor, follows by Fubini when $tq=r$.
Polar coordinates for the displacement in the Gagliardo seminorm give the exact identity up to a dimensional factor
\begin{equation*}
[T_t(V)]_{W^{t,q}(\RR^n)}^q
=\frac12\int_{\mathbb S^{n-1}}\int_{e^\perp}
[T_t(V_y)]_{W^{t,q}(\RR)}^q\,dy\,d\sigma(e).
\end{equation*}
Use $|\partial_e V|\le|DV|$ and integrate in $e$.
All integrands are nonnegative, so Tonelli justifies the calculation before finiteness is known.
This proves the lemma.
The local conclusion follows by multiplying $V$ by a compactly supported cutoff.
The $L^q$ norm of $T_t(V)$ is finite since $tq\le r$ and the support has finite measure.
\end{proof}

\subsubsection{Proof of the positive part of Theorem~\ref{B-local}}
It suffices to consider $q=b<\infty$ and, separately, $b=q=\infty$.
Smaller fine indices are included by the usual sequence-space embedding.
For finite $b\ge r_0$, set $k=b'$; then $ak\le2$.
For $b=\infty$, set $k=1$.
Differentiation and Besov duality give, for compactly supported $g$,
\begin{equation}\label{B-localpair}
|\langle \partial_i f,g\rangle|
\le C\|f\|_{B^\beta_{b,b}}\|g\|_{W^{a,k}},
\end{equation}
with $B^\beta_{\infty,\infty}$ in place of $B^\beta_{b,b}$ at $b=\infty$.
Indeed an inhomogeneous dyadic decomposition reduces the pairing to the product of the sequences
$2^{j\beta}\|\Delta_jf\|_b$ and $2^{ja}\|\widetilde\Delta_jg\|_k$.
H\"older's inequality in the sequence index applies for finite conjugate exponents.
At $b=\infty$, the same argument is the $\ell^\infty$--$\ell^1$ pairing, using $W^{a,1}=B^a_{1,1}$.
The low-frequency term is controlled by the corresponding ordinary norms.
\par\smallskip\noindent\textbf{Approximation.}\par
Fix a ball $B\Subset\Omega$ and choose $\zeta\in C^\infty_c(\Omega)$ equal to one in a neighbourhood of its closure.
Then $\zeta f$ extended by zero belongs to $B^\beta_{b,b}(\R^n)$, or to $B^\beta_{\infty,\infty}$ at the endpoint, and to $W^{-1,p'}(\R^n)$.
The latter follows from the equation, since after multiplication it is the sum of the divergence of a compactly supported $L^{p'}$ tensor and a compactly supported $L^{p'}$ vector.
Take smooth convolutions $f_j$ converging in $W^{-1,p'}$, uniformly bounded in the indicated Besov norm, and take $\varepsilon_j\downarrow0$ with $\varepsilon_j\le1$.
Let $v_j-u\in W^{1,p}_0(B)$ solve $-\diver A_j(Dv_j)=f_j$, where $A_j(z)=(\varepsilon_j^2+|z|^2)^{(p-2)/2}z$.
Uniform monotonicity $\langle A_j(y)-A_j(z),y-z\rangle\ge c_p|y-z|^p$ gives a uniform energy bound and $Dv_j\to Du$ in $L^p(B)$ by testing the difference with $v_j-u$; here $A_j(Du)\to |Du|^{p-2}Du$ in $L^{p'}$.
For each fixed $j$, the standard interior Lipschitz estimate for the isotropic regularized system with smooth source gives locally bounded gradient, and uniform ellipticity on its bounded range gives $v_j\in W^{2,2}_{\loc}$ by difference quotients.
Only qualitative regularity for the fixed approximant is invoked, not derivative bounds uniform in $j$.
In one dimension these properties follow directly from the flux equation.
\par\smallskip\noindent\textbf{Coercivity and critical duality.}\par
Work with a fixed approximant, suppress its subscript, set $z=Dv$, $h=(\varepsilon^2+|z|^2)^{1/2}$ and $H=D^2v$.
Test the $i$th differentiated equation by $\eta^2 h^{s-p}\partial_i v$ and sum over $i$, where $0\le\eta\le1$ is smooth with compact support in $B$.
For completeness let $H_i=D(\partial_i v)$ be a matrix, so that $\partial_i h=\langle z,H_i\rangle/h$.
The principal term divided by $\eta^2 h^{s-2}$ is
\begin{equation*}
 |H|^2+(s-2)|Dh|^2+(p-2)(s-p)|zDh|^2/h^2 .
\end{equation*}
This follows by multiplying
$DA(z)[H_i]=h^{p-2}(H_i+(p-2)z\,\partial_i h/h)$ by
$D(h^{s-p}\partial_i v)=h^{s-p}(H_i+(s-p)\partial_i v\otimes Dh/h)$ and using the symmetry of the spatial second derivatives.
If $s\ge p$ the expression is at least $|H|^2$.
If $s<p$, the bounds $|zDh|\le h|Dh|$ and $|Dh|\le |H|$ show that it is at least $\min(1,P(s-P))|H|^2$.
The cutoff term is absorbed by Young's inequality at a cost $C\int h^s|D\eta|^2$.
Consequently, with $E_\eta=\int\eta^2 h^{s-2}|H|^2$,
\begin{equation}\label{B-local-equation}
 cE_\eta\le C\int h^s|D\eta|^2+\sum_i\int\partial_i f\,\cdot\,\eta^2 h^{s-p}\partial_i v ,
\end{equation}
where $f=f_j$ in this computation.
Write $Z=h^{s-p}z$ and $Y=T_{1/a}(Z)$.
This choice gives the exact identity $T_a(\eta^{2/a}Y)=\eta^2 Z$, also for positive $\varepsilon$.
Since $1/a>1$, $|Z|\le h^{s-P}$, $|DZ|\le C h^{s-p}|H|$, and $(s-P)/a=s/2$, we have
\begin{equation*}
 |Y|\le h^{s/2},\qquad |DY|\le C h^{s/2-1}|H|.
\end{equation*}
The cut-off field $\eta^{2/a}Y$ extended by zero has squared $W^{1,2}$ norm bounded by
\begin{equation*}
 C(E_\eta+K_\eta),\qquad K_\eta=\int_{\operatorname{supp}\eta}(\eta^2+|D\eta|^2)h^s,
\end{equation*}
using $\eta^{4/a}\le\eta^2$.
Lemma~\ref{B-transfer-transfer} and \eqref{B-localpair}, applied to the exact identity $T_a(\eta^{2/a}Y)=\eta^2Z$, bound the source term by
\begin{equation*}
C|\operatorname{supp}\eta|^{1/k-a/2}
\|\zeta f_j\|_{B^\beta_{b,b}}(E_\eta+K_\eta)^{a/2}.
\end{equation*}
At $b=\infty$ the source norm is $B^\beta_{\infty,\infty}$.
Young's inequality uses $1/(1-a/2)=r_0$ and gives
\begin{equation}\label{B-local-energy}
E_\eta\le C K_\eta+
C|\operatorname{supp}\eta|^{1-r_0/b}\|\zeta f\|_{B^\beta_{b,b}}^{r_0},
\end{equation}
where $1/b=0$ at infinity.
The source cutoff can be fixed on a slightly larger ball throughout, so its norm is bounded independently of the solution approximation.
If $s\le p$, the energy bound controls the right-hand side.
\par\smallskip\noindent\textbf{The case $s>p$.}\par
Suppose $s>p$.
Fix concentric $B_R$ with $R_0\le R\le2R_0$, $0<R_0<1/2$, and $\overline{B_{2R_0}}\subset B$.
Set $V=h^{s/2-1}z$, so $|DV|\le C h^{s/2-1}|H|$, $h^s\le C_s(|V|^2+\varepsilon^s)$, and $\|V\|_{L^d(B_R)}^2\le C\|h\|_{L^p(B)}^s$, $d=2p/s\in(1,2)$.
On this fixed interval of radii the Sobolev--Poincar\'e inequality gives $\|V\|_{L^\kappa(B_R)}\le C(\|DV\|_{L^2(B_R)}+\|V\|_{L^d(B_R)})$ for some $\kappa>2$ depending only on dimension.
Interpolation of $L^2$ between $L^d$ and $L^\kappa$, followed by Young's inequality, therefore gives for $0<\delta<1$
\begin{equation*}
 \int_{B_R} h^s \le \delta E(R)+ C\delta^{-\lambda_0}(1+\|h\|_{L^p(B)}^s),\qquad
 E(R)=\int_{B_R}h^{s-2}|H|^2 ,
\end{equation*}
with some finite $\lambda_0=\lambda_0(n,p,s)>0$ and uniform constants.
Take in \eqref{B-local-energy} a cutoff for $B_t\subset B_R$ with $|D\eta|\le C/(R-t)$.
Choosing $\delta=c\lambda(R-t)^2$ with any sufficiently small $\lambda>0$ yields
\begin{equation*}
 E(t)\le \lambda E(R)+C_\lambda (R-t)^{-2-2\lambda_0}
  (1+\|h\|_{L^p(B)}^s+\|\zeta f\|_{B^\beta_{b,b}}^{r_0}).
\end{equation*}
Iterate on the radii $R_j=2R_0-2^{-j}R_0$, choosing $\lambda 2^{2+2\lambda_0}<1$.
The terminal term tends to zero for each approximant since $E(2R_0)$ is finite, proving the desired uniform interior energy bound.
The preceding interpolation bound also yields uniform local $L^2$ bounds for $V$ by enlarging the ball once more inside $B$.
For all $s$ this proves local uniform $W^{1,2}$ bounds for $V$.
The strong gradient convergence and subsequential almost everywhere convergence identify its weak limit with $T_{s/2}(Du)$, including at zero since $|V|\le h^{s/2}$.

This proves the positive assertion of Theorem~\ref{B-local}.

\subsection{The boundary problem}\label{B-boundarysection}

\subsubsection{Regularization and the integrated identity}
First assume that $\Omega$ is $C^3$.
Choose smooth sources $f_j$ converging in $L^d(\Omega)$ with uniformly bounded Besov norms, by a simultaneous bounded extension in the source space and $L^d$, followed by convolution.
For Neumann conditions subtract their componentwise means.
The subtraction preserves the source bounds and its constants tend to zero.
Take $0<\varepsilon_j\le1$ tending to zero and set
\begin{equation*}
A_j(z)=(\varepsilon_j^2+|z|^2)^{(p-2)/2}z.
\end{equation*}
Convex minimization yields regularized solutions $v_j$ with the same boundary conditions.
The source norm in $L^d$, Sobolev--Poincar\'e and the energy test $v_j$ give a uniform $L^p$ bound for $Dv_j$.
Comparing variational equations with $v_j-u$ then gives strong $L^p$ convergence of the gradients by uniform monotonicity, using $f_j\to f$ in $L^d$.
For each fixed $j$, use smooth data and a $C^3$ domain with the positive parameter fixed.
The Dirichlet approximation in \cite[proof of Theorem 1.1, (3.62)--(3.63)]{SSV} gives $W^{2,2}\cap W^{1,\infty}$ and smooth approximations with zero trace, strong $W^{2,2}$ convergence and uniformly bounded gradients for this fixed parameter.
For normalized homogeneous Neumann solutions the same facts, with zero normal derivative in the approximating sequence, are stated immediately before (3.90) of that work.
These qualitative conclusions follow from the global gradient estimates for smooth sources in \cite{CM14}; no constant uniform in the source derivatives or in the curvatures of the convex approximations is required at this step.
In particular $v_j\in W^{2,2}\cap W^{1,\infty}$, and it can be approximated strongly in $W^{2,2}$ by smooth functions with the exact boundary condition and a uniform first-gradient bound as the approximation index varies.
No uniform Lipschitz bound in $j$ is asserted or needed.
These facts follow from the global gradient results in \cite{CM14}, including Remark 2.7 when $n=2$, and ordinary positive-parameter approximation, with boundary-preserving approximation as recorded in \cite{SSV}.
In dimension one they follow directly by integrating the vector flux equation.

Suppress $j$ and set $h=(\varepsilon^2+|Dv|^2)^{1/2}$, $z=Dv$, $H=D^2v$ and
\begin{equation*}
B=h^{s-p}z,\qquad
Y=h^{s/2-1}(z,\varepsilon)\in\RR^{Nn+1},\qquad
E=\int_\Omega h^{s-2}|H|^2.
\end{equation*}
The last augmented component is only an auxiliary variable, not a change to the system.
One has exactly $|Y|=h^{s/2}$ and $B$ is the projection onto the first $Nn$ coordinates of $T_a(Y)$, since $as/2=s-P$.
Furthermore $|DY|^2\le C_s h^{s-2}|H|^2$.

For a smooth function satisfying the homogeneous boundary condition, the integrated tensor identity first has the form
\begin{equation*}
\sum_{\alpha,i,j}\int_\Omega\partial_i A^\alpha_j\,\partial_j B^\alpha_i
=\int_\Omega(\diver A)\cdot(\diver B)+\mathcal C_\Omega.
\end{equation*}
The smooth boundary-preserving approximants need not solve the regularized equation.
Pass in this identity to the fixed solution $v_j$, using strong $W^{2,2}$ approximation, bounded gradients and strong first-gradient traces.
Only then use $\diver A_j(Dv_j)=-f_j$ to obtain
\begin{equation}\label{B-boundary-id}
\sum_{\alpha,i,j}\int_\Omega\partial_i A^\alpha_j\,\partial_j B^\alpha_i
=-\int_\Omega f_j\cdot\diver B+\mathcal C_\Omega,
\end{equation}
where $A=h^{p-2}z$ and, with outward second fundamental form $\mathcal B$ and $\nu$ the normal,
\begin{equation*}
\mathcal C_\Omega=
\begin{cases}
-\displaystyle\int_{\partial\Omega}h^{s-2}(\operatorname{tr}\mathcal B)|z\nu|^2,&\text{Dirichlet},\\
-\displaystyle\int_{\partial\Omega}h^{s-2}\sum_\alpha\mathcal B(z^\alpha,z^\alpha),&\text{Neumann}.
\end{cases}
\end{equation*}
This identity follows by using the vector current $\sum_{\alpha,i}(B^\alpha_i\partial_i A^\alpha-B^\alpha\partial_i A^\alpha_i)$.
Only the curvature remains on the boundary; the source boundary trace cancels algebraically.
In this passage only first-gradient traces are used; no Hessian or source trace is required.
The tensor coercivity, valid for every target dimension, is
\begin{equation*}
\sum_{\alpha,i,j}\partial_i A^\alpha_j\,\partial_j B^\alpha_i
=h^{s-2}\left(|H|^2+(s-2)|Dh|^2+(p-2)(s-p)Dh^\mathrm T G Dh\right)
\ge c_{p,s}h^{s-2}|H|^2,
\end{equation*}
where $G=z^\mathrm Tz/h^2$ satisfies $0\le G\le I$ and $|Dh|\le|H|$.
For $s<p$ use $G\le I$ to obtain $c_{p,s}=\min(1,P(s-P))$, and for $s\ge p$ all added coefficients are nonnegative.
Thus $c_{p,s}>0$ by $s>P$.

\subsubsection{Subcritical extension and critical trace lifting}
The source and nonlinear test cannot both be extended by zero at every point of the critical plane.
We first record the elementary extension fact used on either side of the trace threshold.

\begin{lemma}\label{B-hardy}
Let $\Omega$ be a bounded Lipschitz domain, $1\le k<\infty$ and $0<\tau<1$ with $\tau k<1$.
Then zero extension is bounded from $W^{\tau,k}(\Omega)$ to $W^{\tau,k}(\RR^n)$.
The constants are uniform under uniformly bi-Lipschitz changes of variables on a fixed bounded reference domain.
\end{lemma}
\begin{proof}
The extra cross-boundary part of the fractional seminorm is bounded by
\begin{equation*}
C\int_\Omega |g(x)|^k\operatorname{dist}(x,\partial\Omega)^{-\tau k}\,dx.
\end{equation*}
We give the inhomogeneous fractional Hardy estimate for this integral.
Flatten and localize a boundary chart to $0<x_n<1$ with bounded tangential support.
Put $\sigma=\tau k<1$.
For $0<x_n<1/(2L)$, average
\begin{equation*}
|g(x)|^k\le (1+\eta)|g(y)|^k+C_\eta|g(x)-g(y)|^k
\end{equation*}
over $Lx_n<y_n<2Lx_n$ and $|y'-x'|<Lx_n$, and integrate with weight $x_n^{-\sigma}$.
The difference term is controlled by the Gagliardo seminorm because $|x-y|\le CLx_n$.
Exchanging integrations in the other term produces at most
$C_k(1+\eta)L^{\sigma-1}$ times the original weighted integral.
Choose $L$ so large that this coefficient is less than $1/2$ and absorb it.
The region $x_n\ge1/(2L)$ is controlled by the ordinary $L^k$ norm.
One can first truncate the weighted integral at $x_n=\varepsilon$; the averaging uses only larger heights, so absorption is uniform as $\varepsilon\downarrow0$.
A partition of unity and bi-Lipschitz change of variables prove the assertion and its uniform version.
\end{proof}
\begin{lemma}[Power trace lifting at the critical boundary exponent]\label{B-boundary-lift}
Let $\Omega$ be a bounded $C^3$ domain, let $0<a<1$, and let $k=1/a>1$.
For $Y\in W^{1,2}(\Omega;\RR^D)$ set $B=T_a(Y)$, or any fixed coordinate projection of it.
There exist a number $\sigma\in(a,1)$ and a full-space, compactly supported field $L\in W^{\sigma,k}(\RR^n)\cap W^{1,1}(\RR^n)$ such that its trace on $\partial\Omega$ is $T_a(\operatorname{Tr}Y)$ (projected in the second case), and
\begin{equation}\label{B-boundary-tracehardy}
\|L\|_{W^{\sigma,k}(\RR^n)}\le C\|Y\|_{W^{1,2}(\Omega)}^a,
\qquad
\int_\Omega \frac{|B-L|^k}{\operatorname{dist}(x,\partial\Omega)}\,dx
\le C\|Y\|_{W^{1,2}(\Omega)}^{ak}.
\end{equation}
Here $ak=1$.
The constants and the lift can be chosen uniformly on domains obtained from the unit ball by globally bi-Lipschitz radial maps with uniform constants and a common bounded containing ball.
\end{lemma}
\begin{proof}
We first construct the lift on a smooth domain.
The trace theorem gives $y=\operatorname{Tr}Y\in W^{1/2,2}(\partial\Omega)$.
Since the power map $T_a$ is globally $a$-H\"older, the boundary field $b_\partial=T_a(y)$ satisfies
\begin{equation*}
\|b_\partial\|_{W^{a/2,\,2/a}(\partial\Omega)}
\le C\|y\|_{W^{1/2,2}(\partial\Omega)}^a.
\end{equation*}
Indeed, raise the power-map increment inequality to $2/a$ and compare the intrinsic Gagliardo denominators, which have the same excess exponent one.
The $L^{2/a}$ norm has the same bound.
Choose $0<\delta<\min\{a/2,1-a\}$.
On the compact boundary, H\"older's inequality in the fractional difference integral with the strict order loss $\delta<a/2$ gives
\begin{equation*}
\|b_\partial\|_{W^{\delta,k}(\partial\Omega)}
\le C\|Y\|_{W^{1,2}(\Omega)}^a
\end{equation*}
because $k=1/a<2/a$.
In the projected case all these inequalities are unchanged.

We spell out a trace extension with the additional weighted approximation property.
Take a finite smooth boundary partition, multiply $b_\partial$ by its members and represent each localized component in a coordinate chart of the boundary, extending it by zero outside its compact chart support.
For each resulting function $b$ on $\RR^{n-1}$, define $b_t=\rho_t*b$ for $0<t<t_0$ with a fixed smooth compactly supported mollifier.
The difference estimates for a fractional Sobolev function, obtained by averaging its differences over balls, give
\begin{equation}\label{B-boundary-moll}
\|b_t-b\|_k\le Ct^\delta\|b\|_{W^{\delta,k}},
\quad
\|D_yb_t\|_k+\|\partial_tb_t\|_k\le Ct^{\delta-1}\|b\|_{W^{\delta,k}}.
\end{equation}
For example, Jensen's inequality and the normalized convolution give the first estimate directly from the weighted difference integral.
The second follows by subtracting $b(y)$ under the differentiated kernels of integral zero.
The translation inequality $\|b(\cdot+\xi)-b\|_k\le C|\xi|^\delta[b]_{W^{\delta,k}}$ follows from the same averaging argument.

Extend to both signs of the collar parameter by the even expression $b_{|t|}(y)$ multiplied by smooth cutoffs in $t$ and in the chart, equal to one on the localized trace support near $t=0$.
Choose $t_0$ small enough that mollifier support stays in the enlarged chart.
This extension belongs to $W^{1,1}$ by \eqref{B-boundary-moll}, integrability of $t^{\delta-1}$ and bounded chart support, and its trace is $b$.
It also belongs to $W^{\sigma,k}(\RR^n)$ for any $a<\sigma<a+\delta$.
To see this, let $|h|=d<t_0/10$.
For the portion $|t|\le2d$, compare both translated values with the boundary function and use \eqref{B-boundary-moll} and the tangential translation inequality.
Its $k$th power difference integral is bounded by $C d^{1+k\delta}\|b\|_{W^{\delta,k}}^k$.
For $|t|>2d$ use the fundamental theorem of calculus along the increment and the second estimate in \eqref{B-boundary-moll}; the resulting bound is
\begin{equation*}
C d^k\left(1+\int_d^{t_0} t^{k(\delta-1)}\,dt\right)\|b\|_{W^{\delta,k}}^k
\le C d^{1+k\delta}\|b\|_{W^{\delta,k}}^k,
\end{equation*}
since $\delta<1-1/k=1-a$.
The smooth cutoffs only add an $O(d^k)$ term.
Integrating the difference bound against $|h|^{-n-\sigma k}$ at small $h$ converges exactly because $\sigma<a+\delta=1/k+\delta$.
The $L^k$ norm controls large differences.
The local construction uses Euclidean collar coordinates; transporting them to a fixed smooth tubular collar preserves all fractional norms of order below one by bi-Lipschitz change of variables.
Summing the finitely many chart lifts yields $L$ on both sides of the boundary, compactly supported, with the first bound in \eqref{B-boundary-tracehardy} and trace $b_\partial$.
The same construction and the first inequality in \eqref{B-boundary-moll} give
\begin{equation*}
\int_0^{t_0}\int_{\partial\Omega}|L(y-t\nu(y))-b_\partial(y)|^k\,dS(y)\,\frac{dt}{t}
\le C\|Y\|_{W^{1,2}(\Omega)}^{ak}.
\end{equation*}
The normal collar can be taken fixed for this smooth domain.

In the same collar, the absolute continuity of $Y(y-t\nu(y))$ along almost every normal line gives
\begin{equation*}
\int_{\partial\Omega}|Y(y-t\nu(y))-y(y)|\,dS(y)
\le C t^{1/2}\|DY\|_{L^2(\Omega)}
\end{equation*}
by the one-dimensional Cauchy--Schwarz inequality and integration in $y$.
Because $ak=1$, the $a$-H\"older power inequality bounds the $k$th power difference of $B$ from $b_\partial$ by a constant times this first power difference of $Y$.
Integrating against $dt/t$ is finite at zero.
The Jacobians and the distance to the boundary are comparable to the collar coordinate factors.
Away from the collar the weighted estimate follows from the $L^k$ bounds.
This proves \eqref{B-boundary-tracehardy}.
For $n=1$ the boundary is a finite set; one uses a smooth lift constant near each endpoint, and the same one-dimensional estimate proves the weighted bound.

Finally let $\Omega=T(B_1)$ with the stated global bi-Lipschitz radial map.
Apply the construction on $B_1$ to $Y\circ T$ and compose the full-space lift with $T^{-1}$.
More precisely, if $T$ and $T^{-1}$ have Lipschitz constants at most $K$, then $K^{-1}\operatorname{dist}(x,\partial B_1)\le\operatorname{dist}(T(x),\partial\Omega)\le K\operatorname{dist}(x,\partial B_1)$.
The a.e.\ volume Jacobians and the surface Jacobians of the boundary restriction are bounded above and below by powers of $K$.
Changing both variables in the fractional seminorm compares the kernel $|T(x)-T(y)|^{-n-\sigma k}$ with $|x-y|^{-n-\sigma k}$; the first-order norm follows from the a.e.\ chain rule.
Since $T_a(Y\circ T)=T_a(Y)\circ T$ and coordinate projection commutes with composition, the weighted integral and lift estimates transfer with constants depending only on $K$ and the fixed domain bounds.
This proves the uniform version.
\end{proof}

\subsubsection{The global source pairing}
For finite $b\ge r_0$, it suffices to consider $q=b$ and to set $k=b'$.
At the endpoint $b=\infty$ we use $k=1$ and the corresponding $\ell^\infty$--$\ell^1$ duality.
The augmented field $Y$ above satisfies $B=\pi T_a(Y)$, where $\pi$ projects onto its first $Nn$ coordinates, and $ak\le2$.
By Lemma~\ref{B-transfer-transfer}, a compactly supported $W^{1,2}$ extension of $Y$ gives a $W^{a,k}$ extension of $B$ with norm at most $C\|Y\|_{W^{1,2}}^a$.
For each fixed positive regularization parameter this extension can also be chosen in $W^{1,2}$.
Indeed the last component of $Y$ is bounded below by some $c_j>0$ on $\Omega$.
Extend it to a containing ball, replace the last component by its maximum with $c_j$, and multiply the full vector by $\zeta^{1/a}$, where $\zeta$ is a compact cutoff equal to one on $\Omega$.
Its power is then $\zeta$ times the power of a vector bounded away from zero, so the ordinary Lipschitz chain rule applies.
The $W^{1,2}$ norm of that power need not be uniform, but the fractional bound is uniform.
This observation justifies identification of the ordinary smooth-data volume pairings with their fractional extensions by mollification.

We prove in every allowed finite spatial exponent that
\begin{equation}\label{B-boundary-pair}
\left|\int_\Omega f_j\cdot\diver B\right|
\le C\|f_j^e\|_{W^{\beta,b}(\RR^n)}\,
      \|Y\|_{W^{1,2}(\Omega)}^a .
\end{equation}
\textit{Case 1: $\beta b<1$.}
Zero extension of $f_j$ is bounded in $W^{\beta,b}$ by Lemma~\ref{B-hardy}.
Pair this zero extension on the whole space with the divergence of the $W^{a,k}$ extension of $B$.
The usual Besov differentiation and duality apply because $a+\beta=1$, and yield \eqref{B-boundary-pair}.
The fixed-parameter ordinary volume pairing agrees with the fractional pairing by the simultaneous mollification just described.

\textit{Case 2: $\beta b>1$.}
Here $ak=(1-\beta)b'<1$.
It is $B$, not the source, that can be extended by zero in $W^{a,k}$, again by Lemma~\ref{B-hardy}.
Consequently
\begin{equation*}
\left|\int_\Omega Df_j:B\right|
=\left|\langle Df_j^e,B\mathbf1_\Omega\rangle\right|
\le C\|f_j^e\|_{W^{\beta,b}}\|Y\|_{W^{1,2}}^a .
\end{equation*}
The remaining term in the ordinary integration by parts is $\int_{\partial\Omega} f_j\cdot B\nu$.
The first factor has $L^b$ trace norm bounded by its $W^{\beta,b}$ norm, since $\beta>1/b$.
For fixed regularization $B\in W^{1,2}(\Omega)\cap L^\infty(\Omega)$, and its ordinary trace equals the projected power of the trace of $Y$ by the Lipschitz chain rule on that fixed range.
We do not use a trace theorem at order $a$ with $ak<1$.
Since $ak\le2$, the $W^{1,2}$ trace theorem gives
\begin{equation*}
\|B\|_{L^k(\partial\Omega)}\le C\|\operatorname{Tr}Y\|_{L^2(\partial\Omega)}^a
\le C\|Y\|_{W^{1,2}}^a.
\end{equation*}
H\"older's inequality for the boundary integral yields \eqref{B-boundary-pair}.
No trace is required to vanish.

\textit{Case 3: $\beta b=1$.}
Neither of the preceding generic zero extensions is available, and we do not invoke one.
Since $k=1/a$, apply Lemma~\ref{B-boundary-lift} to obtain $L\in W^{\sigma,k}\cap W^{1,1}$ with $\sigma>a$ and the same trace as $B$.
Put $R=(B-L)\mathbf1_\Omega$.
The intrinsic $W^{a,k}$ norm of $B-L$ is already bounded by $C\|Y\|_{W^{1,2}}^a$.
In its zero extension the additional cross-boundary term is bounded by
\begin{equation*}
C\int_\Omega |B-L|^k\operatorname{dist}(x,\partial\Omega)^{-ak}\,dx,
\end{equation*}
which is precisely \eqref{B-boundary-tracehardy} because $ak=1$.
It follows that $R\in W^{a,k}(\RR^n)$ with the same norm bound.
The ordinary integration by parts for the fixed regularized field and for $L\in W^{1,1}$, together with equality of their traces, gives
\begin{equation*}
-\int_\Omega f_j\cdot\diver B
=\int_\Omega Df_j:(B-L)-\int_\Omega f_j\cdot\diver L.
\end{equation*}
The first term equals the dual pairing $\langle Df_j^e,R\rangle$, bounded by $C\|f_j^e\|_{W^{\beta,b}}\|Y\|_{W^{1,2}}^a$.
For the second, set $\beta_1=1-\sigma<\beta$.
Now $\beta_1b<1$, so $f_j\mathbf1_\Omega$ belongs to $W^{\beta_1,b}(\RR^n)$ by the subcritical zero extension, with norm controlled by $\|f_j^e\|_{W^{\beta,b}}$.
Besov duality with $\diver L\in B^{-\beta_1}_{k,k}$ yields the same bound.
This pairing equals the actual volume integral: each $f_j$ is bounded and $L\in W^{1,1}$, and full-space mollification approximates $L$ both in $W^{1,1}$ and in $W^{\sigma,k}$.
This proves \eqref{B-boundary-pair} at the trace-critical spatial exponent as well.

\textit{The endpoint $b=\infty$.}
Here $f\in B^\beta_{\infty,\infty}=C^{0,\beta}$ and $a<1$.
The zero extension of $B$ belongs to $W^{a,1}=B^a_{1,1}$ by Lemma~\ref{B-hardy}.
One can also verify its cross-boundary term directly: it is bounded by $C\int_\Omega\operatorname{dist}(x,\partial\Omega)^{-a}|Y|^a$.
In collar coordinates, the one-dimensional $H^1$ estimate gives a uniform $L^2$ bound for $Y$ on parallel surfaces.
Integrating in the normal distance then costs only $C\|Y\|_{W^{1,2}}^a\int_0^h t^{-a}\,dt$, which is finite because $a<1$.
On convex approximants the same argument is pulled back to the annulus $1/2<|x|<1$ of the fixed reference ball.
The dyadic $\ell^\infty$--$\ell^1$ pairing bounds
$\langle Df_j^e,B\mathbf1_\Omega\rangle$
by $C\|f_j^e\|_{C^{0,\beta}}\|Y\|_{W^{1,2}}^a$.
Ordinary integration by parts leaves the boundary term
$\int_{\partial\Omega}f_j\cdot B\nu$.
Since the trace of $B$ is the projected $a$th power of the trace of $Y$,
\begin{equation*}
\|B\|_{L^1(\partial\Omega)}
\le C\|\operatorname{Tr}Y\|_{L^2(\partial\Omega)}^a
\le C\|Y\|_{W^{1,2}(\Omega)}^a.
\end{equation*}
The bounded trace of $f_j$ pays this term.
Thus \eqref{B-boundary-pair} also holds at $b=\infty$, with the H\"older norm in place of the finite-exponent source norm.
This endpoint argument avoids using the H\"older conclusion before the boundary theorem has been proved.

\subsubsection{Absorption and passage to convex domains}
For fixed smooth domains choose a simultaneous bounded extension of $f$ in $W^{\beta,b}$ and $L^d$ to the whole space, followed by compact cutoff and smooth convolution.
Such an extension is obtained by the usual Lipschitz boundary reflection construction; fractional norms transfer under the bi-Lipschitz charts, and the $L^d$ estimate follows by change of variables.
Subtract Neumann mean constants using a fixed cutoff equal to one on the containing domain.
The smooth approximations converge to $f$ in $L^d$ and have uniformly bounded fractional norms.
The integrated identity \eqref{B-boundary-id} gives, by strict $s>P$ coercivity,
\begin{equation*}
c_{p,s}E\le-\int_\Omega f_j\cdot\diver B+\mathcal C_\Omega .
\end{equation*}
The displayed curvature term depends only on the first-gradient traces.
In the smooth nonconvex case it is bounded by the trace of $|Y|^2$ and absorbed by a small-parameter $W^{1,2}$ trace inequality, leaving $C\|Y\|_2^2$.
In the convex case it is nonpositive and dropped.
By \eqref{B-boundary-pair} and Young's inequality, with the same $1/(1-a/2)=r_0$ exponent as before, we infer
\begin{equation*}
E\le C\bigl(\|Y\|_2^2+\|f_j^e\|_{W^{\beta,b}}^{r_0}\bigr).
\end{equation*}
Uniform $p$-energy follows by the $L^d$ assumption and Sobolev--Poincar\'e.
It controls $\|Y\|_2^2=\int h^s$ directly if $s\le p$, and if $s>p$ one applies the interpolation inequality
\begin{equation*}
\|Y\|_2^2\le\varepsilon\|DY\|_2^2+
C_\varepsilon\|Y\|_{2p/s}^2.
\end{equation*}
Here $2p/s>1$, the last norm is bounded by the energy, and the first term is absorbed by choosing $\varepsilon$ small.
The inequality follows from Rellich compactness, or from interpolation between $L^{2p/s}$ and the Sobolev exponent.
Strong gradient convergence of the regularized solutions and weak compactness give the result on the smooth domain, by the same monotonicity argument used above.

For a bounded convex domain, translate an interior point to the origin and let $\gamma_\Omega$ denote its convex Minkowski functional.
Mollify $\gamma_\Omega$ and take slightly enlarged regular sublevel sets.
Convexity is preserved and the enlargement can be chosen to contain $\overline\Omega$.
This gives smooth convex outer approximations $\Omega_m$ converging in Hausdorff distance and volume, with common inner and outer balls.
The common inner and outer balls give uniformly bi-Lipschitz radial maps from the unit ball onto $\Omega_m$, extended radially to the whole space.
All Sobolev, extension, subcritical fractional Hardy, trace and interpolation constants are therefore uniform by change of variables.
The trace-critical lift has the same uniformity by Lemma~\ref{B-boundary-lift}.
In particular no bound on their curvatures is required.
Use a fixed compact global simultaneous extension of $f$ from the original convex domain, restrict it to each approximant and subtract its average there in the Neumann case.
The latter averages tend to zero by the mean-zero condition and absolute continuity of the $L^d$ integral on the shrinking collars.
For the smooth data approximations on these domains use full-space mollification and the same mean subtraction with cutoff.
All fractional and $L^d$ bounds are uniform.
The preceding inequality gives $\|N_s(Du_m)\|_{W^{1,2}(\Omega_m)}+\|Du_m\|_{L^p(\Omega_m)}\le C$ for the actual solutions on the approximants.
On the fixed domain, Rellich gives strong local $L^2$ and almost everywhere convergence of $N_s(Du_m)$.
Inversion of the continuous radial power gives almost everywhere gradient convergence, and the uniform $L^p$ bound identifies the weak gradient limit.
The corresponding physical flux is bounded in $L^{p'}$ and converges almost everywhere, so its weak limit is the physical flux of that gradient.
For Neumann, test using extensions of arbitrary $W^{1,p}(\Omega)$ functions.
The collar flux tends to zero by its bounded $L^{p'}$ norm and absolute continuity of the $L^p$ test-gradient norm.
The collar source term tends to zero using the fixed $L^d$ extension, the uniform mean constants and absolute continuity of the $L^{d'}$ norm of the extended test, where the exponent $d'$ is within the finite Sobolev range in \eqref{B-energydual}.
The collar solution mean tends to zero by its $L^p$ bound.
For Dirichlet, zero extension of $u_m$ to a containing ball gives a weak $W^{1,p}$ limit vanishing off $\overline\Omega$.
Since a bounded convex domain is Lipschitz, the limit has zero trace.
The limit is the unique normalized weak solution.
This transfers the complete positive plane to the convex domain.

\subsection{Sharpness and source classes}\label{B-sharpnesssection}
\subsubsection{Counterexamples for the critical Besov plane}
The following common construction proves necessity in both Theorems~\ref{B-local} and \ref{B-global}.
For each generation $j$ use a width $\ell_j=2^{-j}$, a positive multiplier $L_j$, and a positive number $M_j$ of disjoint intervals.
Prescribe
\begin{equation*}
 b_j=\ell_j^\beta L_j,\qquad
 M_j=\left\lfloor \frac{2^j}{jL_j^{r_0}}\right\rfloor
\end{equation*}
for $j$ sufficiently large.
In both constructions below the expression inside the floor tends to infinity, the total length $\sum_jM_j\ell_j$ is finite, and $b_j=o(\ell_j^\gamma)$ for every $\gamma<\beta$.
Fix a nonnegative smooth bump $\rho$ supported in $(0,1)$, positive on a subinterval, with $\rho^{r_0/2}$ smooth and nonconstant.
For example, take a smooth exponential bump.
On each interval $I$ with left endpoint $t_I$, prescribe the scalar physical flux
\begin{equation*}
F(t)=\ell_j b_j\,\rho((t-t_I)/\ell_j).
\end{equation*}
Set it to zero elsewhere and arrange the successive generation blocks to accumulate at zero.
The source is $f=-F'$, realized by $u(x)=\int_0^{x_1}F(t)^{1/P}\,dt$, embedded in the first target component.
It is bounded, continuous, and has the stated subcritical H\"older moduli by the scaling of the bumps.
The cylindrical solution with this prescribed first-coordinate flux has derivative energy of $N_s(Du)$ bounded below in generation $j$ by
\begin{equation*}
 c M_j b_j^{r_0}\ell_j^{r_0-1}\asymp 1/j ,
\end{equation*}
because $\beta r_0=2-r_0$.
For any finite $b\ge1$ the $j$th block of the source has $L^b$ norm bounded by $C b_j(M_j\ell_j)^{1/b}$ and its derivative has this bound times $C2^j$.
Thus the sequence controlling the normalized Besov difference bounds is
\begin{equation*}
 d_j=2^{j\beta}b_j(M_j\ell_j)^{1/b}
       \le C j^{-1/b}L_j^{1-r_0/b}.
\end{equation*}
If $(d_j)\in\ell^q$, the full source belongs to $B^\beta_{b,q}$: the normalized differences at dyadic scale $2^{-J}$ are bounded by the convolution of $(d_j)$ with the summable two-sided kernel given by $2^{-(1-\beta)d}$ for $d=J-j\ge0$ and $2^{\beta d}$ for $d<0$.
This argument uses only the $L^b$ triangle inequality, including at $b=1$.
For a cylindrical lift to higher dimensions, multiply the source by a transverse cutoff when computing its local Besov norm.
The transverse cutoff differences contribute $O(|h|)$ and do not affect the critical norm.
To cover $r_0\le b<\infty$ and $q>b$, take $L_j=(\log j)^A$ with $Ar_0>1$.
The bound $C j^{-1/b}(\log j)^{A(1-r_0/b)}$ belongs to every $\ell^q$ with $q>b$ and to $\ell^\infty$, while $\sum 1/(jL_j^{r_0})<\infty$.
This single example works simultaneously for every such pair $(b,q)$.
To cover $1\le b<r_0$ take $L_j=\exp(\sqrt j)$.
Then $j^{-1/b}\exp((1-r_0/b)\sqrt j)$ belongs even to $\ell^1$ for every $b<r_0$.
It follows that every allowed fine index fails there, with a single example for that entire region.

For completeness, the same examples can be placed in a compact interior annulus of any prescribed domain.
Arrange the flux bumps along radii in that annulus, away from its inner and outer boundaries.
Add a separated smooth pulse of opposite sign, with amplitude chosen so that
\begin{equation*}
\int \sgn(F(r))|F(r)|^{1/P}\,dr=0.
\end{equation*}
The radial function with derivative $u'(r)=\sgn(F(r))|F(r)|^{1/P}$ can then be taken to vanish both inside and outside the annulus.
Its source is
\begin{equation*}
f(r)=-F'(r)-\frac{n-1}{r}F(r).
\end{equation*}
The extra radial term has smaller bounds than those already used because the annulus stays away from $r=0$.
The radial Jacobian is comparable to a positive constant.
Thus each source block has the same $L^b$ and first-derivative estimates, and the same geometric convolution proves Besov membership in the stated excluded region.
The radial derivative of $N_s(Du)$ has the same divergent energy lower bound.
The correcting pulse is smooth and changes none of these conclusions.
This compactly supported representative satisfies the homogeneous Dirichlet condition, and its gradient has zero Neumann trace.
For the normalized Neumann problem use $u-(u)_\Omega$; the gradient and source are unchanged, and the source satisfies the Neumann compatibility by the divergence theorem.
The construction in an interval covers $n=1$.
Embedding in one target component gives every $N$.
This proves the negative assertions in Theorems~\ref{B-local} and \ref{B-global}.

\subsubsection{Proof of Corollary~\ref{B-holder}}
For $0<\theta<1$, put $s_0=2P/(1+\theta)$.
Then $P<s_0<2P$ and $\beta=\theta$ in Theorem~\ref{B-local}.
Since $C^{0,\theta}=B^\theta_{\infty,\infty}$, its endpoint gives $N_{s_0}(Du)\in W^{1,2}_{\loc}$.
Bounded sources give locally bounded gradients for the isotropic system \cite{DM,KM}.
The map from $N_{s_0}$ to $N_s$ is Lipschitz on bounded sets whenever $s\ge s_0$, so the chain rule gives the entire stated positive range.
For a Lipschitz source and any $s>P$, choose $\theta<1$ sufficiently close to one that $s\ge2P/(1+\theta)$.
This proves the local Lipschitz assertion without appealing to an unproved endpoint at $s=P$.

For the global assertion apply Theorem~\ref{B-global} at $s_0$.
The bounded source satisfies \eqref{B-energydual}.
The global gradient estimate for isotropic systems on smooth or convex domains \cite{CM14} gives bounded $Du$; composition therefore raises the power as above.
For $n\ge3$ the relevant statements are Theorems 2.1, 2.2, 2.4 and 2.5 of that reference.
For $n=2$, its Remark 2.7 applies since the bounded source belongs to $L^q$ for every finite $q>2$.
For merely bounded local sources, the physical-stress theorem \cite[Theorem 2.7]{CM19} gives $N_{2P}(Du)\in W^{1,2}_{\loc}$.
The same bounded-gradient composition gives all $s\ge2P$.
In dimension one these facts follow directly by integrating the physical flux equation.

To prove the lower obstruction $s>P$, use the standard constant-source crossing, also employed for fractional sharpness in \cite[Section 6]{Misk}.
Take a unit target vector $e$ and
\begin{equation}\label{B-crossing}
u(x)=\frac{P}{P+1}|x_1|^{1+1/P}e.
\end{equation}
Its physical flux is $x_1e$ in the first spatial column and its source is the constant $-e$.
The derivative of $N_s(Du)$ has magnitude
$\frac{s}{2P}|x_1|^{s/(2P)-1}$ and is not locally square integrable when $s\le P$.

For the other exclusions, let
\begin{equation*}
\ell_j=\frac{c}{j(\log j)^2},\qquad
d_j=\sum_{k>j}\ell_k,\qquad I_j=(d_j,d_j+\ell_j),
\end{equation*}
with $c>0$ so small that the intervals lie in a fixed interior segment.
Take a smooth nonnegative bump with a plateau of height one and a separate zero subinterval, each occupying a fixed positive fraction of $(0,1)$.
Give the rescaled flux bump on $I_j$ the height
\begin{equation}\label{B-plateauheight}
A_j=
\begin{cases}
\ell_j^{1+\theta},&0<\theta<1,\\
\ell_j/\log j,&\theta=0.
\end{cases}
\end{equation}
The flux is zero outside these intervals.
For positive $\theta$ its derivative has same-interval modulus bounded by
$C\ell_j^\theta\min(1,|x-y|/\ell_j)$, hence by $C|x-y|^\theta$.
Across different intervals compare through the intervening zero endpoints.
At the accumulation point the derivative exists and is zero, since on $I_j$ the flux magnitude is bounded by $CxA_j/\ell_j$.
For $\theta=0$ the derivative amplitude tends to zero like $1/\log j$, so the source is continuous and bounded.
The primitive of the signed $P$th root realizes this flux as a weak solution.

Put $\alpha=s/(2P)$.
Every tail of its field $N_s$ has variation at least $2\sum_jA_j^\alpha$.
This diverges when $\alpha(1+\theta)<1$, and also for $\theta=0$ whenever $\alpha<1$.
Therefore $N_s$ is not locally of bounded variation in the excluded range.
The same conclusion in higher dimensions follows by one-coordinate slicing.
For global necessity, place these bumps, or a simple transverse crossing from \eqref{B-crossing}, in an interior radial annulus and add the separated correcting pulse above.
The radial source term $-(n-1)F/r$ preserves its H\"older regularity.
The local divergences persist, while both homogeneous boundary conditions hold.
The case $s=2$ gives the asserted unweighted Hessian ranges.

\subsection{Higher integrability at the H\"older threshold}\label{B-highersection}
In this section $0<\theta<1$, $s=2P/(1+\theta)$, $Q=|Du|$, and $V=N_s(Du)$.
We prove Theorem~\ref{B-higher}.
\begin{proof}
\par\smallskip\noindent\textbf{Input regularity and gradient modulus.}\par
Use Corollary~\ref{B-holder} to infer $V\in W^{1,2}_{\loc}$.
Write $F=|Du|^{p-2}Du=T_{1+\theta}(V)$, where $T_b(z)=|z|^{b-1}z$.
The usual bounded-source gradient regularity for the isotropic system gives a continuous gradient and, on $B_d$ with $M=\sup_{B_d}Q$ and $F_0=\|f\|_{\infty,B_d}$, gives
\begin{equation}\label{B-higher-modulus}
|Du(x)-Du(y)|
\le C\bigl(M+(dF_0)^{1/P}\bigr)(|x-y|/d)^\gamma,
\qquad x,y\in B_{d/2}.
\end{equation}
Here $\gamma>0$ and $C$ depend only on $n,N,p$.
For clarity, this exact input for vectorial systems follows by rescaling to the unit ball, solving componentwise $-\Delta w=f$ with zero Dirichlet data and noting that $Dw$ is $C^{0,\beta}$ with norm bounded by $C_\beta F_0$ for any fixed $\beta<1$ (the linear $W^{2,l}$ estimate for $l>n$ and Sobolev embedding).
Apply the vector-valued Corollary~5.2 of \cite{BCDKS}, for $n\ge2$, $N\ge1$, $p>1$, to the divergence-form system $-\diver F=-\diver Dw$.
Its hypothesis is $Dw\in C^{0,\beta}$ with $0<\beta<\min\{1,2\alpha_0/p'\}$, where $\alpha_0(n,N,p)>0$ is the homogeneous excess exponent in their Theorem~2.6; choose one such fixed $\beta$.
It bounds the $C^{0,\beta}$ norm of $F$ in the half ball by $C(M^P+F_0)$.
The inverse power $T_{1/P}$ is H\"older of exponent $1/P$, proving \eqref{B-higher-modulus} after restoring scale.
Qualitative local boundedness and continuity also follow from the same corollary using the local $L^p$ norm of $Du$ rather than $M$.
For $n=1$ the physical flux has derivative $-f$ and the assertion follows directly.
Because $V$ is locally bounded, the Lipschitz chain rule gives $F\in W^{1,2}_{\loc}$.
On the open warm set $\{Q>0\}$ the inverse flux map gives $Du\in W^{1,2}_{\loc}$ and $H=D^2u$ there.
The derivatives of $V$ and $F$ vanish almost everywhere on the cold set by Sobolev locality.
All further integrands involving $H$ are understood to be restricted to the warm set.

\par\smallskip\noindent\textbf{Scale-correct unanchored estimate.}\par
Write $K=[f]_{C^{0,\theta}(B_{4r})}$.
We prove
\begin{equation}\label{B-higher-unanchored}
\av_{B_r}|DV|^2
\le Cr^{-2}\av_{B_{4r}}|V|^2+C K^{2/(1+\theta)}.
\end{equation}
Work with a cutoff $0\le\eta\le1$, equal to one on $B_r$, supported in $B_{2r}$, and with $|D\eta|\le C/r$.
Let $\chi=\chi_\varepsilon(Q)=a(Q/\varepsilon)^2$, where $a$ is smooth nondecreasing, zero on $[0,1]$ and one on $[2,\infty)$.
Thus $0\le Q\chi_\varepsilon'(Q)\le C\sqrt\chi$.
Differentiate the given weak equation in distributions and test the $i$th system with the vector $\eta^2\chi Q^{s-p}\partial_i u$.
This is legitimate by smooth density in $W^{1,2}_0$: the test is a Lipschitz function of the bounded field $F$ away from zero and vanishes on $Q\le\varepsilon$, while $D_i f$ acts continuously by pairing $f\in L^2$ against a first derivative.
On the warm set $D_iF=DA_p(Du)[D_iDu]$ and $|D_iF|\le C Q^{p-2}|H|$.
On the cold set the derivative of $F$ is zero.

The tensor calculation for the principal part, with $z=Du$, $G=z^{\mathrm T}z/Q^2$, and $0\le G\le I$, is
\begin{align*}
&\chi Q^{s-2}
\left(|H|^2+(s-2)|DQ|^2+(p-2)(s-p)DQ^{\mathrm T}GDQ\right)\\
&\qquad+Q^{s-2}(Q\chi_\varepsilon')
\left(|DQ|^2+(p-2)DQ^{\mathrm T}GDQ\right).
\end{align*}
The second term is nonnegative.
If $s<p$ the first bracket is at least $|H|^2+(P(s-P)-1)|DQ|^2$ because $G\le I$.
If $s\ge p$ it is at least $|H|^2$.
In either case $s>P$ and $|DQ|\le|H|$ give coercivity $c\chi Q^{s-2}|H|^2$.
The cutoff terms containing $D\eta$ are absorbed by Young's inequality at a cost $C\int\chi Q^s|D\eta|^2$.
Consequently,
\begin{equation}\label{B-higher-test}
 c\int\eta^2\chi Q^{s-2}|H|^2
 \le C\int\chi Q^s|D\eta|^2+
 \sum_i\langle\partial_i f,\eta^2\chi Q^{s-p}\partial_i u\rangle.
\end{equation}
If $K=0$ the source is constant on the ball and the last term vanishes.
Assume $K>0$ and define
\begin{equation*}
\ell(t)=\min\{r/2,(t^P/K)^{1/(1+\theta)}\},
\qquad J(x,t)=(\rho_{\ell(t)}*f)(x)
\end{equation*}
using a fixed smooth mollifier in the unit ball.
For $x$ in the cutoff region the convolution samples only $B_{4r}$.
Subtracting $f(x)$ from the differentiated convolution kernels gives
\begin{equation*}
|J-f|\le CK\ell^\theta,\quad |D_xJ|\le CK\ell^{\theta-1},\quad
|J_t|\le C K\ell^\theta/t .
\end{equation*}
At the cap kink one uses either almost everywhere derivative; Sobolev locality handles the corresponding level.
For a fully global chain rule on the cutoff region use $\widehat Q=\max(Q,\varepsilon)$, which belongs to $W^{1,2}$ as a Lipschitz function of the bounded field $V$.
Then $J(x,\widehat Q)$ is $W^{1,2}$ there.
Where the test is nonzero $\widehat Q=Q$.
The source pairing is precisely the integral of $D[J(x,\widehat Q)]$ against the test, minus the integral of $(f-J(x,\widehat Q))$ against its divergence.
In this divergence the inner derivatives satisfy
\begin{equation*}
 |D(\chi Q^{s-p}z)|\le C\sqrt\chi Q^{s-p}|H|,
\end{equation*}
using $Q\chi_\varepsilon'\le C\sqrt\chi$.
The source work is therefore at most
\begin{equation*}
 CK\int\left(\eta^2\chi Q^{s-P}\ell^{\theta-1}
 +\eta^2\sqrt\chi Q^{s-p}\ell^\theta|H|
 +|\eta||D\eta|\chi Q^{s-P}\ell^\theta\right).
\end{equation*}
The middle term is absorbed against the left of \eqref{B-higher-test}, leaving
$C K^2\eta^2 Q^{s-2P}\ell^{2\theta}$.
Quantities on the right are restricted to $Q>\varepsilon$ where used; no negative power is evaluated at zero.

We record explicitly the scale bounds that make the result independent of the constant part of the source.
Where $\ell=(Q^P/K)^{1/(1+\theta)}$, the equality $s=2P/(1+\theta)$ gives
\begin{equation*}
 KQ^{s-P}\ell^{\theta-1}=K^{2/(1+\theta)},\qquad
 K^2Q^{s-2P}\ell^{2\theta}=K^{2/(1+\theta)},\qquad
 KQ^{s-P}\ell^\theta=K^{1/(1+\theta)}Q^{s/2}.
\end{equation*}
Where $\ell=r/2$, one has $Q^P\ge K(r/2)^{1+\theta}$.
The first quantity is then bounded by $C r^{-2}Q^s$, the second by $C K^{2/(1+\theta)}$ since $s-2P<0$, and the third by $C r^{-1}Q^s$.
The cutoff factor $|D\eta|\le C/r$ and Young's inequality bound the last source term in both regions by $C(r^{-2}Q^s+K^{2/(1+\theta)})$.
Thus \eqref{B-higher-test} bounds the energy uniformly in $\varepsilon$.
Taking $\varepsilon\downarrow0$ and using monotone convergence, together with the exact derivative comparability $|DV|^2\asymp Q^{s-2}|H|^2$ on the warm set and locality on its complement, proves \eqref{B-higher-unanchored}.

\par\smallskip\noindent\textbf{Source magnitude is controlled by the observed variance.}\par
Set $a=(V)_{B_{4r}}$, $D=\av_{B_{4r}}|V-a|^2$, $E=D+|a|^2$, and $B=r^2K^{2/(1+\theta)}$.
In the case $a=0$ or $D+B\ge\epsilon_0|a|^2$, with a fixed small $\epsilon_0>0$ chosen below, \eqref{B-higher-unanchored} immediately proves \eqref{B-anchored}.
In the other case we first control the entire source, without assuming its mean is small.
Choose a nonnegative smooth scalar test $\varphi$ supported on $B_{4r}$ with $\int\varphi=1$, $\|\varphi\|_\infty\le Cr^{-n}$ and $\|D\varphi\|_\infty\le Cr^{-n-1}$.
The weak equation and subtraction of any constant matrix $F_*$ give
\begin{equation*}
 \left|\int f\varphi\right|\le C r^{-1}\av_{B_{4r}}|F-F_*|.
\end{equation*}
For any point in the ball the difference from this weighted source average is bounded by $CK r^\theta$.
Taking $F_*=T_{1+\theta}(a)$ and using the elementary power inequality
$|T_{1+\theta}(v)-T_{1+\theta}(a)|\le C(|a|^\theta|v-a|+|v-a|^{1+\theta})$
yields
\begin{equation}\label{B-higher-fbound}
 rF_0\le C\left(|a|^\theta\sqrt D+D^{(1+\theta)/2}+Kr^{1+\theta}\right),
\end{equation}
where $F_0=\|f\|_{\infty,B_{4r}}$.
In particular $rF_0\le C|a|^{1+\theta}$ in the small variance case.
For later use, taking $F_*=0$ in the same calculation gives
\begin{equation*}
rF_0\le C(E^{(1+\theta)/2}+Kr^{1+\theta}).
\end{equation*}

\par\smallskip\noindent\textbf{Uniform warm ball in the small variance case.}\par
We first derive from \eqref{B-higher-modulus} the mixed-power supremum estimate
\begin{equation}\label{B-higher-mixed}
\sup_{B_{3r}}Q^s\le C\left(E+(rF_0)^{s/P}\right).
\end{equation}
Indeed for $3\le b<c\le4$ put $M_b=\sup_{B_{br}}Q$, $M_c=\sup_{B_{cr}}Q$ and $d=(c-b)r$.
If $M_b\le\lambda M_c$ for a fixed small $\lambda>0$, the corresponding $s$th power contracts.
If $M_b\le(rF_0)^{1/P}$ the source pays the direct bound.
In the remaining case pick $y\in B_{br}$ with $Q(y)>3M_b/4$.
Applying \eqref{B-higher-modulus} on $B_d(y)\subset B_{cr}$ bounds the gradient modulus there by $C(\lambda)M_b(|x-y|/d)^\gamma$.
It follows that $Q\ge M_b/2$ on a ball of radius $c_\lambda d$.
Integrating $Q^s=|V|^2$ gives $M_b^s\le C(\lambda)(c-b)^{-n}E$.
The combined inequality is $M_b^s\le\lambda^s M_c^s+C(\lambda)(c-b)^{-n}E+(rF_0)^{s/P}$.
Choose $\lambda^s2^n<1$ and iterate on radii increasing geometrically from $3$ to $4$.
The terminal supremum is finite on the compact outer ball, which proves \eqref{B-higher-mixed}.

Now assume $D+B<\epsilon_0|a|^2$ and put $A=|a|^{2/s}>0$.
Equations \eqref{B-higher-mixed} and \eqref{B-higher-fbound} give $\sup_{B_{3r}}Q\le CA$ and $rF_0/A^P\le C$, since $A^P=|a|^{1+\theta}$.
Thus \eqref{B-higher-modulus} supplies a uniform normalized H\"older modulus for $Du/A$ on $B_{5r/2}$ (use balls of radius $r/2$ and the supremum bound).
On bounded ranges the fixed radial power $T_{s/2}$ has a uniform H\"older modulus with exponent $\min(1,s/2)$.
Therefore $V/|a|$ has a uniform modulus on $B_{5r/2}$.
If some point of $B_{2r}$ had $|V-a|>|a|/2$, that modulus would force $|V-a|\ge|a|/4$ on a ball of fixed positive relative measure inside $B_{5r/2}$.
Choosing $\epsilon_0$ smaller than that fixed lower bound on the normalized variance excludes this possibility.
We conclude
\begin{equation}\label{B-higher-warm}
cA\le Q\le CA\quad\hbox{throughout }B_{2r}.
\end{equation}

\par\smallskip\noindent\textbf{Anchored test on the warm ball.}\par
Let $\xi=T_{2/s}(a)$, so that $N_s(\xi)=a$ and $|\xi|=A$.
Use the differentiated system on $B_{2r}$, where $\langle DA_p(Du)\cdot,\cdot\rangle$ is between $c A^{p-2}$ and $CA^{p-2}$, and test the $i$th equation with $\eta^2(\partial_i u-\xi_i)$.
The constant part of $f$ has zero derivative, so represent its entire differentiated action by the distributional derivative of $f-f(0)$, using the center as zero.
The estimate $|f-f(0)|\le C K r^\theta$ and two applications of Young's inequality give
\begin{equation*}
\int\eta^2|H|^2\le Cr^{-2}\int_{B_{2r}}|Du-\xi|^2+
 C A^{-2(p-2)}K^2r^{2\theta}|B_{2r}|.
\end{equation*}
By \eqref{B-higher-warm} the radial powers obey $|V-a|\asymp A^{s/2-1}|Du-\xi|$ and $|DV|\le C A^{s/2-1}|H|$.
The first equivalence follows by writing squared distances as a radial difference squared plus the angular term, and applying the mean value theorem on the comparable interval of radii.
Multiplying the preceding estimate by $A^{s-2}$ gives
\begin{equation*}
\av_{B_r}|DV|^2\le Cr^{-2}D+C A^{s-2P}K^2r^{2\theta}.
\end{equation*}
If $K=0$ the last term is zero.
Otherwise the small variance condition gives $A^s=|a|^2>r^2K^{2/(1+\theta)}/\epsilon_0$, and hence $A^P\ge c Kr^{1+\theta}$.
Since $s<2P$, the last term is at most $CK^{s/P}$.
This proves \eqref{B-anchored} also in the small variance case.

\par\smallskip\noindent\textbf{Gehring and sharp upper obstruction.}\par
Choose an exponent $b\in(1,2)$ for the Sobolev--Poincar\'e inequality with target exponent two (e.g.\ $b=2n/(n+2)$ for $n\ge3$ and $b=3/2$ otherwise).
On any fixed compact outer ball take $K_*$ to be the source H\"older seminorm on that ball and set $G=|DV|+K_*^{1/(1+\theta)}$.
Equation \eqref{B-anchored} and Sobolev--Poincar\'e give
\begin{equation*}
\av_{B_r}G^2\le C\left(\av_{B_{4r}}G^b\right)^{2/b}
\end{equation*}
on every subball whose outer dilation is contained in the fixed ball.
The local Gehring lemma with fixed dilation gives $G\in L^{2+\delta}$ and the corresponding quantitative estimate in terms of the $L^2$ average on a fixed enlarged ball.
Applying \eqref{B-anchored} once there, and taking the full outer $K_*$ on $B_{Lr}$, proves \eqref{B-gehring}.
Finally the constant scalar source arising from one-coordinate flux $F(x)=x_1e_1$ gives $V=\sgn(x_1)|x_1|^{1/(1+\theta)}e_1$ and derivative size $c|x_1|^{-\theta/(1+\theta)}$.
It fails local $L^{(1+\theta)/\theta}$ at the crossing hyperplane, also after target-coordinate lifting.
This verifies the upper obstruction in the theorem.
\end{proof}

\subsection{Bounded variation sources and the critical weight}\label{B-dinisection}
We prove Theorem~\ref{B-dini}.
Write $Q=|Du|$ and $F=|Du|^{p-2}Du$.
We first record precisely the regularity inputs.
For $n\geq2$, local continuity of $Du$ follows from the vectorial potential estimate of Kuusi and Mingione \cite[Theorems 1.3 and 9.3]{KM}: on a relatively compact ball the Riesz potential of the bounded source tends uniformly to zero as the radius tends to zero.
For example, its integral form is bounded by $C_n\|f\|_\infty r$ at radius $r$.
Alternatively the Lorentz assumption $f\in L(n,1)$ in their Theorem 9.3 holds on every relatively compact ball.
The local stress theorem of Cianchi and Maz'ya \cite[Theorem 2.7]{CM19} gives $F\in W^{1,2}_{\rm loc}$.
The approximable solution requirement causes no issue here: restricting to any relatively compact ball, one may approximate its bounded source by smooth sources in $L^2\cap L^{p'}$ and solve the Dirichlet problems with the original weak solution as boundary datum.
Testing the difference equations and using the uniform $p$-monotonicity inequality gives strong $W^{1,p}$ convergence of these solutions, hence the local approximation and gradient convergence required in that theorem.
For $n=1$, both regularity inputs follow by integration of the equation $F'=-f$ and inversion of the radial stress.
Inverting the stress away from zero also gives $Du\in W^{1,2}_{\rm loc}(\{Q>0\})$ by the Lipschitz chain rule on compact warm subsets.
In particular its weak Hessian there is symmetric in its two spatial indices.

\begin{proof}
The conclusion is trivial when $L_w=0$; hence suppose $0<L_w<\infty$.
Extend $w$ by the constant $w(1)$ above one and put
\begin{equation*}
 \Phi(z)=\int_0^{2z}w(t)\,\frac{dt}{t}+L_w z^P,\qquad
 b(z)=w(z)+L_w z^P,\qquad
 \tau(z)=z\Phi'(z).
\end{equation*}
For $0<z\leq1$ the monotonicity of $w$ gives
\begin{equation}\label{B-dini-weights}
 0<\Phi(z)\leq(2+\log2)L_w,\qquad
 \Phi(z)\geq(\log2)w(z)+L_w z^P,\qquad
 \tau(z)=w(2z)+P L_w z^P\geq b(z).
\end{equation}

On $\{Q>0\}$ write $U_i=\partial_i u$ for the $i$th column of $Du$, $H_{ij}=\partial_{ij}u$, $q_i=\partial_i Q$ and $G=Du^{\mathrm T}Du/Q^2$.
All columns and Hessian entries take values in $\RR^N$, and $G$ is a symmetric positive semidefinite $n\times n$ matrix.
We have $0\leq G\leq I$ and $|q|^2\leq |H|^2$.
Indeed $q_i=Q^{-1}\sum_j U_j\cdot H_{ij}$, so the second inequality follows by Cauchy--Schwarz.
The first follows from the operator norm bound of a matrix by its Frobenius norm.

Fix a smooth nondecreasing cutoff $\chi=\chi_\delta(Q)$ equal to zero below $\delta$ and one above $2\delta$.
The distributional derivative of the system in direction $i$ is $-\operatorname{div}(\partial_iF)=\partial_i f$.
Use the vector test
\begin{equation*}
 v_i=\eta^2\chi\Phi(Q/M)\frac{U_i}{Q}
\end{equation*}
with value zero at $Q=0$.
For each $\delta>0$ its factors depending on $Du$ are locally bounded Lipschitz functions of the stress $F$ on its bounded range.
They are identically zero for $|F|^{1/P}\leq\delta$, and continuously differentiable off that neighborhood because $w$ is continuous.
Hence $v_i\in W^{1,2}(B;\RR^N)\cap C_c(B;\RR^N)$.
After extending by zero and mollifying, these tests converge uniformly and in $W^{1,2}$; for sufficiently small mollification widths their supports remain in $B$.
This permits the simultaneous limits in the $L^2$ pairing with $\partial_i F$ and the continuous-test pairing with the measure $\partial_i f$.
Summing over $i$ gives the legitimate identity
\begin{equation*}
 \sum_{i,j}\int_B\partial_iF_j\cdot\partial_jv_i\,dx
 =\int_B v:dDf,
\end{equation*}
where $v$ is the matrix of columns $v_i$.

At a warm point, with $z=Q/M$, suppress the argument $z$ in $\Phi$ and $\tau$.
The two factors entering the principal term are
\begin{equation*}
 \partial_iF_j=Q^{P-1}H_{ij}+(P-1)Q^{P-2}q_i U_j,\qquad
 \partial_j\left(\Phi(z)\frac{U_i}{Q}\right)
 =\frac{\Phi}{Q}H_{ij}+\frac{\tau-\Phi}{Q^2}q_j U_i.
\end{equation*}
The first two mixed products each reduce to a multiple of $|q|^2$, by the formula for $q_i$ and symmetry $H_{ij}=H_{ji}$.
The final product contains $G$.
More precisely, summing over both spatial indices gives the exact principal expression
\begin{equation}\label{B-dini-principal}
 Q^{P-2}\left\{\Phi|H|^2+[(P-2)\Phi+\tau]|q|^2
                       +(P-1)(\tau-\Phi)q^{\mathrm T}Gq\right\}.
\end{equation}
If $\tau\geq\Phi$, the last two terms in braces are nonnegative, since $P>1$ and $(P-2)\Phi+\tau=(P-1)\Phi+(\tau-\Phi)$.
In that case \eqref{B-dini-principal} is at least $Q^{P-2}\Phi|H|^2$.
If $\tau<\Phi$, use $q^{\mathrm T}Gq\leq |q|^2$ with the negative coefficient to bound \eqref{B-dini-principal} from below by
\begin{align*}
 Q^{P-2}\bigl\{\Phi |H|^2+(P\tau-\Phi)|q|^2\bigr\}
 &=Q^{P-2}\bigl\{\Phi (|H|^2-|q|^2)+P\tau|q|^2\bigr\}\\
 &\geq Q^{P-2}\min(\Phi,P\tau)|H|^2 .
\end{align*}
Therefore in both cases \eqref{B-dini-principal} dominates $c\,Q^{P-2}b(z)|H|^2$ by \eqref{B-dini-weights}, with an absolute positive $c$.
The factor of this term in the integrated identity is $\eta^2\chi$.

When the derivative acts on $\chi$, its contribution after summing is
\begin{equation*}
 \eta^2\chi'_\delta(Q)\Phi(z)Q^{P-1}
             \bigl\{|q|^2+(P-1)q^{\mathrm T}Gq\bigr\}\geq0.
\end{equation*}
Thus there is no sign loss from the transition across cold levels.
The array norm of $\partial_iF_j$ on the warm set is at most $P Q^{P-1}|H|$; the derivative of $\eta^2$ consequently gives an error at most
\begin{equation*}
 2P\chi|\eta||D\eta|\, Q^{P-1}\Phi(z)|H|.
\end{equation*}
After Young's inequality half of the principal lower bound is absorbed, leaving an error at most
\begin{equation*}
 C(p)\chi|D\eta|^2 Q^P\frac{\Phi(z)^2}{b(z)}
 \leq C(p)L_w M^P |D\eta|^2 ,
\end{equation*}
since $b(z)\geq L_w z^P$ and $\Phi(z)\leq C L_w$.
For the source measure, the Frobenius norm of $v$ is at most $(2+\log2)L_w\eta^2$, because the array $Du/Q$ has norm one.
The pairing is thus bounded by the second term on the right of \eqref{B-diniestimate}, with its indicated factor.
Dropping the nonnegative cutoff term and applying Fatou's lemma as $\delta\downarrow0$ proves \eqref{B-diniestimate}.

For necessity choose a fixed unit vector $a\in\RR^N$ and set
\begin{equation*}
 u(x)=\frac{P}{P+1}|x_1|^{1+1/P}a.
\end{equation*}
Then $F_1=x_1a$, all other columns of $F$ are zero, and $f=-a$ is constant.
Off the hyperplane $x_1=0$ one has $Q=|x_1|^{1/P}$ and $|H|=P^{-1}|x_1|^{1/P-1}$.
The weighted density equals $P^{-2}|x_1|^{-1}w(|x_1|^{1/P}/M)$.
Choosing a cutoff equal to one near the origin, its local integral diverges exactly when $\int_0^1 w(t)\,dt/t$ diverges.
This example is valid for every fixed pair $n,N$.
\end{proof}

\par\smallskip\noindent\textbf{The power and logarithmic consequences.}\par
For $s>P$, specialize the theorem to $w(z)=z^{s-P}$ to obtain local finiteness of $Q^{s-2}|H|^2$ on the warm set.
The fields $(Q^{s/2}-\delta^{s/2})_+Du/Q$, set to zero at $Q=0$, are locally Lipschitz functions of the locally bounded stress and converge uniformly to the desired field.
Their weak gradients have magnitudes bounded by $C(s)\mathbf1_{\{Q>\delta\}}Q^{s/2-1}|H|$.
Weak compactness in $W^{1,2}$ gives the claimed regularity.
The constant-source example in the theorem has derivative of the target field of size $\frac{s}{2P}|x_1|^{s/(2P)-1}$, which fails to belong locally to $L^2$ for all $s\leq P$.
The logarithmic assertion is the exact Dini condition in Theorem~\ref{B-dini}.

\subsection{Fractional consequences}\label{B-fractionalsection}
The preceding proofs also specify the maximal differentiability order below the integer threshold.
The complete unrestricted range of fractional integrability exponents is not asserted.

\begin{corollary}\label{B-fractional}
Assume either $f\in L^\infty_{\loc}$ and set $\theta=0$, or $f\in C^{0,\theta}_{\loc}$ with $0<\theta<1$.
Put $s_0=2P/(1+\theta)$ and let $0<s<s_0$.
For bounded sources set $\rho=2$.
For positive $\theta$, one may take $\rho=2+\delta$ from Theorem~\ref{B-higher}.
Then
\begin{equation*}
N_s(Du)\in W^{t,q}_{\loc}
\quad\text{if}\quad
0<t\le s/s_0,\qquad 1\le q<\infty,\qquad tq\le\rho.
\end{equation*}
For every $t>s/s_0$ with $t<1$, the universal conclusion fails for every finite $q\ge1$.
The counterexample may be chosen with bounded continuous source, and with the prescribed H\"older exponent when $\theta>0$.

For a locally Lipschitz source and $0<s<P$, one has $N_s(Du)\in W^{t,q}_{\loc}$ whenever $0<t<s/P$ and $tq\le2$.
At $t=s/P$ the diagonal assertion with $q=2P/s$ can fail even for a constant source.
\end{corollary}
\begin{proof}
If $0<t\le s/s_0$, the field $N_{s/t}(Du)$ belongs to $W^{1,\rho}_{\loc}$.
At the critical power this is Corollary~\ref{B-holder} when $\theta=0$, and Theorem~\ref{B-higher} when $\theta>0$.
At larger powers it follows by a Lipschitz radial composition on the locally bounded range of $Du$.
Apply Lemma~\ref{B-transfer-transfer} to a compactly supported localization of this field and use
\begin{equation*}
T_t(N_{s/t}(Du))=N_s(Du).
\end{equation*}
The Lipschitz-source assertion follows in the same way from $s/t>P$ and Corollary~\ref{B-holder}.

For sharpness use the plateau construction \eqref{B-plateauheight}.
On the selected plateau and zero subinterval of $I_j$, the field values differ by $A_j^{s/(2P)}$.
Their contribution to the $q$th power of its $W^{t,q}$ seminorm is at least
\begin{equation*}
c\ell_j^{1-tq}A_j^{sq/(2P)}.
\end{equation*}
In higher dimensions, additionally integrate over transverse points in a fixed interior ball with transverse displacement less than $\ell_j/2$.
The same lower bound results.
For positive $\theta$ the sum is $\sum_jc\ell_j^{1-(t-s/s_0)q}$, which diverges if $t>s/s_0$.
At $\theta=0$ the additional factor $(\log j)^{-sq/(2P)}$ does not change divergence.
A single construction works simultaneously for all these powers and orders.
The stronger failure of local bounded variation was established above.

Finally, for the constant-source example \eqref{B-crossing}, write $a=s/P\in(0,1)$.
Then $N_s(Du)=\sgn(x_1)|x_1|^{a/2}e$.
At $q=2/a$, pair $x_1=x>0$ with $y_1\in(-2x,-x)$, and in higher dimensions restrict transverse displacement to less than $x/2$.
The seminorm has lower bound proportional to
\begin{equation*}
\int_0^\varepsilon x^{(a/2-a)q}\,dx
=\int_0^\varepsilon\frac{dx}{x}=\infty.
\end{equation*}
This proves the stated endpoint failure, but does not exclude every smaller integrability exponent at that same order.
\end{proof}

\section{General constitutive laws and nonstandard growth}\label{C-section}
We distinguish monotone standard-growth systems, nonstandard convex integrands with fixed positive nondegeneracy, and a scalar equation with a flat flux region.
All estimates below are interior.
In the nonstandard setting, Irving and Koch \cite[Theorem 1.3 and Remark 1.4]{IK} establish the critical fine index one and ask whether it can be increased.
Their qualitative differentiability theorem will be used only for each smooth-data approximation, not for the uniform estimate proved below.
All sharpness assertions below refer to guarantees for a specified class, not to the regularity of every individual solution.
\subsection{Strongly monotone systems of standard growth}\label{C-standard-section}
We use the common radial-power-transfer Lemma~\ref{B-power-transfer} without repeating its proof.
Let $p>2$, $p'=p/(p-1)$, $a=2/p$, and $\beta=1-2/p$.
For $z\in\R^{m\times n}$ put
\begin{equation*}
 V_\mu(z)=(\mu^2+|z|^2)^{(p-2)/4}z,\qquad \mu\ge0 .
\end{equation*}
No gradient structure in $z$ is required of the operator below.
\begin{theorem}\label{C-standard}
Let $A(x,z)$ be a Carath\'eodory field on $\Omega\times\R^{m\times n}$.
On each ball compactly contained in $\Omega$ assume that there are $\nu>0$, $L<\infty$ and a fixed $\mu\ge0$ such that, writing $H=\mu+|z|+|w|$, one has
\begin{align*}
 \langle A(x,z)-A(x,w),z-w\rangle&\ge\nu H^{p-2}|z-w|^2,\\
 |A(x,z)-A(x,w)|&\le L H^{p-2}|z-w|,\qquad
 |A(x,z)|\le L(\mu+|z|)^{p-1},\\
 |A(x,z)-A(y,z)|&\le L|x-y|(\mu+|z|)^{p-1}.
\end{align*}
The inequalities are understood for a common full-measure choice of spatial representatives; the last inequality amounts to a local Lipschitz representative in $x$.
If $u\in W^{1,p}_{\loc}(\Omega;\R^m)$ solves $-\diver A(x,Du)=f$ and
\begin{equation*}
 f\in B^\beta_{b,q,\loc},\qquad p'\le b\le\infty,\qquad 1\le q\le b ,
\end{equation*}
then $V_\mu(Du)\in W^{1,2}_{\loc}$.
The same holds for $V_0(Du)$.
The region is sharp as a guarantee over the full class, by the isotropic examples in Theorem~\ref{B-critical-plane}.
This is not a necessity assertion for every fixed operator or for the subclass with $\mu>0$ fixed.
\end{theorem}
\par\smallskip\noindent\textbf{Approximation in the energy dual.}\par
Work in $B\Subset\Omega$ using a slightly larger ball on which the assumptions hold.
Choose a smooth cutoff $\zeta$ equal to one in a neighbourhood of $\overline B$.
In addition to belonging to $B^\beta_{b,q}(\R^n)$, $\zeta f$ extended by zero lies in $W^{-1,p'}(\R^n)$ by the equation and the growth bound on $A(x,Du)$.
Let $f_j$ be smooth convolutions of this extension.
Then $f_j\to f$ in $W^{-1,p'}(B)$ and $\sup_j\|f_j\|_{B^\beta_{b,q}(\R^n)}<\infty$, including at $b=\infty$.
For each $j$ the monotone Dirichlet problem with datum $f_j$ on $u+W^{1,p}_0(B)$ has a unique solution $u_j$ by the coercive monotone operator theorem.
Indeed the growth inequality gives boundedness in the energy dual, the Carath\'eodory hypothesis gives hemicontinuity, and the first inequality gives coercivity relative to the chosen boundary extension.
Testing the difference against $u_j-u$ gives $Du_j\to Du$ in $L^p(B)$, since $H^{p-2}|z-w|^2\ge|z-w|^p$.
No smoothness of $u_j$ and no uniform pointwise gradient bound are used.
\par\smallskip\noindent\textbf{An a priori difference inequality.}\par
Fix $j$ temporarily and abbreviate $v=u_j$, $z=Dv$ and $F=f_j$.
For a coordinate direction $i$ and a nonzero small scalar $h$, write $\tau_h g(x)=g(x+h e_i)$ and $\delta_hg=(\tau_h g-g)/h$.
For a smooth $0\le\eta\le1$ compactly supported in $B$, the translated weak equation tested by $\eta^2\delta_h v$ gives
\begin{equation}\label{C-eq}
 \int\eta^2\delta_h[A(\cdot,z)]\cdot\delta_h z
 =\int\eta^2\delta_h F\cdot\delta_h v
 -2\int\eta\,\delta_h[A(\cdot,z)]\cdot(\delta_h v\otimes D\eta).
\end{equation}
Here $h$ is small enough that all test functions are interior.
Split the coefficient quotient into $B_h=[A(x+h e_i,\tau_h z)-A(x+h e_i,z)]/h$ and $C_h=[A(x+h e_i,z)-A(x,z)]/h$.
Put $W=\mu+|z|+|\tau_h z|$.
Then $B_h\cdot\delta_hz\ge\nu W^{p-2}|\delta_hz|^2$, $|B_h|\le LW^{p-2}|\delta_hz|$, and $|C_h|\le LW^{p-1}$.
By Young's inequality the $C_h\cdot\delta_hz$ term costs at most a small fraction of the principal term plus $C\int\eta^2W^p$.
The cutoff term involving $B_h$ costs at most another small fraction plus $C\int |D\eta|^2W^{p-2}|\delta_hv|^2$.
The cutoff term involving $C_h$ is bounded by the sum of these two nonprincipal costs.
Consequently, since $|\delta_h V_\mu(z)|^2\le C W^{p-2}|\delta_hz|^2$ by the derivative bound on $V_\mu$ along segments, we find
\begin{equation}\label{C-difference}
 c\int \eta^2|\delta_h V_\mu(z)|^2
 \le C\int \eta^2 W^p+C\int |D\eta|^2 W^{p-2}|\delta_hv|^2
 + \int\eta^2\delta_h F\cdot\delta_hv .
\end{equation}
Both $W$ and $\delta_hv$ are uniformly bounded locally in $L^p$ as $h\to0$.
For the fixed smooth $F$ the last term is bounded independently of $h$.
The $L^2$ difference quotient characterization, applied on smaller balls, gives $V_\mu(z)\in W^{1,2}_{\loc}$ for this approximant.
Letting $h\to0$ in \eqref{C-difference} is now justified since the quotient of $V_\mu(z)$ converges to its weak derivative locally in $L^2$, $W\to\mu+2|z|$ and $\delta_hv\to\partial_i v$ locally in $L^p$, and the smooth source quotient converges uniformly.
Summing over $i$ yields
\begin{equation}\label{C-apriori}
 c E_\eta\le C K_\eta+\sum_i\int(\partial_i F)\cdot\eta^2\partial_iv,\qquad
 E_\eta=\int\eta^2|D V_\mu(z)|^2,\quad
 K_\eta=\int_{\operatorname{supp}\eta}(\eta^2+|D\eta|^2)(\mu+|z|)^p.
\end{equation}
\par\smallskip\noindent\textbf{The uniform estimate.}\par
The radial map $V_0\circ V_\mu^{-1}$ is Lipschitz with constant at most $p/2$ independently of $\mu$.
For $\mu=0$ it is the identity.
In general $V_\mu$ has radial law $\lambda(t)=t(\mu^2+t^2)^{(p-2)/4}$, which satisfies $\lambda(t)\ge t^{p/2}$ and $\lambda'(t)\ge t^{p/2-1}$ at $t>0$.
These inequalities bound the tangential and radial derivatives of the composition by $1$ and $p/2$; continuity at zero gives the same global Lipschitz bound.
Thus $|D V_0(z)|\le C|D V_\mu(z)|$ almost everywhere along the Sobolev field and
\begin{equation*}
 \|\eta^p V_0(z)\|_{W^{1,2}(\R^n)}^2\le C(E_\eta+K_\eta)
\end{equation*}
after extension by zero.
Writing $T_a(y)=|y|^{a-1}y$ at $y\ne0$, $T_a(0)=0$, the exact cutoff identity is
\begin{equation*}
 T_a(\eta^p V_0(z))=\eta^2 z .
\end{equation*}
Let $k=b'$ if $b<\infty$, and $k=1$ if $b=\infty$.
Since $b\ge p'$, $ak\le2$.
Lemma~\ref{B-power-transfer} gives
\begin{equation*}
 \|T_a(U)\|_{W^{a,k}}\le C|\{U\ne0\}|^{1/k-a/2}\|U\|_{W^{1,2}}^a
\end{equation*}
for compactly supported $U$.
Differentiation maps $B_{b,b}^\beta$ to $B^{-a}_{b,b}$ since $a+\beta=1$.
The dyadic pairing with $B^a_{k,k}=W^{a,k}$ gives
\begin{equation*}
 \left|\sum_i\int(\partial_i F)\cdot\eta^2\partial_i v\right|
 \le C\|F\|_{B^\beta_{b,q}}|\operatorname{supp}\eta|^{1/k-1/p}
              (E_\eta+K_\eta)^{1/p} .
\end{equation*}
Here we used $q\le b$; at $b=\infty$ one uses the direct dyadic $\ell^\infty,\ell^1$ pairing, not reflexive duality.
Young's inequality and \eqref{C-apriori} imply
\begin{equation*}
 E_\eta\le C K_\eta+
 C|\operatorname{supp}\eta|^{1-p'/b}\|F\|_{B^\beta_{b,q}}^{p'} .
\end{equation*}
This is uniform in $j$ because $Du_j$ is bounded in $L^p(B)$ and the cutoff and local source extension are fixed.
Weak compactness and the almost everywhere convergence along a subsequence identify $V_\mu(Du)$ as the local $W^{1,2}$ limit, weakly in that space.
The Lipschitz composition above gives the assertion for $V_0$ as well.

\subsection{Nonstandard growth at fixed positive nondegeneracy}\label{C-nonstandard-section}
Throughout this subsection $n\ge2$, $m\ge1$, $p>2$, $\mu>0$, $p'=p/(p-1)$, and $\beta=1-2/p$.
The letter $Q$ denotes an upper growth exponent, whereas $d$ denotes the fine index of a Besov space.
Let $\Omega$ be bounded and Lipschitz, let $g\in W^{1,Q}(\Omega;\R^m)$, and let $F:\Omega\times\R^{m\times n}\to\R$ be measurable in $x$ and continuously differentiable in $z$.
The structural assumptions used below are
\begin{align}
 &z\longmapsto F(x,z)-\nu|V_\mu(z)|^2
       \quad\hbox{is convex},\label{C-H1}\\
 &|F(x,z)|\le L(1+|z|)^Q,\label{C-H2}\\
 &|F(x,z)-F(y,z)|\le L|x-y|(1+|z|)^Q,\label{C-H3}\\
 &|D_zF(x,z)-D_zF(y,z)|\le L|x-y|(1+|z|)^{Q-1}.\label{C-H4}
\end{align}
Here $\nu,L>0$ are uniform and the spatial inequalities are understood for common representatives.
These are the assumptions of \cite{IK} with spatial exponent one, written with equivalent growth weights.
They imply uniform $p$-coercivity.
Indeed convexity and \eqref{C-H2} bound $|F(x,0)|+|D_zF(x,0)|$ uniformly, and \eqref{C-H1} then gives $F(x,z)\ge\nu|V_\mu(z)|^2-C(1+|z|)\ge c|z|^p-C$.

For $f\in W^{-1,p'}(\Omega;\R^m)$, define
\begin{equation*}
 \mathcal F(v)=\int_\Omega F(x,Dv)\,dx-\langle f,v-g\rangle
 \quad\hbox{on }g+W^{1,Q}_0(\Omega;\R^m).
\end{equation*}
Its relaxation on $g+W^{1,p}_0(\Omega;\R^m)$ is the infimum of the lower limits of $\mathcal F(v_j)$ over sequences from the higher-growth class converging weakly in $W^{1,p}$.
A relaxed minimizer means a minimizer of this relaxed functional.

\begin{theorem}\label{C-nonstandard}
Let $u$ be a finite-energy relaxed minimizer and suppose either
\begin{enumerate}
\item $p<Q<p(1+1/n)$ and \eqref{C-H1}--\eqref{C-H4} hold; or
\item $p<Q<np/(n-1)$, \eqref{C-H1}, \eqref{C-H2}, \eqref{C-H4} hold, and $u\in W^{1,Q}(\Omega;\R^m)$ is known a priori.
\end{enumerate}
The source belongs to $W^{-1,p'}(\Omega)$ in both cases.
For $1\le b,d\le\infty$, the exact universal region in which the additional condition $f\in B^\beta_{b,d,\loc}$ guarantees $V_\mu(Du)\in W^{1,2}_{\loc}$ is
\begin{equation}\label{C-positive-plane}
\begin{cases}
 b>p',\quad 1\le d\le\infty,&n\ge2,\\
 b=p',\quad d\le2,&n=2,\\
 b=p',\quad d\le p',&n\ge3.
\end{cases}
\end{equation}
The same positive conclusion holds for $V_0(Du)$; the exactness assertion here concerns $V_\mu(Du)$.
Every omitted pair fails already for the regularized autonomous isotropic operator with this fixed $\mu$, with bounded-gradient minimizers.
The counterexample sources need not be bounded.
The constants need not be uniform as $\mu\downarrow0$.
\end{theorem}

The additional assumption in case (ii) is genuinely an assumption, not a conclusion of the theorem.
Neither the borderline growth equality nor a larger autonomous growth gap is included.
No upper bound on $D_z^2F$, and indeed no second differentiability of $F$ in $z$, is required.
\begin{lemma}\label{C-inverse}
Write $a=2/p$ and $S=V_\mu^{-1}$, the radial inverse in the matrix space.
If $a<c<1$, $1\le k<\infty$ and $ck\le2$, then for every compactly supported $Y\in W^{1,2}(\R^n)$,
\begin{equation*}
\|S(Y)\|_{W^{c,k}}\le C_{\mu,p,c,k,n}
|\{Y\ne0\}|^{1/k-c/2}\|Y\|_{W^{1,2}}^c .
\end{equation*}
The statement applies componentwise to the matrix-valued radial inverse, with the constant also allowed to depend on the matrix dimension.
\end{lemma}
\begin{proof}
Use the localized maximal-function estimate in the proof of Lemma~\ref{B-power-transfer}, before its radial-power specialization.
More precisely, for bounded compactly supported $g\in W^{1,2}$ it supplies
\begin{equation*}
[g]_{W^{c,k}}^k\le C\|g\|_\infty^{k(1-c)}
\|Dg\|_2^{ck}|\{g\ne0\}|^{1-ck/2}.
\end{equation*}
The same proof is valid for vector-valued $g$, by the norm bound for increments along almost every coordinate line.
Apply this to $g_j=\psi(2^{-j}|Y|)S(Y)$ for a smooth dyadic partition in the nonzero amplitude, and denote its amplitude shell by $E_j$.
The radial formula for $V_\mu$ shows that on such shells, for $j\ge0$,
\begin{equation*}
\|g_j\|_\infty\le C_\mu 2^{ja},\qquad
|Dg_j|\le C_\mu 2^{j(a-1)}|DY|\mathbf1_{E_j}.
\end{equation*}
For $j<0$ these bounds are respectively $C_\mu2^j$ and $C_\mu|DY|\mathbf1_{E_j}$, since the inverse is globally Lipschitz and vanishes at zero.
Thus the amplitude coefficient in the shell seminorm bound is $C_\mu2^{jk(a-c)}$ for $j\ge0$ and $C_\mu2^{jk(1-c)}$ for $j<0$.
Both are bounded.
At each pair of spatial points only a bounded number of shells are active.
Summation of the $k$th powers and H\"older's inequality over the shells, using their bounded overlap, give the asserted seminorm estimate.
For $ck=2$ use direct summation.
The $L^k$ estimate follows from $|S(Y)|\le C_\mu|Y|^c$ and H\"older on the finite support.
\end{proof}

\par\smallskip\noindent\textbf{Strong convergence of the variational approximations.}\par
Fix a ball $B\Subset\Omega$ and a smooth cutoff $\zeta$ equal to one on a neighbourhood of its closure.
Replace $f$ by
$f_j=f-\zeta f+\rho_j*(\zeta f)$, where the localized product is extended by zero and $\rho_j$ is a smooth approximation to the identity.
Thus $f_j\to f$ in $W^{-1,p'}(\Omega)$, the $f_j$ are smooth on $B$, and the global Besov norms of $\rho_j*(\zeta f)$ are uniformly bounded by $\|\zeta f\|_{B^\beta_{b,d}(\R^n)}$.
For $\varepsilon_j\downarrow0$, $0<\varepsilon_j\le1$, minimize
\begin{equation*}
 \int_\Omega F(x,Dv)+\varepsilon_j |Dv|^Q-\langle f_j,v-g\rangle
\end{equation*}
over $g+W^{1,Q}_0(\Omega)$, obtaining $u_j$ by the direct method.
The global coercivity and comparison with a fixed member of this class give a uniform $W^{1,p}$ bound.
Every weak limit is a minimizer of the relaxed functional: the lower bound follows from its definition, using the strong convergence of the data in the dual, and the upper bound follows by comparing against any fixed $W^{1,Q}$ recovery member and then taking the infimum along a recovery sequence.
The relaxed functional is uniformly strictly convex:
\begin{equation*}
 {\overline{\mathcal F}}\!\left(\frac{v+w}{2}\right)
 +c\|Dv-Dw\|_p^p\le\frac12(\overline{\mathcal F}(v)+\overline{\mathcal F}(w)).
\end{equation*}
The inequality on the original $W^{1,Q}$ class follows from the first structural assumption; the relaxed version follows by taking recovery sequences for both fields and weak lower semicontinuity of the derivative norm.
It proves uniqueness of the relaxed minimizer.
Since the relaxed energies of $u_j$ are bounded above by the penalized energies with the uniformly vanishing difference of linear source terms, these relaxed energies converge to the minimum.
Applying the midpoint inequality to $u_j$ and $u$ proves $u_j\to u$ strongly in $W^{1,p}$.

In case (ii), choose the convolution scales so that
\begin{equation*}
 \|f_j-f\|_{W^{-1,p'}(\Omega)}\le\varepsilon_j^2.
\end{equation*}
Since $u-g\in W^{1,Q}_0(\Omega)$ on the Lipschitz domain, $u$ is an admissible higher-growth comparison.
The relaxed value at a higher-growth field is its original value by convex weak lower semicontinuity and the constant recovery sequence.
Consequently minimality gives
\begin{equation*}
 \mathcal F(u_j)+\varepsilon_j\int_\Omega|Du_j|^Q
 \le\mathcal F(u)+\varepsilon_j\int_\Omega|Du|^Q
       +|\langle f_j-f,u_j-u\rangle|,
 \qquad \mathcal F(u_j)\ge\mathcal F(u).
\end{equation*}
The uniform $W^{1,p}$ bound therefore implies
\begin{equation}\label{C-Qbound}
 \int_\Omega|Du_j|^Q\le\int_\Omega|Du|^Q+C\varepsilon_j.
\end{equation}

\par\smallskip\noindent\textbf{Qualitative differentiability for each approximation.}\par
Put $F_j(x,z)=F(x,z)+\varepsilon_j|z|^Q$ and $A_j=D_zF_j$.
For each fixed $j$, $u_j$ is a local pointwise $W^{1,Q}$ minimizer with smooth source on $B$.
On any smaller ball it is also a relaxed minimizer in the Dirichlet class with trace $u_j$, because every recovery sequence has energy at least its pointwise minimum.
We apply the interior conclusion of \cite[Theorem 1.3 and Remark 1.4]{IK} on a smaller ball, with spatial exponent $\alpha=1$ and smooth source in $B^{1-2/p}_{p',1}$.
The theorem applies under the growth gap $Q<(n+1)p/n$ and hypotheses \eqref{C-H1}--\eqref{C-H4}; its separate a priori $W^{1,Q}$ clause allows $Q<np/(n-1)$ and omits \eqref{C-H3}.
The regularized integrand satisfies the same conditions for fixed $j$, and the pointwise minimizer is relaxed in its own trace class as just explained.
Taking the endpoint Sobolev order in that result gives
\begin{equation*}
 V_\mu(Du_j)\in W^{1,2}_{\loc}(B)
\end{equation*}
for each fixed $j$.
No uniform estimate from that theorem is used, since the smooth source norms in its finer scale need not be uniformly bounded.
The ordinary Sobolev embedding and either stated growth gap imply, for fixed $j$, $Du_j\in L^{2Q-p}_{\loc}(B)$.
Also $Du_j\in W^{1,2}_{\loc}(B)$ because $V_\mu^{-1}$ is Lipschitz for fixed $\mu>0$.
Only the finiteness of these norms on compact subballs will be used initially.

\par\smallskip\noindent\textbf{A discrete energy estimate without an upper Hessian bound.}\par
Fix $j$ and write $v=u_j$, $z=Dv$, $V=V_\mu(z)$, and $A=A_j$.
All constants below may depend on $\mu$ and the local structural constants but not on $j$.
The convex growth hypotheses give $|A(x,z)|\le C(1+|z|)^{Q-1}$ by testing convexity against points at distance $1+|z|$.
Moreover
\begin{equation*}
 \langle A(x,z)-A(x,w),z-w\rangle\ge c|V_\mu(z)-V_\mu(w)|^2 .
\end{equation*}
For $\mu>0$ we have the inverse difference estimate
\begin{equation}\label{C-inv}
 |z-w|\le C_\mu(1+|z|+|w|)^{1-p/2}|V_\mu(z)-V_\mu(w)|.
\end{equation}
Both inequalities follow from the classical two-point norm comparison for $V_\mu$ and the first convexity hypothesis.
Fix concentric balls $B_t\subset B_R\Subset B$ with $R-t<1$.
Choose a cutoff $0\le\eta\le1$, equal to one on $B_t$ and supported in $B_{(t+R)/2}$, with $|D\eta|\le C/(R-t)$ and $|D^2\eta|\le C/(R-t)^2$.
Write $\tau_h$ for translation by $he_i$ and $\delta_h=(\tau_h-I)/h$.
The discrete weak equation for an interior test gives
\begin{equation*}
 \int\eta^2\delta_h[A(\cdot,z)]\cdot\delta_h z
 =\int\delta_h f_j\cdot\eta^2\delta_hv
   -\int\delta_h[A(\cdot,z)]\cdot(\delta_h v\otimes D\eta^2).
\end{equation*}
Take $0<|h|<(R-t)/8$.
Splitting the coefficient quotient into its gradient and spatial parts, monotonicity controls the gradient part by $c\int \eta^2|\delta_hV|^2$.
The spatial part has absolute value bounded by
\begin{equation*}
 C\int \eta^2(1+|z|)^{Q-p/2}|\delta_hV|
\end{equation*}
by the last structural assumption and \eqref{C-inv}.
This error is absorbed into a small part of the left side plus $C\int_{B_R}(1+|z|)^{2Q-p}$.

For the cutoff term, move the difference back to the test by translation invariance of integration.
With $G=D\eta^2$, this term is, up to its sign, a sum of integrals of the form
\begin{equation*}
 \int A(x,z)\cdot\left(G\otimes\delta_{-h}\delta_h v+
          \delta_{-h}G\otimes\tau_{-h}\delta_h v\right),
\end{equation*}
with the tensor products understood in the order of the original weak test.
The second term is bounded by $C(R-t)^{-2}\|1+|z|\|_{L^Q(B_R)}^Q$ using H\"older and the line integral estimate for the first difference of $v$.
For the first term use the line identity
\begin{equation*}
 \delta_{-h}\delta_h v(x)
 =\frac1h\int_0^1\bigl(\partial_i v(x+\lambda he_i)-\partial_i v(x-\lambda he_i)\bigr)\,d\lambda
\end{equation*}
and split this gradient difference through $z(x)$.
For each summand \eqref{C-inv} yields
\begin{equation*}
 |A(x,z(x))|\,|z(x\pm\lambda h e_i)-z(x)|
 \le C(1+|z(x)|)^{Q-p/2}|V(x\pm\lambda he_i)-V(x)|.
\end{equation*}
Since $V$ is already locally $W^{1,2}$ for this fixed approximant, the $L^2$ norm of the last difference divided by $h$ on the cutoff region is at most $\lambda\|DV\|_{L^2(B_R)}$.
It follows that the absolute value of the whole first term is bounded by
\begin{equation*}
 C(R-t)^{-1}\left(\int_{B_R}(1+|z|)^{2Q-p}\right)^{1/2}
                  \left(\int_{B_R}|DV|^2\right)^{1/2}.
\end{equation*}

For the fixed approximation $\delta_hV\to \partial_iV$ in local $L^2$, $\delta_hv\to\partial_iv$ in local $L^p$, and the smooth source difference converges uniformly on the cutoff region.
Combining the preceding estimates, taking the limit and summing over $i$ gives, with $E(R)=\int_{B_R}|DV|^2$,
\begin{align*}
 cE_\eta \le {}& C (R-t)^{-2} \int_{B_R}(1+|z|)^{2Q-p}\\
 &+C(R-t)^{-1}\left(\int_{B_R}(1+|z|)^{2Q-p}\right)^{1/2}E(R)^{1/2}
 + \sum_i\int (\partial_i f_j)\cdot\eta^2\partial_i v ,
\end{align*}
where $E_\eta=\int\eta^2|DV|^2$.

\par\smallskip\noindent\textbf{The source estimate.}\par
If $b\ge p'$ and $d\le b$, the argument following \eqref{C-apriori} applies without change to the present $V_\mu(Du_j)$.
In fact $T_{2/p}(\eta^pV_0(z))=\eta^2z$, and the Lipschitz map $V_0\circ V_\mu^{-1}$ gives
\begin{equation}\label{C-source-basic}
 \left|\sum_i\int\partial_i f_j\cdot\eta^2\partial_i v\right|
 \le C\|\zeta f\|_{B^\beta_{b,d}}
 \left(E_\eta+(R-t)^{-2}\int_{B_R}(1+|z|)^p\right)^{1/p}.
\end{equation}
Here and below fixed volume factors are included in $C$.
For $b>p'$ the fixed positive $\mu$ gives a stronger estimate.
Put $k=b'$ for finite $b$ and $k=1$ for $b=\infty$.
Choose
\begin{equation*}
 \frac2p<c<\min(1,2/k).
\end{equation*}
Let $\psi$ equal one near $\operatorname{supp}\eta$, be supported in $B_R$, and satisfy $|D\psi|\le C/(R-t)$.
For $Y=\psi V_\mu(z)$, extended by zero, we have
\begin{equation*}
 \|Y\|_{W^{1,2}}^2
 \le C\left(E(R)+(R-t)^{-2}\int_{B_R}(1+|z|)^p\right),
 \qquad \eta^2V_\mu^{-1}(Y)=\eta^2z .
\end{equation*}
Lemma~\ref{C-inverse} and multiplication by $\eta^2$ imply
\begin{equation*}
 \|\eta^2z\|_{W^{c,k}}
 \le C(R-t)^{-1}
 \left(E(R)+(R-t)^{-2}\int_{B_R}(1+|z|)^p\right)^{c/2}.
\end{equation*}
To see the cutoff factor directly, split the increment of a product and use
$|\eta(x+h)^2-\eta(x)^2|\le\min(2,C|h|/(R-t))$.
The fractional kernel is integrable after this minimum is inserted.
Moreover $W^{c,k}\subset B^{2/p}_{k,1}$, since the dyadic weights gain the summable factor $2^{-j(c-2/p)}$.
Pairing with $Df_j\in B^{-2/p}_{b,\infty}$ now pays every source fine index, with an arbitrarily small coefficient of $E(R)$ after Young's inequality.

At $b=p'$ in dimension two, we also use $B^\beta_{p',2}\subset L^2$.
Indeed $\beta=2(1/p'-1/2)$, and the blockwise Bernstein inequality followed by square summation gives $B^\beta_{p',2}\subset B^0_{2,2}=L^2$.
The inverse $V_\mu^{-1}$ is globally Lipschitz for fixed positive $\mu$.
Integration by parts therefore yields
\begin{equation*}
 \left|\sum_i\int\partial_i f_j\cdot\eta^2\partial_i v\right|
 \le C_\mu\|f_j\|_{L^2(B_R)}
 \left(E_\eta^{1/2}+(R-t)^{-1}\|z\|_{L^2(B_R)}\right).
\end{equation*}
The ordinary $p$ energy controls the final gradient norm.
Thus all parameters in \eqref{C-positive-plane} are reduced to the common inequality
\begin{equation}\label{C-hole}
 E(t)\le \vartheta E(R)
   +C_\vartheta(R-t)^{-2}\int_{B_R}(1+|z|)^{2Q-p}
   +C_\vartheta(R-t)^{-M},
\end{equation}
where $\vartheta>0$ is arbitrary and $M<\infty$ is fixed.
All constants are uniform in the approximation index.

\par\smallskip\noindent\textbf{Interpolation and passage to the limit.}\par
Keep $R_0\le t<R\le2R_0$ with the closed outer ball interior.
In case (i), the uniform $L^2$ norm of $V=V_\mu(z)$ and
$(1+|z|)^{2Q-p}\le C(1+|V|^{k_0})$, $k_0=2(2Q-p)/p$, give
\begin{equation*}
 \int_{B_R}(1+|z|)^{2Q-p}\le C(1+E(R)^\rho),
 \qquad \rho=\frac{n(Q-p)}p<1
\end{equation*}
when $n>2$.
Indeed interpolation between $L^2$ and $L^{2n/(n-2)}$, followed by Sobolev--Poincar\'e, gives the energy exponent $n(k_0-2)/4$.
In dimension two a sufficiently large finite Sobolev exponent gives an exponent arbitrarily close to $\rho$, still below one.

In case (ii), \eqref{C-Qbound} gives instead the uniform base norm $V\in L^r$ with $r=2Q/p$.
For $n>2$, interpolation of $L^{k_0}$ between $L^r$ and $L^{2n/(n-2)}$ gives energy exponent
\begin{equation*}
 \rho=\frac{k_0-r}{2-r(n-2)/n}
      =\frac{2(Q-p)/p}{2-2Q(n-2)/(np)}<1 .
\end{equation*}
The final inequality is exactly $Q<np/(n-1)$.
In dimension two the limiting exponent is $(Q-p)/p<1$, and again a sufficiently large finite Sobolev exponent suffices.
The ordinary Sobolev inequalities are applied on balls in a fixed interval of radii, so their constants are uniform.

In either case Young's inequality gives
\begin{equation*}
 \int_{B_R}(1+|z|)^{2Q-p}\le\delta E(R)+C\delta^{-N}
\end{equation*}
with $N<\infty$ independent of the approximation.
Choose $\delta$ proportional to $(R-t)^2$ in \eqref{C-hole}.
After decreasing $\vartheta$, this gives
\begin{equation*}
 E(t)\le\theta E(R)+C_\theta(R-t)^{-M_1}
\end{equation*}
with arbitrarily small $\theta$ and a fixed $M_1$.
Iterate on $R_j=2R_0-R_02^{-j}$ with $\theta2^{M_1}<1$.
The terminal term is bounded by $\theta^jE(2R_0)$ and tends to zero for each fixed approximation, since the qualitative differentiability has already been established on the closed outer ball.
We obtain a uniform bound on $E(R_0)$.
Weak compactness and the strong $W^{1,p}$ convergence identify the weak Sobolev limit with $V_\mu(Du)$.
The Lipschitz composition with $V_0\circ V_\mu^{-1}$ completes the positive proof.
\par\smallskip\noindent\textbf{Sharpness for each fixed positive $\mu$.}\par
Take the isotropic operator $A_\mu(z)=(\mu^2+|z|^2)^{(p-2)/2}z$.
Its convex primitive satisfies the structural assumptions of Theorem~\ref{C-nonstandard} for a sufficiently small lower convexity constant and for any admitted upper exponent $Q>p$.
This follows directly from the Hessian of the primitive, comparable to $(\mu^2+|z|^2)^{(p-2)/2}I$, and the upper Hessian bound of $|V_\mu|^2$ by a constant times this same weight.
We use one scalar component, setting all other target components to zero.
Fix a nonzero $\phi\in C^\infty_c(B_1)$, and on disjoint balls of radius $\ell_j=2^{-j}$ put bumps
\begin{equation*}
u_{j,i}(x)=\ell_j a_j\phi((x-x_{j,i})/\ell_j),\qquad
1\le i\le M_j,\quad 0<a_j\le1.
\end{equation*}
Set $u$ equal to their sum, zero outside the balls.
The generation-$j$ balls can be placed in disjoint cubes of side at most $C(M_j+1)^{1/n}\ell_j$.
For the choices below the sum of these side lengths is finite, and after a fixed rescaling all cubes can be placed in an interior ball, accumulating at an interior point.
The gradients are bounded, and the total volume is finite.
The finite partial sums therefore converge strongly in $W^{1,p}_0$ to $u$, which is also $W^{1,Q}_0$.
Define $f=-\operatorname{div}A_\mu(Du)$.
This source belongs to the global energy dual by boundedness of $Du$.
The convex Euler equation implies that $u$ is the unique pointwise and relaxed minimizer for its zero boundary data: every competitor has energy at least that of $u$, and the constant sequence at $u\in W^{1,Q}_0$ realizes the relaxed value.

For bounded gradient and fixed $\mu>0$, the derivatives of the flux are uniformly bounded, and $DV_\mu$ as a matrix map is uniformly positive definite.
Thus every bump contributes at least $c_\mu a_j^2\ell_j^{n-2}$ to the stress derivative energy.
The source block supported on its generation has $L^b$ norm at most $C_\mu(a_j/\ell_j)(M_j\ell_j^n)^{1/b}$, and its derivative has this bound times $C\ell_j^{-1}$.
This follows by two differentiations of the fixed rescaled profile, using bounded derivatives of $A_\mu$ on the gradient range.
All positive-measure source blocks are ordinary smooth functions, and their sum agrees distributionally with $f$ by strong energy convergence.
The normalized Besov difference sequence is controlled by convolution of
\begin{equation*}
d_j=\ell_j^{-\beta}(a_j/\ell_j)(M_j\ell_j^n)^{1/b}
\end{equation*}
with the summable two-sided kernel formed from $2^{-(1-\beta)h}$ for $h\ge0$ and $2^{\beta h}$ for $h<0$.
Hence $(d_j)\in\ell^d$ implies the claimed Besov membership, including $b=1$.
The block $L^b$ norms themselves sum since they are bounded by $C\ell_j^\beta d_j$.
The following examples use only finite $b$, since no parameter with $b=\infty$ is excluded.

For $n\ge3$, take $a_j=1$ and $M_j=\lfloor \ell_j^{-(n-2)}/j\rfloor$ for sufficiently large $j$.
The stress energy in each generation is comparable from below to $1/j$, and the covering cube side is at most $C\ell_j^{2/n}j^{-1/n}$.
Since $1+\beta=2/p'$, the source sequence satisfies
\begin{equation*}
d_j\le C j^{-1/b}\ell_j^{2(1/b-1/p')}.
\end{equation*}
For $b<p'$ this is summable in $\ell^1$, and for $b=p'$ it is summable in every $\ell^d$ with $d>p'$ (also bounded for $d=\infty$).
For $n=2$, take instead $M_j=1$ and $a_j=j^{-1/2}$.
Again the energy in each generation is at least $c/j$, while
\begin{equation*}
d_j=j^{-1/2}\ell_j^{2(1/b-1/p')}.
\end{equation*}
This excludes all fine indices at $b<p'$ and every $d>2$ at $b=p'$.
In both dimensions the total derivative energy diverges in every neighborhood of the chosen accumulation point, because a Sobolev stress would have its classical derivative on each smooth bump.
Thus $V_\mu(Du)\notin W^{1,2}_{\mathrm{loc}}$.
This proves all the claimed failures for the fixed regularized operator.

\section{Homogeneous weighted regularity and higher derivatives}\label{A:sec:homogeneous-main}
\subsection{Main statements}\label{A:sec:intro}
Let $\Omega\subset\R^n$ be open, let $n\ge2$, $N\ge1$, and let $p>2$.
We consider weak solutions $U\in W^{1,p}_{\rm loc}(\Omega;\R^N)$ of
\begin{equation}\label{A:eq:system}
\Div\bigl(|DU|^{p-2}DU\bigr)=0.
\end{equation}
The divergence is taken row by row.
Here and below the warm set means the set of positive gradient magnitude, and its complement is called the critical set.
We write
\begin{equation}\label{A:eq:notation}
P=p-1,\qquad b=p-2,\qquad Q=|DU|,\qquad
N_s=Q^{s/2-1}DU,\qquad s>0,
\end{equation}
where the matrix norm is the Hilbert--Schmidt norm and $N_s$ is defined to be zero on $\{Q=0\}$.
For a scalar solution we write $u$ in place of $U$.
The classical interior regularity theory gives $U\in C^{1,\alpha}_{\rm loc}$ for some $\alpha>0$, and the solution is smooth on
$\cW=\{Q>0\}$; see \cite{A:Uhlenbeck,A:DSV}.
All Hessians inside integrals over $\cW$ are initially understood classically.
Their distributional interpretation, where asserted, is proved below.

Scalar weighted estimates at powers above $m=(p-1)(n-2)/(n-1)$ were obtained in \cite{A:DFZZ,A:Sarsa,A:KS}.
The integrated argument in \cite{A:Kim} crosses $m$ by a positive amount.
Here we prove a three-dimensional curvature estimate and a vectorial weighted estimate, then derive higher distributional regularity.

\begin{theorem}[Three-dimensional scalar estimate]\label{A:thm:3d}
For every $p>2$ there exist $\delta=\delta(p)\in(0,1/2)$ and $\varepsilon=\varepsilon(p)>0$ with the following property.
If $u$ is scalar $p$-harmonic in $\Omega\subset\R^3$ and $s_0=1-\delta$, then
\begin{equation*}
N_{s_0}\in W^{1,2+\varepsilon}_{\rm loc}(\Omega;\R^3).
\end{equation*}
For concentric balls $B_r\subset B_R\Subset\Omega$,
\begin{equation}\label{A:eq:3d-est}
\int_{B_r\cap\cW}Q^{s_0-2}|D^2u|^2\,dx+
\int_{B_r}|DN_{s_0}|^2\,dx
\le C(p)\frac{|B_R|}{(R-r)^2}\bigl(\sup_{B_R}Q\bigr)^{s_0}.
\end{equation}
The same Sobolev membership holds at every power $s\ge s_0$, with constants allowed to depend on $s$.
\end{theorem}

Jin \cite[Proposition~4.1]{A:Jin} proves the power-one estimate in the written range $p\ge5$ by Gauss--Bonnet, Fenchel's inequality, and coarea.
We apply the same geometric ingredients to superlevels of the weight itself on a regular solution level.
Derivatives of $Q^{s-1}$ carry the small factor $1-s$, and a nonlocal third-derivative estimate allows their absorption.
Our proof includes $s=1$ for every $p>2$ without assuming Jin's estimate.
No novelty is claimed for his power-one result.
In dimension three the classical threshold is $m=(p-1)/2$; for $2<p<3$ it is already below one, and \cite{A:Kim} lowers $m$ further, including at $p=3$ and in a right neighborhood of $3$.
Our estimate is below the classical threshold for every $p\ge3$ and gives a strict improvement on the power-one conclusion of \cite{A:Jin} for $p\ge5$.
Where the earlier estimate of \cite{A:Kim} admits a smaller exponent, we make no claim of further improvement over that exponent.
The gain $\delta(p)$ here is qualitative, determined by the uniform transfer and absorption constants; no explicit lower bound or asymptotic behavior as $p\to\infty$ is asserted.

For the vector problem, the relevant pointwise threshold need not equal $m$.
Put
\begin{equation}\label{A:eq:mu}
D_p(t)=\frac{b^2t}{n}
+\frac{2(1+bt/n)^2}{1+(1-2/n)t},\qquad
R_p(t)=\frac{2+bp\,t-D_p(t)}{1+bt},\qquad
\mu(n,p)=\max_{0\le t\le1}R_p(t).
\end{equation}

\begin{theorem}[Vectorial weighted estimate]\label{A:thm:vector}
Let $n,N\ge2$ and $p>2$.
There are $\sigma=\sigma(n,N,p)\in(0,\mu(n,p)/2)$ and $\varepsilon=\varepsilon(n,N,p)>0$ such that, with $s_v=\mu(n,p)-\sigma$, every solution of \eqref{A:eq:system} satisfies
\begin{equation}\label{A:eq:vector-est}
N_{s_v}\in W^{1,2+\varepsilon}_{\rm loc},\qquad
\int_{B_r\cap\cW}Q^{s_v-2}|D^2U|^2\,dx+
\int_{B_r}|DN_{s_v}|^2\,dx
\le C\frac{|B_R|}{(R-r)^2}\bigl(\sup_{B_R}Q\bigr)^{s_v}.
\end{equation}
The conclusion extends to every larger power.
Moreover, $0<\mu(n,p)<p-1$.
For $n\ge3$ one has $\mu(n,p)=m$ precisely when
\begin{equation}\label{A:eq:scalar-threshold-range}
p-2\le n(n-2)+(n-1)\sqrt{n(n-2)}.
\end{equation}
In dimension two,
\begin{equation}\label{A:eq:planar-mu}
\mu(2,p)=\frac{(\sqrt{p-1}-1)^2}{2}.
\end{equation}
\end{theorem}

The ordinary sharp vectorial Kato inequality is due to Gastel, Mazowiecka and Mi\'skiewicz \cite{A:GMM}.
The production used here also retains an anisotropic Gram-matrix term.
We exclude its equality states on balls with prescribed gradient-magnitude contrast.
When $\mu>m$, no assertion that $s_v<m$ is made.
The target is Euclidean and unconstrained.

\begin{corollary}[Third derivatives and physical stress]\label{A:cor:main}
Every scalar $p$-harmonic function on a domain in $\R^3$ belongs to $W^{3,1+\eta}_{\rm loc}$ for some $\eta=\eta(p)>0$.
For every $n\ge2$, $N\ge1$, and finite $p>2$, the physical stress of a solution of \eqref{A:eq:system} satisfies
\begin{equation}\label{A:eq:stress}
|DU|^{p-2}DU\in W^{2,1+\eta}_{\rm loc}
\end{equation}
for some $\eta=\eta(n,N,p)>0$.
These are distributional derivatives across the full critical set.
\end{corollary}

The first conclusion already follows from the power-one case of our proof and does not require the strict gain below one.
Baratta, Sciunzi and Vuono \cite{A:BSV} prove third-order and stress estimates near $p=2$ with regular sources.
Iandoli, Spadaro and Vuono \cite[Theorems~1.1 and 1.3]{A:ISV} study nonlinear fields of arbitrary derivative order near $p=2$, under suitable source assumptions.
Our assertions concern all finite $p>2$, with zero source and, for the unweighted third derivative, scalar dimension three.
The new scope concerns the indicated unrestricted finite exponents in the homogeneous setting, rather than higher differentiability in general.
Nguyen and Truong \cite{A:NT} obtain classical differentiability of sufficiently high-degree gradient compositions from a gradient H\"older exponent, including Euclidean systems.
Our Sobolev transfer uses an integral weighted-Hessian input and reaches lower powers, in particular the physical stress.

We prove the scale transfer, vector estimate, scalar curvature estimate, and higher-integrability step in Sections~\ref{A:sec:transfer}--\ref{A:sec:gehring}.
Section~\ref{A:sec:cold} identifies derivatives across the critical set.
The argument does not address optimal gradient H\"older regularity for nonzero sources.

\subsection{Local estimates and a transfer to higher derivatives}\label{A:sec:transfer}
We first record the uniform local inputs used in the proof.
On a ball $B_l$ with $\sup_{B_l}Q\le A$, the homogeneous system satisfies
\begin{equation}\label{A:eq:modulus}
|DU(x)-DU(y)|\le C A(|x-y|/l)^\alpha,\qquad x,y\in B_{l/2},
\end{equation}
where $C$ and $\alpha>0$ depend only on $n,N,p$.
One may obtain \eqref{A:eq:modulus} from the excess decay theorem in \cite[Theorem~6.4]{A:DSV} and the inverse of the natural radial field.
On a positive-gradient patch, the coefficients of the differentiated system are uniformly elliptic after normalizing the gradient amplitude.
Their H\"older continuity follows from \eqref{A:eq:modulus}.
Interior Schauder estimates and differentiation then give every fixed classical derivative order on a smaller patch.
In particular, if $Q(x)=A>0$ and $\sup_{B_l(x)}Q\le2A$, then, for fixed sufficiently small $\kappa>0$,
\begin{equation}\label{A:eq:warm-est}
0.9A<Q<1.1A\ \hbox{ on }B_{20\kappa l}(x),\qquad
\sup_{B_{5\kappa l}(x)}|D^kU|\le C_k A l^{1-k}.
\end{equation}
The coefficients and their derivatives on the normalized positive annulus are bounded at each fixed order.
These facts are also valid for the scalar regularized equation
\begin{equation}\label{A:eq:reg}
\Div((\epsilon^2+|Dv|^2)^{b/2}Dv)=0,\qquad \epsilon>0,
\end{equation}
uniformly in $\epsilon$.
Indeed, after normalizing gradients by $A$, its coefficient matrix is
$I+bz\otimes z/(\lambda^2+|z|^2)$, $\lambda=\epsilon/A$.
On $0.9<|z|<1.1$ it is uniformly elliptic and has uniformly bounded derivatives for all $\lambda\ge0$.
For the gradient modulus, use the normalized natural field
\begin{equation*}
V_\lambda(z)=\left(\frac{\lambda^2+|z|^2}{\lambda^2+1}\right)^{b/4}z.
\end{equation*}
For the normalized radial integrand $\varphi_\lambda$ with $\varphi_\lambda'(t)=t((\lambda^2+t^2)/(\lambda^2+1))^{b/2}$, one has
$t\varphi_\lambda''(t)/\varphi_\lambda'(t)=1+b t^2/(\lambda^2+t^2)\in[1,p-1]$ for $t>0$.
Thus the structural constants in \cite[Theorem~6.4]{A:DSV} are uniform in $\lambda$.
On $|z|\le1$ the field is bounded and
$|V_\lambda(z)-V_\lambda(w)|\ge c_p|z-w|^{p/2}$.
For different radii this follows by integrating the radial derivative, whose lower bound is the radius to power $b/2$.
For comparable radii the radial and angular squared-distance decomposition gives the same estimate.
The excess estimate and Campanato embedding therefore give \eqref{A:eq:modulus} uniformly.
The same estimates give the local gradient bound in terms of the local $p$-energy.
For fixed $\epsilon>0$, solutions of \eqref{A:eq:reg} are real analytic in the interior by analytic elliptic regularity \cite{A:Morrey}.

\begin{lemma}[Record-radius covering]\label{A:lem:record-cover}
Let the gradient magnitude $Q$ satisfy the local modulus \eqref{A:eq:modulus}, with $M=\sup_{B_R}Q>0$ and $s$ in a compact positive interval.
For concentric $B_r\subset B_t\subset B_R$ write $D=(t-r)/4$ and $A_x(l)=\max_{\overline B_l(x)}Q$.
For each selected positive-gradient point $x\in B_r$, let $l_x$ be the first radius at which $A_x(l_x)=2Q(x)$, capped at $D$ if it does not exist.
When doubling occurs take a record $\rho_x\in[l_x,D]$ maximizing $A_x(\rho)^s/\rho^2$, put $A_x=A_x(\rho_x)$, and set $C_x=B_{2\rho_x}(x)\cap\{Q>3A_x/4\}$.
Fix $q\ge1$ and nonnegative densities $\mathcal F,\mathcal E$ with $\mathcal F$ supported, up to a null set in $B_r$, on the selected points.
Assume, for some $0\le\omega_x\le1$, the local bound
\begin{equation*}
 \int_{B_{5\kappa l_x}(x)}\mathcal F
 \le C\omega_x Q(x)^{sq}l_x^{n-2q}
\end{equation*}
and, whenever doubling occurs with $\rho_x<D/L$, the charge bound
\begin{equation*}
 \int_{C_x}\mathcal E\ge c\omega_x A_x^{sq}\rho_x^{n-2q}.
\end{equation*}
Here $\kappa$ is a fixed sufficiently small modulus-dependent constant, and $L$ is sufficiently large as in the proof.
Then
\begin{equation}\label{A:record-cover}
 \int_{B_r}\mathcal F
 \le C\int_{B_t}\mathcal E+C|B_R|M^{sq}(t-r)^{-2q}.
\end{equation}
\end{lemma}
\begin{proof}
Select disjoint $\kappa l_x$-balls whose fivefold enlargements cover the selected set.
Without doubling, $l_x=D$ and each cost is bounded by $CM^{sq}l_x^n/D^{2q}$.
If doubling occurs with $\rho_x\ge D/L$, the record comparison gives $(Q(x)^s/l_x^2)^q\le(A_x^s/\rho_x^2)^q\le L^{2q}M^{sq}/D^{2q}$.
These two classes sum by disjoint volume packing.
Otherwise $A_x\ge2Q(x)$, $Q(x)^s/l_x^2\le A_x^s/\rho_x^2$, and $A_x(j\rho_x)\le j^{2/s}A_x$ for $1\le j\le L$.
The cost is at most $C(l_x/\rho_x)^n\int_{C_x}\mathcal E$.

To bound overlap, define $l_z$ by the same doubling rule and cap for every $z\in C_x$.
The record bound on $B_{3\rho_x}(x)$ and $Q(z)>3A_x/4$ give $l_z\ge c'\rho_x$ by the modulus.
If $l_z>C'\rho_x$, then $Q\le 2Q(z)\le CA_x$ on $B_{C'\rho_x}(z)$; the modulus at this scale makes the contrast between $x$ and a maximum point of $B_{\rho_x}(x)$ less than $A_x/2$ for sufficiently large $C'$, a contradiction.
Fix $\kappa$ first, determine $c',C'$ using only the radius-three record and the modulus, then choose $L>C'+4$.
All the required balls lie in $B_t$ because of the buffer and the cap.
For fixed $z$ the disjoint balls associated with $z\in C_x$ lie in a ball of radius $Cl_z$, and $\rho_x\asymp l_z$.
Thus $\sum_{x:z\in C_x}(l_x/\rho_x)^n\le C$.
Integrating against $\mathcal E$ proves \eqref{A:record-cover}, also for $n-2q<0$.
\end{proof}

\begin{lemma}[Classical higher-derivative transfer]\label{A:lem:warm-transfer}
Suppose $s>0$, $q\ge1$, and $N_s\in W^{1,2q}_{\rm loc}$ for a solution of \eqref{A:eq:system}.
For every integer $k\ge3$, put $a=2q/(k-1)$.
Then, for concentric $B_r\subset B_t\subset B_R\Subset\Omega$,
\begin{equation}\label{A:eq:warm-transfer}
\int_{B_r\cap\cW}Q^{sq-a}|D^kU|^a\,dx
\le C\int_{B_t}|DN_s|^{2q}\,dx+
C|B_R|\frac{(\sup_{B_R}Q)^{sq}}{(t-r)^{2q}}.
\end{equation}
The same statement holds for a smooth scalar solution of \eqref{A:eq:reg}, with constants uniform in $\epsilon$.
In that statement it suffices to assume $Q^{q(s-2)}|D^2v|^{2q}\mathbf1_{\{Q>0\}}\in L^1_{\rm loc}$.
Constants are uniform when $s$ ranges over a compact subinterval of $(0,\infty)$.
Only classical derivatives on $\cW$ are asserted here; $a$ is allowed to be less than one.
\end{lemma}
\begin{proof}
Use Lemma~\ref{A:lem:record-cover} with cost $\mathcal F=Q^{sq-a}|D^kU|^a\mathbf1_{\cW}$, charge $\mathcal E=|DN_s|^{2q}$, and $\omega_x=1$.
The modulus gives $0.9Q(x)<Q<1.1Q(x)$ on $B_{20\kappa l_x}(x)$; by \eqref{A:eq:warm-est}, the local higher derivative satisfies $|D^kU|\le C Q(x) l_x^{1-k}$ on $B_{5\kappa l_x}(x)$.
Since $(k-1)a=2q$, this verifies the local cost bound.
For a record with $\rho_x<D/L$ the following charge estimate verifies the remaining hypothesis.
Normalization by $\rho_x,A_x$ on $B_3$ gives bounded gradient there and a fixed magnitude contrast between the center and a maximum point of the unit ball.
By the gradient modulus, the scalar function $(Q-3/4)_+$ in these normalized variables is zero on a fixed-volume ball and at least $1/8$ on another fixed-volume ball, both inside $B_2$.
This function is Sobolev on $B_2$: it is supported in the warm set and is a locally Lipschitz composition there, equivalently it is a Lipschitz composition of $N_s$ on the range where it is positive.
The ordinary $L^{2q}$ Poincar\'e inequality yields a fixed lower bound on its gradient energy.
Since $|DQ|\le|D^2U|$ on its support, and the positive magnitudes there are comparable to one, rescaling gives
\begin{equation}\label{A:eq:record-charge}
\int_{C_x}Q^{q(s-2)}|D^2U|^{2q}\ge c A_x^{sq}\rho_x^{n-2q}.
\end{equation}
Here the weak derivative of $N_s$ on the warm set is its classical derivative, and the radial map has derivative comparable in norm to $Q^{s/2-1}$ times each gradient derivative.
Thus the integrand in \eqref{A:eq:record-charge} is comparable to $|DN_s|^{2q}$ on this set.
Lemma~\ref{A:lem:record-cover} now gives \eqref{A:eq:warm-transfer}.

For the regularized scalar equation, the same modulus and derivative estimates hold uniformly, so the argument is unchanged.
Finite weighted Hessian energy implies that the cold-truncated fields $\chi(Q/\tau)N_s$ are bounded in $W^{1,2}$ when $q=1$.
Their cutoff terms are dominated by $CQ^{s/2-1}|D^2v|$ on the transition shells.
Weak compactness as $\tau\downarrow0$ supplies the required Sobolev field.
The identical observation with power $2q$ applies whenever the corresponding weighted energy is finite.
\end{proof}

\begin{lemma}[Straight normal trajectories]\label{A:lem:normal-line}
Let $W$ be a component of the positive-gradient set in $B_L$, $L>1$, on which $U=c+a v$, with constant unit $a$ and scalar $p$-harmonic $v$.
Suppose $DQ$ is parallel to $Dv$ throughout $W$, where $Q=|DU|=|Dv|$ is continuous on $B_L$.
Then
\begin{equation*}
 |D\log Q|\le\frac{n-1}{P(L-1)}
 \qquad\hbox{on }W\cap\overline B_1 .
\end{equation*}
\end{lemma}
\begin{proof}
Put $e=Dv/Q$.
From $DQ=D^2v\,e$ and the symmetry of $D^2v$, the parallelism gives $D_e e=0$; in fact $De=(I-e\otimes e)D^2v/Q$ is symmetric.
Differentiating $D_e e=0$ gives $D_e(De)=-(De)^2$.
On each straight normal trajectory the tangential eigenvalues thus evolve as $\kappa_i/(1+\tau\kappa_i)$.
The equation gives $P\partial_e\log Q=-\operatorname{div}e$, and therefore
\begin{equation*}
 Q(x+\tau e)=Q(x)\prod_{i=1}^{n-1}(1+\tau\kappa_i)^{-1/P}.
\end{equation*}
A zero denominator before the sphere $\partial B_L$ would contradict local boundedness of $Q$; otherwise the expression has a finite positive limit at every finite interior endpoint, excluding departure from the warm component into its cold boundary.
The trajectory extends in both directions to $\partial B_L$; for $x\in\overline B_1$ this gives $|\kappa_i|\le1/(L-1)$.
Use $D\log Q$ parallel to $e$ to conclude.
\end{proof}

\subsection{The vectorial weighted estimate}\label{A:sec:vector}
We prove the second-order estimate in Theorem~\ref{A:thm:vector}.
Higher integrability is supplied in Section~\ref{A:sec:gehring}.
All the arguments in this section concern \eqref{A:eq:system}, with $n,N\ge2$.
We abbreviate $\mu=\mu(n,p)$ and use \eqref{A:eq:mu}.
Analyticity will only be used on a connected component of $\cW$.
It follows there from the positive-gradient Schauder estimates and analytic elliptic regularity \cite[Section~6.8]{A:Morrey}.
No continuation across a point where $DU=0$ is used.

\begin{proof}[Proof of the weighted part of Theorem~\ref{A:thm:vector}]
\medskip\noindent\textbf{Step 1. Pointwise optimization.}
On $\cW$ put $Z=DU/Q$, $G=Z^TZ$, $d=DQ$, and $H^a=D^2U^a$, $1\le a\le N$.
Write $z_a$ for row $a$ of $Z$ viewed as a column.
Then $\tr G=1$, $\sum_a H^az_a=d$, and $\tr H^a=-b(z_a\cdot d)$ by the original system.
The differentiated equations tested with the first derivatives of $U$, and the product rule, give
\begin{equation}\label{A:vec:id}
 \Div\bigl(Q^{s-1}(I+bG)d\bigr)=Q^{s-2}T_s,\qquad
 T_s=|H|^2+(s-2)|d|^2+b(s-p)d^TGd .
\end{equation}
Indeed contraction of the flux derivative with $D(\partial_i U)$ in its own derivative test gives $Q^{p-2}(|H|^2+b|d|^2)$ after summing in $i$.
The boundary vector is $Q^{p-1}(I+bG)d$.
Multiplication by $Q^{s-p}$ yields \eqref{A:vec:id}.

For fixed $Z,d$, minimize $|H|^2$ under the displayed linear constraints.
Put $K^a=H^a+(b/n)(z_a\cdot d)I$ and let $LK=\sum_a K^az_a$ on tuples of symmetric trace-free matrices.
Then $LK=(I+bG/n)d$ and
\begin{equation*}
 (L^*v)^a=(z_a\otimes v+v\otimes z_a)/2-(z_a\cdot v)I/n,\qquad
 LL^*=\tfrac12 I+(\tfrac12-1/n)G.
\end{equation*}
The latter matrix is positive definite.
The least norm of $K$ is achieved uniquely at $L^*(LL^*)^{-1}(I+bG/n)d$.
The scalar trace part contributes $(b^2/n)d^TGd$.
Thus the minimum of $|H|^2$ is $\langle D_p(G)d,d\rangle$, in spectral functional calculus.
It follows that $T_\mu\ge0$, and that equality with $d\ne0$ requires $d$ to belong solely to maximizing eigenspaces of $R_p$ and $H$ to be the unique minimizer.
Conversely each single $t\in[0,1]$ can occur as an eigenvalue of a trace-one Gram matrix of rank at most two.
Choosing $d$ in that eigenspace realizes its optimum as a linear constrained jet, not necessarily as a global solution.

For clarity set $A=2(n-2)(b+1)+(n-1)b^2$ and $B=2b(n-2)+(n-3)b^2$.
Then
\begin{equation*}
 R_p(t)=\frac{At+Bt^2}{(n+(n-2)t)(1+bt)} .
\end{equation*}
For $n\ge3$, $A>0,B>0$; the derivative numerator is $nA+2nBt+[B(nb+n-2)-Ab(n-2)]t^2$.
It is either positive throughout the positive axis, or has exactly one positive root with sign change from positive to negative.
For $n=2$ the derivative numerator with $A=b^2,B=-b^2$ decreases strictly on $[0,1]$ and changes sign there.
Hence the maximizer $t_*$ is unique; $\mu>0$.
In fact $\mu<P$.
To check this, the formula for $D_p$ gives $D_p(t)\ge n/(n-1)>1$ on $[0,1]$, and
\begin{equation}\label{A:eq:mu-less-P}
P-R_p(t)=\frac{D_p(t)-1+b(1-t)}{1+bt}>0.
\end{equation}
Taking the maximum over the compact interval proves the strict inequality.
A direct subtraction gives
\begin{equation*}
 D_p(t)+(m-2)+b(m-p)t
 =\frac{(1-t)\{n(n-2)(b+1)+b[n(n-2)-b]t\}}{(n-1)[n+(n-2)t]} .
\end{equation*}
Checking the endpoints of the bracket proves the claimed formula for $\mu=m$, since $R_p(1)=m$.
For $n=2$, the maximizing point is $t_*=(1+\sqrt{P})^{-1}$.
Substitution in $R_p(t)=b^2t(1-t)/(2(1+bt))$ gives \eqref{A:eq:planar-mu}.
In every interior-maximizing case one has $b\ne n-2$.

\medskip\noindent\textbf{Step 2. Rigidity of equality states.}
Suppose $T_\mu=0$ on a warm open patch.
At any point with $d\ne0$, write $t=t_*$, so $Gd=td$ on a neighborhood with $d\ne0$.
The unique minimizing tensor there is
\begin{equation*}
 H^a=k(z_a\otimes d+d\otimes z_a)-l(z_a\cdot d)I,\qquad
 k=\frac{n+bt}{n+(n-2)t},\quad l=\frac{2k+b}{n}.
\end{equation*}
Since $\partial_j Z_{ai}=(H^a_{ij}-Z_{ai}d_j)/Q$, this implies
\begin{equation*}
 Q\partial_jG_{ih}
 =2(k-1)G_{ih}d_j+k(G_{ij}d_h+G_{hj}d_i)
 -l\{\delta_{ij}(Gd)_h+\delta_{hj}(Gd)_i\}.
\end{equation*}
Differentiate $e^TGe=t$ for $e=d/|d|$.
The derivatives of $e$ drop out because $Ge=te$.
Contracting the last display with $e_i e_h$ gives $0=2t(2k-1-l)d_j$.
When $0<t<1$ this is impossible, since
\begin{equation*}
 2k-1-l=\frac{(n-2-b)(1-t)}{n+(n-2)t}\ne0 .
\end{equation*}
Thus in this branch $d=0$ on the patch, and equality forces $H=0$.

If $t_*=1$ and $d\ne0$ at one point, $G$ has eigenvalue one in a neighborhood, so $DU$ has rank one there.
By the constant rank theorem the local image is a smooth curve and $U=\gamma(v)$ locally, with $\gamma$ parametrized by arclength.
Normal projection of $\Div(|Dv|^{p-2}\gamma'(v)\otimes Dv)=0$ gives $|Dv|^p\gamma''(v)=0$; hence the image is locally an affine target line.
Every scalar component of the projection onto the orthogonal complement of this affine line is real analytic on the connected warm component and vanishes on the initial open patch.
The analytic identity theorem gives its vanishing on the entire component, without a continuation assumption at a critical point.
There $U=c+a v$ with constant unit $a$, where $v$ is scalar $p$-harmonic and $Q=|Dv|$.
If $d$ vanishes on the entire original patch, $H=0$ there instead and $U$ is affine on the warm component.
These arguments require no unique continuation through a critical point.

\medskip\noindent\textbf{Step 3. Contrast-ball lower bound.}
Fix $I=[\mu/2,\mu]$ and take $L>4$ so large that $\exp(2(n-1)/(P(L-1)))<2$; $L$ may be increased below.
For solutions on $B_L$ satisfying $Q(0)\le1/2$, $\max_{\overline B_1}Q=1$ and $\sup Q\le L^{2/\min I}$, there exists $c=c(n,N,p,L)>0$ such that, uniformly for $s\in I$,
\begin{equation}\label{A:vec:charge}
 \int_{B_2\cap\{Q>3/4\}}Q^{s-2}T_\mu\ge c .
\end{equation}
Otherwise homogeneous interior $C^{1,\alpha}$ compactness after subtracting constants gives a $C^1_{\rm loc}$ limit with the same contrast.
On any positive-gradient buffered subball the differentiated equations give a uniform local $L^2$ Hessian bound.
In fact interior Schauder estimates for the differentiated system on a smaller ball give convergence of Hessians there, after a subsequence: the coefficients are uniformly elliptic and $C^\alpha$ by the already uniform gradient bounds on this patch.
Thus $T_\mu=0$ on an open neighborhood of a maximum point in $\overline B_1$.
By real analyticity it vanishes on the whole connected component $W$ of $\cW\cap B_L$ containing that point.
An affine solution on $W$ has nonzero constant gradient, so $W$ cannot end at any point of $B_L$ and the contrast is impossible.
Otherwise the preceding rigidity gives $t_*=1$, $U=c+a v$ on $W$, and at every point $DQ$ is parallel to $Dv$ by the equality characterization (also true when $d=0$).
Apply Lemma~\ref{A:lem:normal-line} to get $|D\log Q|\le(n-1)/(P(L-1))$ on $W\cap\overline B_1$.
Along the segment from the maximum point to the center this prevents an exit from $W$ and gives ratio less than two, contrary to the contrast.
This proves \eqref{A:vec:charge}.

\medskip\noindent\textbf{Step 4. Covering and absorption.}
Fix $B_r\subset B_t\subset B_R$ concentric, $D=(t-r)/4$, and $\chi_\varepsilon=\chi(Q/\varepsilon)$ with $\chi$ nondecreasing and smooth, vanishing on $[0,1]$ and equal to one on $[2,\infty)$.
Write $X_v=\int_{B_v}\chi_\varepsilon Q^{s-2}|H|^2$, $Y_v=\int_{B_v}\chi_\varepsilon Q^{s-2}T_\mu$.
For $x\in B_r$ with $Q(x)>\varepsilon$ use the first doubling scale $l_x$ and record of Lemma~\ref{A:lem:record-cover}.
Interior gradient continuity gives $0.9Q(x)\le Q\le1.1Q(x)$ on $B_{20\kappa l_x}(x)$.
Testing the differentiated system by cutoff times $\partial_i U$ there bounds the local Hessian cost by $C\chi(1.1Q(x)/\varepsilon)Q(x)^s l_x^{n-2}$.
For the charge hypothesis, rescale by length $\rho_x$ and gradient $A_x$ in \eqref{A:vec:charge}.
The uncut charge on $C_x$ is at least $cA_x^s\rho_x^{n-2}$, and the cutoff on $C_x$ dominates $\chi(1.1Q(x)/\varepsilon)$.
Thus apply Lemma~\ref{A:lem:record-cover} with $q=1$, $\omega_x=\chi(1.1Q(x)/\varepsilon)$, $\mathcal F=\chi_\varepsilon Q^{s-2}|H|^2$ and $\mathcal E=\chi_\varepsilon Q^{s-2}T_\mu$.
It yields
\begin{equation*}
 X_r\le C_0Y_t+C_0 |B_R| M^s/(t-r)^2,\qquad M=\sup_{B_R}Q .
\end{equation*}

Take $s=\mu-\sigma$.
Testing \eqref{A:vec:id} by a squared cutoff times $\chi_\varepsilon$ gives
\begin{equation*}
 Y_t\le(P\sigma+\delta)X_v+C_\delta |B_R|M^s/(v-t)^2,\qquad t<v<R .
\end{equation*}
Indeed $T_\mu-T_s=\sigma(|d|^2+b d^TGd)\le P\sigma |H|^2$, the derivative of $\chi_\varepsilon$ has favorable sign, and the cutoff cross term is bounded by Young's inequality with parameter $\delta>0$.
Choose $\delta$ and then $\sigma>0$ with $C_0(P\sigma+\delta)<1/8$, $\sigma<\mu/2$.
Taking $t=(r+v)/2$ yields $X_r\le X_v/8+C|B_R|M^s/(v-r)^2$.
Iteration over radii increasing to an interior outer radius with dyadic gaps converges since $4/8<1$; the final tail vanishes for each fixed $\varepsilon$ by positive-gradient regularity on the compact ball.
Monotone convergence proves the integral bound.
Finally the cold-truncated fields $\chi_\varepsilon Q^{s/2-1}DU$ have derivatives bounded in norm by $C Q^{s/2-1}|H|$ on $\{Q>\varepsilon\}$ and vanish below it, giving the asserted Sobolev membership by weak compactness.
Larger powers follow by local boundedness of $DU$ and a Lipschitz radial postcomposition on bounded sets.

\end{proof}

\subsection{A power below one in dimension three}\label{A:sec:3d}
We now prove the second-order part of Theorem~\ref{A:thm:3d}.
Let $v$ solve \eqref{A:eq:reg} on a neighborhood of the closed balls under consideration, and write $Q=|Dv|$, $H=D^2v$.
Throughout the scalar curvature argument $s\in I_{\rm sc}=[1/2,1]$.
Constants are uniform in $s\in I_{\rm sc}$ and $\epsilon>0$.
The uniform local estimates are those of Section~\ref{A:sec:transfer}.

\subsubsection{Finite energy for a fixed approximant}
For concentric $B_a\subset B_t\subset B_R$ put
\begin{equation}\label{A:gb:energies}
X_t=\int_{B_t\cap\{Q>0\}}Q^{s-2}|H|^2\,dx,\qquad
J_a=\int_{B_a\cap\{Q>0\}}Q^{s-1}|D^3v|\,dx,\qquad
M=\sup_{B_R}Q.
\end{equation}
\begin{lemma}[Finite energy and third-derivative transfer]\label{A:lem:fixed-finite}
For each fixed $\epsilon>0$, the weighted energy $X_t$ is finite on compactly contained balls, before any uniform estimate.
Moreover
\begin{equation}\label{A:gb:third}
J_a\le C_pX_t+C_p|B_R|M^s/(t-a)^2.
\end{equation}
\end{lemma}
\begin{proof}
Fixed-$\epsilon$ solutions are real analytic by the usual scalar interior analyticity theorem for analytic nondegenerate quasilinear equations (\cite{A:Morrey}).
The elliptic trace condition implies
\begin{equation*}
|H|^2\le C_p\sum_{i<j,\;k<l}|\det H_{\{i,j\},\{k,l\}}|,
\end{equation*}
To see this, diagonalize $H$ orthogonally; the diagonal entries of the transformed ellipticity matrix are between $1$ and $P$.
The weighted trace is zero, so an eigenvalue of maximal absolute value has an opposite-sign eigenvalue whose magnitude is at least $|H|/(C_nP)$.
The squared Hilbert--Schmidt norm of $\bigwedge^2 H$ is both $\sum_{i<j}\mu_i^2\mu_j^2$ for the eigenvalues $\mu_i$ and $\sum_{i<j,k<l}|\det H_{\{i,j\},\{k,l\}}|^2$ in any orthonormal coordinates.
Taking square roots gives the displayed estimate.
For each minor freeze the other coordinate and use the planar area formula on a box with an analytic neighborhood for $(x_i,x_j)\mapsto(v_k,v_l)$.
Restrict the analytic map to a closed box contained in its analytic neighborhood.
The set of tuples consisting of a frozen coordinate, a target value and a preimage with nonzero minor is definable in the restricted analytic structure.
Its fibers are discrete and hence finite; uniform finiteness for definable families follows from cell decomposition \cite[Chapter~3]{A:vdD}.
Thus their cardinalities are bounded for this fixed approximant, uniformly over the frozen coordinate and target values.
Because $0<s<2$, the factor $Q^{s-2}\le |(v_k,v_l)|^{s-2}$ off the target zero, and the latter power is locally integrable in the planar target for all $s>0$.
The origin is irrelevant by the area formula.
Summing over finitely many boxes and minors proves the needed finiteness, without a uniform multiplicity assertion.

The multiplicity bound may depend on the fixed approximant.
It is used only to start the finite-energy iteration, not in a uniform estimate.

The preceding finiteness and cold cutoffs imply $N_s(Dv)\in W^{1,2}_{\rm loc}$.
Lemma~\ref{A:lem:warm-transfer}, with $q=1$ and $k=3$, gives \eqref{A:gb:third}.

This is a nonlocal estimate.
It is not obtained by a pointwise bound of a third derivative by the Hessian.
Its proof is independent of the curvature argument below.
\end{proof}

\subsubsection{A weighted Gauss--Bonnet estimate without corners}
For almost every $c\in\R$, the level $\Sigma=\{v=c\}$ is regular on the compact ball containing the test support, by Sard's theorem for the smooth approximant.
Its unit normal is $e=Dv/Q$ and second fundamental form, up to sign, is $S=H|_{e^\perp}/Q$.
Let $K=\det S$ be its Gaussian curvature.
\begin{lemma}[Weighted level-surface curvature inequality]\label{A:lem:weighted-curvature}
For any smooth nonnegative compactly supported function $w$ on this regular level portion, we have
\begin{equation}\label{A:gb:GBw}
\int_\Sigma wK\,dA\le
2\int_\Sigma\bigl(|\nabla_\Sigma^2 w|+|S||\nabla_\Sigma w|\bigr)\,dA .
\end{equation}
\end{lemma}
\begin{proof}
Indeed, for almost every $j>0$, the superlevel $\{w\ge j\}$ is a compact smooth surface with smooth boundary, with finitely many components.
A closed component would be a closed embedded component of the regular $v$-level, bounding a bounded region with constant boundary data; the maximum and minimum principles for \eqref{A:eq:reg} contradict regularity there.
Every component is orientable, with genus $g\ge0$ and $k\ge1$ boundary circles; hence its Euler characteristic is $2-2g-k\le1\le k$.
Gauss--Bonnet and Fenchel's inequality for those circles give $\int_{\{w\ge j\}}K\le2\int_{\{w=j\}}|\kappa|\,ds$, where $\kappa$ is the ambient curvature vector.
This is the topology argument of Jin \cite{A:Jin} at each weight superlevel, not an application to a possibly cornered intersection of two level domains.
Layer cake of $w$ and coarea in $j$ give $\int_\Sigma wK\le2\int_\Sigma|\kappa||\nabla_\Sigma w|$.
At a regular level of $w$, differentiating along a unit curve tangent $T$ yields $|\kappa_g||\nabla_\Sigma w|=|\nabla^2_\Sigma w(T,T)|$, and the normal component of $\kappa$ has size $|S(T,T)|$.
This proves \eqref{A:gb:GBw}.
Since the underlying regular $v$-level is smooth and $w$ has compact support, these integrals are finite for each such level; using the identities for all regular values removes any exceptional level issue.
\end{proof}

Now take $B_r\subset B_t\subset B_R$ and a smooth cutoff $\eta\ge0$, at most one, equal to one on $B_r$, supported in $B_t$, with $|D^k\eta|\le C(t-r)^{-k}$ for $k=1,2$.
Set $w=\eta^2 Q^{s-1}$ on each regular level.
The covariant Hessian of the restriction to a level is bounded by the ambient Hessian plus $|S|$ times the ambient gradient.
In particular
\begin{equation*}
|\nabla_\Sigma Q|\le |H|,\qquad
|\nabla_\Sigma^2 Q|\le C(|D^3v|+|H|^2/Q),
\end{equation*}
by twice differentiating $Q$ where it is positive and using $|S|\le|H|/Q$.
Differentiate $w$, note $|s-1|=1-s$ and $|s-2|\le2$, and apply \eqref{A:gb:GBw} and volume coarea in $c$.
One obtains
\begin{align}\label{A:gb:Kweighted}
\int\eta^2 Q^s K
\le{}& C(1-s)\int \eta^2\left(Q^{s-1}|D^3v|+Q^{s-2}|H|^2\right)\notag\\
&+C\int Q^s (|D\eta|^2+\eta|D^2\eta|)
+C\int\eta|D\eta| Q^{s-1}|H|.
\end{align}
Indeed products with the derivative of $Q^{s-1}$ contain the factor $1-s$, and all curvature terms from restricting derivatives to the surface use $|S|\le|H|/Q$.
The signed coarea and layer-cake interchanges are justified by fixed-approximant finiteness of $X_t$ and \eqref{A:gb:third}; in particular $Q^s|K|\le Q^{s-2}|H|^2/2$.
By Young, the last term is at most $\zeta X_\eta+C_\zeta|B_R|M^s/(t-r)^2$, where $X_\eta=\int\eta^2 Q^{s-2}|H|^2$.

\subsubsection{Production and closure}
On $Q>0$ put $\ell=\log Q$, $h=e\cdot D\ell$, $g=D\ell-he$, $\beta=bQ^2/(\epsilon^2+Q^2)$, $P_\epsilon=1+\beta$, $E=I+\beta e\otimes e$.
Differentiating \eqref{A:eq:reg} and applying the product rule gives
\begin{equation*}
\Div(Q^s E D\ell)=Q^s\bigl(|S|^2+s|g|^2+P_\epsilon(s-P_\epsilon)h^2\bigr).
\end{equation*}
For completeness the unmultiplied differentiated current is $(\epsilon^2+Q^2)^{b/2}Q^2 E D\ell$.
Its production is $(\epsilon^2+Q^2)^{b/2}\operatorname{tr}(HEH)$; multiply by $Q^{s-2}(\epsilon^2+Q^2)^{-b/2}$.
This also shows there is no missing derivative of the variable effective coefficient.
Since $\operatorname{tr}S=-P_\epsilon h$, one has $2K=P_\epsilon^2 h^2-|S|^2$.
Thus the production is equivalently $Q^s(s|g|^2+sP_\epsilon h^2-2K)$.
Integrate against $\eta^2\chi(Q/\tau)$ with $\chi$ nondecreasing, zero below one, one above two.
The derivative of $\chi$ has favorable sign.
As $\tau\downarrow0$, finiteness of $X_t$ and boundedness of $Q$ on the support justify the limit and the spatial cutoff cost, giving the upper bound $\zeta X_\eta+C_{p,\zeta}|B_R|M^s/(t-r)^2$ for the integrated production.
Take the limit $\tau\downarrow0$ at fixed approximant before using the curvature inequality: in particular $Q^s|K|\le Q^{s-2}|H|^2/2$ is integrable on the cutoff support.
Combining with \eqref{A:gb:Kweighted}, $s\ge1/2$, and $P_\epsilon\ge1$ gives
\begin{equation*}
A_\eta:=\int\eta^2 Q^s(h^2+|g|^2)
\le C_p(1-s)J_t+C_p(1-s)X_\eta+C_p\zeta X_\eta+
C_{p,\zeta}|B_R|M^s/(t-r)^2.
\end{equation*}
The original form of the production gives
\begin{equation*}
B_\eta:=\int\eta^2Q^s|S|^2\le P^2 A_\eta+\zeta X_\eta+
C_{p,\zeta}|B_R|M^s/(t-r)^2 .
\end{equation*}
Since $X_\eta=\int\eta^2Q^s(h^2+2|g|^2+|S|^2)\le2A_\eta+B_\eta$, choose $\zeta>0$ and then $1-s$ small enough depending only on $p$ to absorb the terms proportional to $X_\eta$.
We obtain
\begin{equation*}
X_r\le C_p(1-s)J_t+C_p |B_R|M^s/(t-r)^2 .
\end{equation*}
Take $t=(r+v_0)/2$ for $r<v_0<R$ and apply \eqref{A:gb:third} to $J_t$ with outer radius $v_0$.
Thus
\begin{equation*}
X_r\le C_p(1-s)X_{v_0}+C_p |B_R|M^s/(v_0-r)^2 .
\end{equation*}
Choose $\delta(p)\in(0,1/2)$ so small that the first coefficient at $s=1-\delta(p)$ is less than $1/8$.
Iterate with dyadically shrinking radius gaps; the remainder grows by $4$ per step and the terminal term tends to zero because the fixed-$\epsilon$ integral $X_R$ is finite on this compact ball.
This proves the uniform estimate of \eqref{A:eq:3d-est} for the approximant, with its own gradient supremum.
In this argument the sole use of analytic multiplicity was to start the finite-approximant iteration; no uniform multiplicity or critical-set result was assumed.

Finally solve \eqref{A:eq:reg} on a larger ball with boundary data from $u$ and let $\epsilon\downarrow0$.
The convex energy comparison gives uniform $W^{1,p}$ bounds.
Testing the difference of equations with the difference of solutions and using $p$-monotonicity and strong convergence of the constitutive law at $Du$ gives $Dv_\epsilon\to Du$ strongly in $L^p$.
The uniform energy and the excess estimate described above give a uniform gradient supremum on strictly smaller balls; \eqref{A:eq:modulus} then gives local uniform convergence of the gradients.
The fields $\chi(Q/\tau)N_s(Dv_\epsilon)$ have derivatives bounded in $L^2$ by a constant times the established square root of the weighted Hessian energy, including on the transition shell.
Letting $\tau\downarrow0$ identifies $N_s(Dv_\epsilon)$ globally in Sobolev space by weak compactness.
Strong local convergence of the gradients and weak lower semicontinuity for these fields yield the second term in \eqref{A:eq:3d-est}.
On the warm set of the limiting solution, the radial power map has invertible derivative with singular values comparable to $Q^{s/2-1}$, so the other term follows.
Positive larger powers are locally Lipschitz radial compositions on the bounded range of $N_s$.

\subsection{Anchored estimates and higher integrability}\label{A:sec:gehring}
We give the common higher-integrability argument, following the scalar argument in \cite[Section~4]{A:Kim}.
This also records explicitly the passage from the supremum estimates in the preceding sections to an anchored estimate.

\begin{proposition}\label{A:prop:anchoring}
Suppose a homogeneous solution of \eqref{A:eq:system} has $N_s\in W^{1,2}_{\rm loc}$ and, on every interior ball,
\begin{equation}\label{A:eq:base}
\int_{B_r}|DN_s|^2\,dx\le C_0r^{n-2}\bigl(\sup_{B_{2r}}Q\bigr)^s.
\end{equation}
Then there exist $C$ and $\varepsilon>0$, depending only on $n,N,p,s,C_0$, such that
\begin{equation}\label{A:eq:anchored}
\fint_{B_r}|DN_s|^2\,dx
\le \frac C{r^2}\fint_{B_{4r}}|N_s-(N_s)_{B_{4r}}|^2\,dx
\end{equation}
whenever $B_{4r}\Subset\Omega$, and $N_s\in W^{1,2+\varepsilon}_{\rm loc}$.
\end{proposition}
\begin{proof}
Fix $p,s$ for which \eqref{A:eq:base} holds.
Write $Q=|DU|$.
The interior first-derivative bound can be used with any positive local power:
\begin{equation}\label{A:eq:supmean}
 \sup_{B_{3r}}Q^s\le C\avint_{B_{4r}}Q^s .
\end{equation}
Indeed the vector excess decay estimate and Campanato embedding first give the claim for $s=p$ on any two nested balls, with polynomial loss in the inverse gap.
For $s\ge p$ apply Jensen's inequality.
For $s<p$ bound the $p$th moment by the supremum to power $p-s$ times the $s$th moment on an intermediate ball.
Young's inequality gives a prescribed small coefficient multiplying the outer supremum of $Q^s$, plus the $s$th moment with an increased finite gap exponent.
Iteration on nested balls with geometrically decreasing gaps proves \eqref{A:eq:supmean} (choose the coefficient smaller than the geometric growth factor's inverse).
In detail the $p$ estimate on $B_\rho\subset B_\tau$ is
$\sup_{B_\rho}Q^p\le C(\tau-\rho)^{-n}\int_{B_\tau}Q^p$.
After rescaling $r=1$, the new gap exponent remains $np/s$ if using the $p$-estimate before taking powers, or can be reduced to $n$ by taking the $s/p$ power first.
For this latter choice the resulting estimate is $\sup_{B_\rho}Q^s\le e\sup_{B_\tau}Q^s+C_e(\tau-\rho)^{-n}\int_{B_\tau}Q^s$ for arbitrary $e>0$.

Put $a=(N_s)_{B_{4r}}$ and $D=\avint_{B_{4r}}|N_s-a|^2$.
There exists a fixed $c>0$ such that in the case $D\ge c|a|^2$, the right-hand side of \eqref{A:eq:supmean} is at most $C D$ since $\avint Q^s=D+|a|^2$.
Thus \eqref{A:eq:base} bounds $\avint_{B_r}|DN_s|^2$ by $C D/r^2$.
If $D<c|a|^2$, normalize length by $r$ and gradient by $A=|a|^{2/s}$.
The normalized gradient is bounded on $B_3$ by \eqref{A:eq:supmean} and the normalized $N_s$ has a fixed modulus of continuity on $B_{5/2}$.
A point in $B_2$ with $|N_s-a|>|a|/2$ would then give a ball of definite relative measure with $|N_s-a|>|a|/4$, contradicting $D<c|a|^2$ when $c$ is sufficiently small.
Thus $Q\asymp A$ on $B_{2r}$.
Set $\Xi=|a|^{2/s-1}a$.
In the differentiated system for $\partial_i U$ test by $\eta^2(\partial_i U-\Xi_{\cdot i})$ with cutoff on $B_{2r}$.
Uniform ellipticity at scale $A^{p-2}$ and Young's inequality give
\begin{equation*}
 \int_{B_r}|D^2U|^2\le C r^{-2}\int_{B_{2r}}|DU-\Xi|^2 .
\end{equation*}
For comparable positive radii, the radial power map compares lengths by
$|N_s-a|\asymp A^{s/2-1}|DU-\Xi|$, including pairs in different angular directions.
Since $|DN_s|\le C A^{s/2-1}|D^2U|$ on this region the same anchored estimate $CD/r^2$ follows.
The degenerate case $D=a=0$ is immediate.
Choose $1<t<2$ such that $W^{1,t}$ embeds in $L^2$ on balls, e.g. any $t\in(\max(1,2n/(n+2)),2)$.
Sobolev--Poincar\'e and the anchored bound give
\begin{equation*}
 \avint_{B_r}|DN_s|^2\le C \Big(\avint_{B_{4r}}|DN_s|^t\Big)^{2/t}.
\end{equation*}
Gehring's lemma with fixed dilation, in its standard reverse-H\"older form \cite{A:Giaquinta}, yields $DN_s\in L^{2+\epsilon}_{\rm loc}$.
This proves the claimed higher integrability without selecting a direction in the target.

\end{proof}

The estimates in Theorems~\ref{A:thm:3d} and \ref{A:thm:vector}, already proved with exponent two, satisfy \eqref{A:eq:base}.
Proposition~\ref{A:prop:anchoring} proves their asserted higher integrability.
If $s_2\ge s_1>0$, then
\begin{equation*}
N_{s_2}=|N_{s_1}|^{s_2/s_1-1}N_{s_1}.
\end{equation*}
The radial map on the right is Lipschitz on bounded sets.
Since $N_{s_1}$ is locally bounded, the Sobolev chain rule proves the assertions at all larger powers with the same integrability exponent.

\begin{corollary}\label{A:cor:unweighted}
For each $n,N\ge2$ there is $\delta_{n,N}>0$ such that solutions of \eqref{A:eq:system} lie in $W^{2,2+\varepsilon}_{\rm loc}$ whenever
\begin{equation*}
2<p\le 3+\frac2{n-2}+\delta_{n,N}\quad(n\ge3),
\qquad
2<p\le 10+\delta_{2,N}\quad(n=2),
\end{equation*}
where $\varepsilon>0$ may depend on $n,N,p$.
In the scalar three-dimensional case, this conclusion holds for every finite $p>2$.
\end{corollary}
\begin{proof}
For any admitted $s<2$, the inverse radial map
$Y\mapsto |Y|^{2/s-1}Y$ is locally Lipschitz on bounded sets.
It sends $N_s$ to $DU$.
Proposition~\ref{A:prop:anchoring} and the chain rule therefore give the conclusion.

Set $p_c=3+2/(n-2)$ for $n\ge3$ and $p_c=10$ for $n=2$.
On a small compact interval $J\Subset(2,\infty)$ containing $p_c$, the gradient modulus, annular Schauder bounds, and record-covering constants in Section~\ref{A:sec:vector} are uniform.
This follows from the uniform structural constants of $t^p/p$ in \cite[Theorem~6.4]{A:DSV}.
Also $\mu(n,p)$ is continuous, as the maximum of $R_p(t)$ on the fixed compact interval $[0,1]$.
The lower contrast charge is uniform on $J$: otherwise take $p_j\to p_\infty$, pass to a local $C^1$ limit, and use Hessian convergence on positive-gradient patches.
The limit solves the $p_\infty$ system and has vanishing threshold production on a neighborhood of its maximum point.
The equality rigidity and normal-line argument of Section~\ref{A:sec:vector} contradict its retained contrast.
Thus one may choose a common $\sigma_J>0$ and an admitted power $s(p)=\mu(n,p)-\sigma_J$ for $p\in J$.
For $n\ge3$, formula \eqref{A:eq:scalar-threshold-range} holds on a neighborhood of $p_c$, and $\mu(n,p_c)=2$.
For $n=2$, \eqref{A:eq:planar-mu} gives $\mu(2,10)=2$.
In each case $\mu(n,p)\le2$ below $p_c$, and continuity yields $s(p)<2$ on a right neighborhood.
This proves the stated ranges.
Finally, in the scalar three-dimensional case Theorem~\ref{A:thm:3d} supplies an exponent below one, hence below two, for every $p>2$.
\end{proof}

\subsection{Distributional higher derivatives and the stress field}\label{A:sec:cold}
The estimates of Section~\ref{A:sec:transfer} concern the set $\cW$.
We now show that the derivatives needed for Corollary~\ref{A:cor:main} extend distributionally across its complement.
The argument uses shrinking level cutoffs and integrable error terms, not a capacity assumption on the critical set.

\begin{proposition}[A third derivative of the original solution]\label{A:prop:third}
If $0<s\le1$, $q\ge1$, and $N_s\in W^{1,2q}_{\rm loc}$ for a solution of \eqref{A:eq:system}, then $U\in W^{3,q}_{\rm loc}$.
Its third weak derivative is the zero extension of the classical third derivative on $\cW$.
\end{proposition}
\begin{proof}
Suppose $s\le1$.
The inverse radial map $z\mapsto |z|^{2/s-1}z$ is Lipschitz on the locally bounded range of $N_s$, and $DU=|N_s|^{2/s-1}N_s$.
Thus $DU\in W^{1,2q}_{\rm loc}$; its weak derivative $H=D^2U$ agrees with the classical one on $\mathcal W$ and is zero almost everywhere on its complement by the locality of first Sobolev derivatives applied to each component of $DU$.
By the usual warm radial-map norm comparison,
\begin{equation}\label{A:eq:cold-input}
Q^{q(s-2)}|H|^{2q}\mathbf1_{\mathcal W}\in L^1_{\rm loc}.
\end{equation}
The case $k=3$ of \eqref{A:eq:warm-transfer}, together with $Q^{q(1-s)}$ locally bounded, gives $D^3U\mathbf1_{\mathcal W}\in L^q_{\rm loc}$.
The same bounded factor in \eqref{A:eq:cold-input} shows that
\begin{equation*}
(|H|^2/Q)\mathbf1_{\mathcal W}\in L^q_{\rm loc}.
\end{equation*}
Choose a smooth radial scalar cutoff $\chi$ vanishing on $[0,1]$, equal to one on $[2,\infty)$, and between zero and one.
The zero-extended fields $H_\tau=\chi(Q/\tau)H$ are smooth locally across the cold set for every fixed $\tau>0$: they vanish on the open set $Q<\tau$, and all other points admit warm neighborhoods on which the fields are smooth.
They converge in $L^q_{\rm loc}$ to the weak Hessian $H$ by dominated convergence.
Their derivatives satisfy the usual product rule on the warm set.
The derivative of the cutoff contributes at most $C|H|^2/Q$ on $\{\tau<Q<2\tau\}$ and zero elsewhere.
This contribution tends to zero in $L^q_{\rm loc}$ by the preceding integrability and the shrinking shell.
The principal term $\chi(Q/\tau)D^3U$ converges in $L^q_{\rm loc}$ to the zero-extended warm derivative.
Therefore $H\in W^{1,q}_{\rm loc}$ and its derivative is exactly this extension.
This proves the proposition.

\end{proof}

\begin{theorem}[Higher derivatives of nonlinear fields]\label{A:thm:field}
Suppose $s>0$, $q\ge1$, and $N_s\in W^{1,2q}_{\rm loc}$ for a solution of \eqref{A:eq:system}.
For every positive integer $k\le2q$ and every $\tau\ge ks$,
\begin{equation}\label{A:eq:field}
N_\tau\in W^{k,2q/k}_{\rm loc}.
\end{equation}
Every weak derivative through order $k$ agrees with the zero extension of its corresponding classical derivative on $\cW$.
\end{theorem}
\begin{proof}
By Lemma~\ref{A:lem:warm-transfer} and the first-derivative radial-map comparison, for every integer $i\ge1$,
\begin{equation}\label{A:eq:field-input}
\bigl(Q^{si/2-1}|D^{i+1}U|\bigr)\mathbf1_{\cW}\in L^{2q/i}_{\rm loc}.
\end{equation}
For $i>2q$ this only means finiteness of the corresponding integral.
We shall use the formula only with $i\le k\le2q$.
Let $F_\tau(z)=|z|^{\tau/2-1}z$ on nonzero matrices, regarding the matrix space as Euclidean.
For every $r\ge0$, the ordinary $r$th derivative of this smooth map has norm at most $C_{\tau,r}|z|^{\tau/2-r}$, by homogeneity and compactness of the unit sphere.
For $j=0,\dots,k$, let $G_j$ be the classical $D^jN_\tau$ on $\mathcal W$, extended by zero elsewhere.
Thus $G_0$ is the actual continuous power field.
For $1\le j\le k$, the chain rule expresses the norm of $G_j$ on the warm set as bounded by a finite sum of terms of the form
\begin{equation*}
 C Q^{\tau/2-r}\prod_{\ell=1}^r |D^{i_\ell+1}U|,
 \qquad i_\ell\ge1,\quad \sum_{\ell=1}^r i_\ell=j .
\end{equation*}
Factor out $Q^{(\tau-js)/2}$ and use \eqref{A:eq:field-input} for each remaining factor $Q^{s i_\ell/2-1}|D^{i_\ell+1}U|$.
By local boundedness of $Q$, the factor extracted is locally bounded whenever $\tau\ge js$.
The identity $\sum_\ell i_\ell/(2q)=j/(2q)$ and H\"older's inequality then give
\begin{equation}\label{A:eq:Gj}
G_j\in L^{2q/j}_{\rm loc}.
\end{equation}
All the exponents used here are at least one, since $j\le k\le2q$.
The same product argument proves
\begin{equation}\label{A:eq:cutterm}
\mathbf1_{\mathcal W}Q^{-1}|D^2U|\,|G_{j-1}|\in L^{2q/j}_{\rm loc},
\qquad 1\le j\le k .
\end{equation}
Indeed it simply appends a factor with $i=1$ to the expansion at order $j-1$; for $j=1$ the expansion is the single radial field of norm $Q^{\tau/2}$.

Fix $1\le j\le k$ and suppose all weak derivatives through order $j-1$ have been identified as the $G_i$.
This is automatic for $j=1$, since the starting field is continuous.
Let $\chi$ be smooth, zero on $[0,1]$, one on $[2,\infty)$, and between zero and one, and put $G_{j-1,d}=\chi(Q/d)G_{j-1}$ for $d>0$.
These fields are smooth across the cold set, since they vanish in its open neighborhood $\{Q<d\}$ and are smooth on warm subsets.
As $d\downarrow0$, they converge to $G_{j-1}$ locally in $L^{2q/j}$, by local finiteness of volume, \eqref{A:eq:Gj} at the preceding order, and dominated convergence.
Their differentiated principal term $\chi(Q/d)G_j$ converges in $L^{2q/j}$ to $G_j$.
The shell term, supported on $\{d<Q<2d\}$, has norm bounded by $C Q^{-1}|D^2U||G_{j-1}|$, since $|DQ|\le|D^2U|$ on the warm set.
It tends to zero in $L^{2q/j}$ by \eqref{A:eq:cutterm} and the shrinking shell.
Consequently $DG_{j-1}=G_j$ weakly and distributionally.
Induction and local embedding of the stronger lower-order Lebesgue norms into $L^{2q/k}$ prove the theorem.

\end{proof}

\begin{proof}[Proof of Corollary~\ref{A:cor:main}]
For a scalar three-dimensional solution, Theorem~\ref{A:thm:3d} and Proposition~\ref{A:prop:anchoring} give $N_{s_0}\in W^{1,2+\varepsilon}_{\rm loc}$ with $s_0<1$.
Take $q=1+\varepsilon/2$ in Proposition~\ref{A:prop:third}.
This gives $U=u\in W^{3,1+\varepsilon/2}_{\rm loc}$.
As noted in the introduction, the power-one case of the proof would suffice for this consequence.

For the stress estimate, first let $N\ge2$.
Theorem~\ref{A:thm:vector} gives an exponent $s_v<\mu<P$ with $N_{s_v}\in W^{1,2+\varepsilon}_{\rm loc}$.
Apply Theorem~\ref{A:thm:field} with $k=2$, $2q=2+\varepsilon$, and $\tau=2P>2s_v$.
Since $N_{2P}=|DU|^{p-2}DU$, this is \eqref{A:eq:stress}.
For a scalar solution in any dimension, apply the vector result to the solution $(u,0)$.
This proves the assertion for every $N\ge1$.
\end{proof}

In the scalar three-dimensional case, Theorem~\ref{A:thm:field} also gives
$N_\tau\in W^{2,1+\eta}_{\rm loc}$ for all $\tau\ge2(1-\delta(p))$.
This is a statement about a nonlinear gradient field.
It should not be confused with unweighted higher derivatives of the original solution.
For $k\ge4$, Lemma~\ref{A:lem:warm-transfer} by itself does not identify $D^kU$ across the critical set.
The weights and the restrictions in the distributional statements above are essential to the argument.


\begin{thebibliography}{99}
\raggedright
\bibitem{AGP}
P.~Ambrosio, A.~G.~Grimaldi and A.~Passarelli di Napoli,
\emph{On the second-order regularity of solutions to widely singular or degenerate elliptic equations},
Ann. Mat. Pura Appl. \textbf{205} (2026), 327--364,
\href{https://doi.org/10.1007/s10231-025-01607-7}{doi:10.1007/s10231-025-01607-7}.

\bibitem{A:BSV}
D. Baratta, B. Sciunzi and D. Vuono, \emph{Third-order estimates and the regularity of the stress field for solutions to $p$-Laplace equations}, Commun. Contemp. Math., Article 2550065.
\href{https://doi.org/10.1142/S0219199725500658}{doi:10.1142/S0219199725500658}.
Preprint version: \href{https://arxiv.org/abs/2402.17566v2}{arXiv:2402.17566v2}.

\bibitem{ELS}
C.~Ebmeyer, W.~B.~Liu and M.~Steinhauer,
\emph{Global regularity in fractional order Sobolev spaces for the $p$-Laplace equation on polyhedral domains},
Z. Anal. Anwend. \textbf{24} (2005), 353--374,
\href{https://doi.org/10.4171/ZAA/1245}{doi:10.4171/ZAA/1245}.

\bibitem{BS}
L.~Brasco and F.~Santambrogio,
\emph{A sharp estimate \`a la Calder\'on--Zygmund for the $p$-Laplacian},
Commun. Contemp. Math. \textbf{20} (2018), no.~3, 1750030,
\href{https://arxiv.org/abs/1607.06648}{arXiv:1607.06648}.

\bibitem{BCDKS}
D.~Breit, A.~Cianchi, L.~Diening, T.~Kuusi and S.~Schwarzacher,
\emph{Pointwise Calder\'on--Zygmund gradient estimates for the $p$-Laplace system},
J. Math. Pures Appl. \textbf{114} (2018), 146--190,
\href{https://doi.org/10.1016/j.matpur.2017.07.011}{doi:10.1016/j.matpur.2017.07.011}.

\bibitem{CM14}
A.~Cianchi and V.~Maz'ya,
\emph{Global boundedness of the gradient for a class of nonlinear elliptic systems},
Arch. Ration. Mech. Anal. \textbf{212} (2014), 129--177,
\href{https://arxiv.org/abs/1212.5773}{arXiv:1212.5773}.

\bibitem{CM18}
A.~Cianchi and V.~Maz'ya,
\emph{Second-order two-sided estimates in nonlinear elliptic problems},
Arch. Ration. Mech. Anal. \textbf{229} (2018), 569--599,
\href{https://doi.org/10.1007/s00205-018-1223-7}{doi:10.1007/s00205-018-1223-7}.

\bibitem{CM19}
A.~Cianchi and V.~Maz'ya,
\emph{Optimal second-order regularity for the $p$-Laplace system},
J. Math. Pures Appl. \textbf{132} (2019), 41--78,
\href{https://arxiv.org/abs/1810.08144}{arXiv:1810.08144}.

\bibitem{A:vdD}
L. van den Dries, \emph{Tame Topology and O-minimal Structures}, London Mathematical Society Lecture Note Series 248, Cambridge University Press, Cambridge, 1998.

\bibitem{A:DSV}
L. Diening, B. Stroffolini and A. Verde, \emph{Everywhere regularity of functionals with $\varphi$-growth}, Manuscripta Math. \textbf{129} (2009), 449--481.
\href{https://doi.org/10.1007/s00229-009-0277-0}{doi:10.1007/s00229-009-0277-0}.

\bibitem{A:DFZZ}
H. Dong, F. Peng, Y. R.-Y. Zhang and Y. Zhou, \emph{Hessian estimates for equations involving $p$-Laplacian via a fundamental inequality}, Adv. Math. \textbf{370} (2020), 107212. \href{https://doi.org/10.1016/j.aim.2020.107212}{doi:10.1016/j.aim.2020.107212}.

\bibitem{DM}
F.~Duzaar and G.~Mingione,
\emph{Local Lipschitz regularity for degenerate elliptic systems},
Ann. Inst. H. Poincar\'e Anal. Non Lin\'eaire \textbf{27} (2010), 1361--1396.

\bibitem{A:GMM}
A. Gastel, K. Mazowiecka and M. Mi\'skiewicz, \emph{Vectorial Kato inequality for $p$-harmonic maps with optimal constant}, Trans. Amer. Math. Soc. \textbf{379} (2026), no.~6, 4023--4044.
\href{https://doi.org/10.1090/tran/9588}{doi:10.1090/tran/9588}.
Preprint version: \href{https://arxiv.org/abs/2503.05038}{arXiv:2503.05038}.

\bibitem{A:Giaquinta}
M. Giaquinta, \emph{Multiple integrals in the calculus of variations and nonlinear elliptic systems}, Annals of Mathematics Studies, 105, Princeton University Press, Princeton, NJ, 1983.

\bibitem{A:ISV}
F. Iandoli, G. Spadaro and D. Vuono, \emph{Local bounds for nonlinear higher-order vector fields for the $p$-Laplace equation}, accepted for publication in Comm. Partial Differential Equations.
\href{https://arxiv.org/abs/2602.01926v3}{arXiv:2602.01926v3} (2026).

\bibitem{IK}
C.~Irving and L.~Koch,
\emph{Boundary regularity results for minimisers of convex functionals with $(p,q)$-growth},
Adv. Nonlinear Anal. \textbf{12} (2023), 20230110,
\href{https://arxiv.org/abs/2212.14723v2}{arXiv:2212.14723v2}.

\bibitem{A:Jin}
\begingroup\raggedright
Kaiwen Jin, \emph{Second-order Sobolev regularity of three-dimensional $p$-harmonic functions}, unrefereed online manuscript (AI assistance disclosed by its author), October 13, 2026. GitHub repository \texttt{yuiyuiui/AIM} (author's fork of \texttt{MColbrook/AIM}), commit \texttt{2e3c856584ed33f10b88389dd0ff65b9518e88d6}. Source file:
\url{https://github.com/yuiyuiui/AIM/blob/2e3c856584ed33f10b88389dd0ff65b9518e88d6/research/solutions/434-p-harmonic-second-sobolev-derivatives/paper/main.tex}.\par
\endgroup

\bibitem{A:KS}
A. Karppinen and S. Sarsa, \emph{Local second order regularity of solutions to elliptic Orlicz--Laplace equation}, Nonlinear Anal. \textbf{253} (2025), 113737. \href{https://doi.org/10.1016/j.na.2024.113737}{doi:10.1016/j.na.2024.113737}.

\bibitem{A:Kim}
S. Kim, \emph{An effective improvement of weighted second-order regularity for scalar $p$-Laplace equations}, preprint, \href{https://arxiv.org/abs/2611.38914v2}{arXiv:2611.38914v2} (2026).

\bibitem{KM}
T.~Kuusi and G.~Mingione,
\emph{Vectorial nonlinear potential theory},
J. Eur. Math. Soc. \textbf{20} (2018), 929--1004,
\href{https://doi.org/10.4171/JEMS/780}{doi:10.4171/JEMS/780}.

\bibitem{A:MSTU}
J. J. Manfredi, A. Sobral, E. V. Teixeira and J. M. Urbano,
\emph{Higher-order estimates for $p$-harmonic functions in the plane},
\href{https://arxiv.org/abs/2611.24842v2}{arXiv:2611.24842v2} (2026).

\bibitem{Mironescu}
P.~Mironescu, \emph{Superposition with subunitary powers in Sobolev spaces},
C. R. Math. Acad. Sci. Paris \textbf{353} (2015), 483--487,
\href{https://doi.org/10.1016/j.crma.2015.03.020}{doi:10.1016/j.crma.2015.03.020}.

\bibitem{MironescuSickel}
P.~Mironescu and W.~Sickel, \emph{A Sobolev non embedding},
Rend. Lincei Mat. Appl. \textbf{26} (2015), 291--298,
\href{https://doi.org/10.4171/RLM/707}{doi:10.4171/RLM/707}.

\bibitem{Misk}
M.~Mi\'skiewicz,
\emph{Fractional differentiability for solutions of the inhomogeneous $p$-Laplace system},
Proc. Amer. Math. Soc. \textbf{146} (2018), no.~7, 3009--3017,
\href{https://doi.org/10.1090/proc/13993}{doi:10.1090/proc/13993}.

\bibitem{MMSV}
L.~Montoro, L.~Muglia, B.~Sciunzi and D.~Vuono,
\emph{Regularity and symmetry results for the vectorial $p$-Laplacian},
Nonlinear Anal. \textbf{251} (2025), 113700,
\href{https://arxiv.org/abs/2311.05388}{arXiv:2311.05388}.

\bibitem{A:Morrey}
C. B. Morrey, Jr., \emph{Multiple Integrals in the Calculus of Variations}, Grundlehren der mathematischen Wissenschaften, 130, Springer-Verlag, Berlin, 1966.

\bibitem{A:NT}
Q. H. Nguyen and L. X. Truong, \emph{Higher regularity of homogeneous gradient compositions for $p$-Laplace-type equations}, preprint, \href{https://arxiv.org/abs/2608.11586v1}{arXiv:2608.11586v1} (2026).

\bibitem{Piccirillo2026}
M. Piccirillo,
\emph{Regularity for a strongly degenerate equation with explicit $u$-dependence},
Adv. Calc. Var. (2026), advance online publication.
\href{https://doi.org/10.1515/acv-2025-0120}{doi:10.1515/acv-2025-0120}.

\bibitem{A:Sarsa}
S. Sarsa, \emph{Note on an elementary inequality and its application to the regularity of $p$-harmonic functions}, Ann. Fenn. Math. \textbf{47} (2022), 139--153. \href{https://doi.org/10.54330/afm.112699}{doi:10.54330/afm.112699}.

\bibitem{SSV}
B.~Sciunzi, G.~Spadaro and D.~Vuono,
\emph{Global second order optimal regularity for the vectorial $p$-Laplacian},
\href{https://arxiv.org/abs/2502.17067v2}{arXiv:2502.17067v2}.

\bibitem{SV2026}
G. Spadaro and D. Vuono,
\emph{Second-order boundary estimates for solutions to a class of quasilinear elliptic equations},
Ann. Mat. Pura Appl. \textbf{205} (2026), 2305--2347,
\href{https://doi.org/10.1007/s10231-026-01672-6}{doi:10.1007/s10231-026-01672-6}.

\bibitem{A:Uhlenbeck}
K. Uhlenbeck, \emph{Regularity for a class of non-linear elliptic systems}, Acta Math. \textbf{138} (1977), 219--240.
\href{https://doi.org/10.1007/BF02392316}{doi:10.1007/BF02392316}.

\end{thebibliography}
\end{document}